\documentclass[11pt,a4paper,reqno]{amsart}
\usepackage{amsmath,amsfonts,amssymb,amsthm,mathrsfs,mathtools}
\usepackage{microtype,enumitem,comment}
\usepackage[dvipsnames]{xcolor}
\usepackage{tabularray}   
\UseTblrLibrary{booktabs} 
\usepackage[pagebackref=true,colorlinks=true,unicode=true,bookmarksnumbered=true]{hyperref}
\hypersetup{linkcolor=blue,citecolor=blue,urlcolor=blue,filecolor=blue,linktoc=all,bookmarksopen=true,
pdfborder={0 0 0},
pdftitle={Endpoint sparse bounds for oscillatory singular integrals with rough kernels},
pdfauthor={Yanping Chen and Pengfei Lu}}
\renewcommand*{\backref}[1]{}

\renewcommand*{\backrefalt}[4]{\ifnum#1>0\relax\space{\footnotesize\color{blue}#2}\fi}
\numberwithin{equation}{section}
\makeatletter

\renewcommand{\thmhead@plain}[3]{%
\thmname{#1}\thmnumber{\@ifnotempty{#1}{ }\@upn{#2}}%
\thmnote{ {\the\thm@notefont#3}}}
\let\thmhead\thmhead@plain
\makeatother
\theoremstyle{plain}
\newtheorem{theorem}{Theorem}[section]
\newtheorem{lemma}[theorem]{Lemma}

\newtheorem{corollary}[theorem]{Corollary}

\theoremstyle{definition}
\newtheorem{definition}[theorem]{Definition}
\newtheorem{remark}[theorem]{Remark}

\newcommand{\arxiv}[1]{\href{https://arxiv.org/abs/#1}{arXiv:\nolinkurl{#1}}}
\DeclareRobustCommand{\Thmref}[1]{\mbox{\hyperref[#1]{Theorem~\ref*{#1}}}}
\DeclareRobustCommand{\Probref}[1]{\mbox{\hyperref[#1]{Problem~\ref*{#1}}}}
\DeclareRobustCommand{\Lemref}[1]{\mbox{\hyperref[#1]{Lemma~\ref*{#1}}}}
\DeclareRobustCommand{\Propref}[1]{\mbox{\hyperref[#1]{Proposition~\ref*{#1}}}}
\DeclareRobustCommand{\Corref}[1]{\mbox{\hyperref[#1]{Corollary~\ref*{#1}}}}
\DeclareRobustCommand{\Remref}[1]{\mbox{\hyperref[#1]{Remark~\ref*{#1}}}}
\DeclareRobustCommand{\Secref}[1]{\mbox{\hyperref[#1]{Section~\ref*{#1}}}}
\renewcommand*{\eqref}[1]{\mbox{\hyperref[#1]{(\ref*{#1})}}}
\renewcommand{\qedsymbol}{\ensuremath{\square}}
\DeclareRobustCommand{\pubcite}[2]{\mbox{\hyperref[bib:#2]{[\ref*{bib:#2}, #1]}}}

\title[Sparse bounds for oscillatory singular integrals]{\bf Endpoint sparse bounds for oscillatory singular integrals with rough kernels}
\author[Y. Chen]{Yanping Chen}
\address{Department of Mathematics\\
Northeastern University\\
Shenyang 110004, China}
\email{yanpingch@126.com}
\author[P. Lu]{Pengfei Lu}
\address{Department of Mathematics\\
Northeastern University\\
Shenyang 110004, China}
\email{pflumath@gmail.com}
\date{}
\subjclass[2020]{42B20, 42B25}
\keywords{Oscillatory singular integral, rough kernel, polynomial phase, endpoint sparse domination, maximal truncation}
\thanks{Corresponding author: Yanping Chen, Email: yanpingch@126.com}
\AtBeginDocument{\begingroup\sbox0{\small$x$}\endgroup}
\makeatletter
\newcommand{\attachQEDtoEquationTag}{%
\let\rsp@original@tagform\tagform@
\def\tagform@##1{\hbox{\rsp@original@tagform{##1}\quad\qedsymbol}}%
}
\makeatother
\begin{document}
\pagenumbering{arabic}
\begin{abstract}
\renewcommand{\pubcite}[2]{\mbox{\hyperlink{cite.#2}{[\ref*{bib:#2}, #1]}}}%
In this paper, we study the maximal truncation operator of rough oscillatory singular integrals
\begin{align*}
T_{P,\Omega}^* f(x) = \sup_{\varepsilon > 0} \left| \int_{|x-y| > \varepsilon} e^{iP(x,y)} \frac{\Omega(x-y)}{|x-y|^n} f(y) \, dy \right|,
\end{align*}
where $P(x,y)$ is a real-valued polynomial, 
and $\Omega$ satisfies $\int_{\mathbb S^{n-1}}\Omega\,d\sigma=0$ and $\Omega(r\theta)=\Omega(\theta)$ for all $r>0$,
$\theta\in\mathbb S^{n-1}$.
We establish a $(1,p)$ sparse bound for $T_{P,\Omega}^*$, with the sparse constant growing at most linearly in $p'$. When $\Omega \in L^{q,1} \log L$, the estimate includes the endpoint $p=q'$.

\end{abstract}
\maketitle

\section{Introduction}\label{sec:introduction}

\subsection{Background and motivation}~~

Oscillatory singular integrals are central to harmonic analysis.
Via changes of variables, microlocal analysis, or the Fourier transform, their study often reduces to Fourier multipliers, Bochner-Riesz means, and operators for dispersive equations. 
Extensive applications of such operators span dispersive PDEs, geometric measure theory, and several complex variables.

In this paper, we study the oscillatory singular integral operators defined as follows.
Let $n,D\ge2$ be integers and let $P(x,y)$ be a real-valued polynomial on $\mathbb R^n\times\mathbb R^n$ of total degree at most $D$. We denote
\begin{align}\label{eqdf:principal_value}
&T_{P,\Omega}f(x)\coloneqq\operatorname{p.v.}\int_{\mathbb R^n}
e^{iP(x,y)}\frac{\Omega(x-y)}{|x-y|^n}f(y)\,dy,
\qquad f\in C_c^\infty(\mathbb R^n),
\end{align}
where the kernel $\Omega$ is homogeneous of degree $0$ and satisfy the mean zero condition on $\mathbb S^{n-1}$, i.e.
\begin{equation}\label{eqdf:omega}
\int_{\mathbb S^{n-1}}\Omega(\theta)\,d\sigma(\theta)=0,
\qquad
\Omega(r\theta)\coloneqq\Omega(\theta)
\quad(r>0,\ \theta\in\mathbb S^{n-1}).
\end{equation}
The model \eqref{eqdf:principal_value} is initially introduced by Ricci and Stein~\cite{RicciStein,RicciSteinJFA}, and they proved the $L^r(\mathbb{R}^n)$ boundedness for $1 < r < \infty$ and $\Omega \in C^1(\mathbb{S}^{n-1})$ with the condition \eqref{eqdf:omega}.
Chanillo and Christ~\cite{ChanilloChrist} established the weak-type $(1,1)$ estimate under the same assumption above.
Relaxing the smoothness condition of the kernel $\Omega$ to an integrability condition. 
For the $L^r(\mathbb{R}^n)$ boundness of \eqref{eqdf:principal_value} for $1 < r < \infty$.
Lu and Zhang (1992)~\cite[Theorem~1]{LuZhang} proved it under the condition $\Omega \in L^q(\mathbb{S}^{n-1})$ for $q > 1$.
Jiang and Lu (1995)~\cite[Theorem~2]{JiangLu} further relaxed the condition to
$\Omega \in L \log^+ L(\mathbb{S}^{n-1})$.
Recently, Chen and Ji~\cite[Theorem~1.1]{ChenJi} established the weak-type (1, 1) estimate under the same condition $\Omega \in L \log^+ L(\mathbb{S}^{n-1})$.
For other relevant research, the reader is referred to 
\cite{AlQassemChengFukuiPan2013,AlSalmanNonconv2004,ChenTao,LuWu2003,Ojanen2000,Sato2000,ShenYang2026}.

A related question is how to control the truncated integrals at each point, uniformly over all positive radii. This leads us to consider the associated maximal truncation operator.
The maximal truncation for any $\varepsilon>0$ is
\begin{align}\label{eqdf:maximal}
&T_{P,\Omega}^{*}f(x)\coloneqq\sup_{\varepsilon>0}
\biggl\lvert\int_{|x-y|>\varepsilon}
e^{iP(x,y)}\frac{\Omega(x-y)}{|x-y|^n}f(y)\,dy\biggr\rvert,
\end{align}
For smooth kernels
$\Omega \in C^1(\mathbb{S}^{n-1})$ with the condition \eqref{eqdf:omega}
, Krause and Lacey (2020)~\cite{KrauseLaceyMax} established weak-type $(1, 1)$ and quantitative weighted estimates of \eqref{eqdf:maximal}
For rough kernels, Lu and Zhang (1992)~\cite[Theorem~4]{LuZhang} proved $L^r$ ($1 < r < \infty$) boundedness under $\Omega \in L^q$ ($q > 1$), while Chen and Ji (2026)~\cite[Theorem~1.2]{ChenJi} established the weak-type $(1, 1)$ endpoint under $\Omega \in L \log^+ L$. All these bounds are uniform with respect to the phase coefficients for a fixed degree.
For other relevant research, the reader is referred to 
\cite{ChenTao,IosevichKrauseMousavi,KrauseLaceyMonomial,LuWu2003,SunWang2025,ZorinKranichModulations} 

A further question is the quantitative weighted estimates of these operators. For a weight $w$, we aim to prove $L^r(w)$ boundedness and quantify the norm's dependence on the Muckenhoupt characteristic. 
Sparse domination provides an effective approach to studying these problems.
To illustrate this form of control, we first introduce the following definitions.

Given $0<\eta<1$, a finite or countable family $\mathcal S$ is $\eta$-sparse if there are pairwise disjoint measurable sets $E_Q\subseteq Q$ with $|E_Q|\ge\eta|Q|$ for all $Q\in\mathcal S$.
For $1\le p<\infty$, we denote the local $L^p$ average of $f$ over a cube $Q$ by
\[
\langle f\rangle_{p,Q}\coloneqq\left(\frac{1}{|Q|}\int_Q|f(x)|^p\,dx\right)^{1/p}.
\]
For $1\le p_1,p_2<\infty$, the associated positive sparse form is defined by
\begin{equation}\label{eqdf:sparse_domain_form}
\operatorname{PSF}_{\mathcal S}^{p_1,p_2}(f_1,f_2)\coloneqq\sum_{Q\in\mathcal S}|Q|\langle f_1\rangle_{p_1,Q}\langle f_2\rangle_{p_2,Q}.
\end{equation}
Unless otherwise stated, $\sup_{\mathcal S}$ ranges over all $\eta$-sparse families with $\eta=(2\cdot3^n)^{-1}$. 
The term in \eqref{eqdf:sparse_domain_form} is defined to be zero when $\langle f_1\rangle_{p_1,Q}=0$.

In the case of smooth Calderón-Zygmund kernels, Lacey and Spencer~\cite{LaceySpencer} established $(r,r)$ sparse bounds for the principal value operators of oscillatory singular integrals with phases of the form $P(x-y)$, where $1 < r < 2$. 
Subsequently, Krause and Lacey~\cite{KrauseLaceyMax} established $(1,p)$ sparse bounds for the maximal truncation operators under general real polynomial phases $P(x,y)$, where $1 < p < 2$, with the sparse constants growing at most like $(p-1)^{-1}$.

This naturally raises the question: after relaxing the smoothness assumption on the  kernel to appropriate integrability conditions, \textbf{can one establish sparse bounds with the first term taken as the $L^1$ average for both 
$T_{P,\Omega}$ and 
$T_{P,\Omega}^*$ 
under general polynomial phases?}

\Thmref{thm:sparse_domain} and \ref{thm:maximal} 
answer this question. 
\Thmref{thm:sparse_domain} provides uniform sparse bounds for finite dyadic truncations with respect to the truncation parameter, from which sparse bounds for the principal value pairing are obtained. 
\Thmref{thm:maximal} provides sparse bounds for the maximal truncation taken over the supremum of all positive radii. 
Both estimates are of $(1,p)$ type and apply to the following ranges:
\begin{align*}
\begin{cases}
\Omega \in L^{q,1}\log L(\mathbb{S}^{n-1}), & 1 < q < \infty, \quad q' \le p < \infty,
\\
\Omega \in L^\infty(\mathbb{S}^{n-1}), & 1 < p < \infty.
\end{cases}
\end{align*}
The first case includes the endpoint $p = q'$. In both cases, the sparse constants are controlled by the corresponding  kernel norm multiplied by $Cp'$, where $C$ is independent of $q$.

Now, we state our strategy in proving~\Thmref{thm:sparse_domain} and  \Thmref{thm:maximal}.
A common approach to establishing sparse domination is to derive pointwise sparse domination from weak-type estimates of an operator and an appropriate grand maximal operator. 
Related methods can be found in the work of Lerner~\cite{LernerSparse}, and a systematic introduction is available in Pereyra's survey~\cite{PereyraSurvey}. 
In this paper, we adopt a testing framework based on stopping sets and local bilinear forms, which was introduced by Conde-Alonso, Culiuc, Di Plinio, and Ou~\cite[Theorem~C]{CDPO}, and subsequently extended to the maximal truncation setting by Di Plinio, Hytönen, and Li~\cite[Theorem~3.3]{DHL}, see \Secref{prelim:sparse-principles}.


Following this framework, we verifying the conditions \eqref{prelim:SS}, \eqref{global:all-strong}, \eqref{global:local-first}, and \eqref{global:local-second}. 
Then applying \Lemref{prelim:fixed-sparse} and \Lemref{prelim:maximal-sparse} to obtain the sparse bounds for finite truncations and dyadic maximal truncations, respectively, and then conclude the results for $T_{P,\Omega}$ and $T^*_{P,\Omega}$. 


In the proof of testing \eqref{global:local-first} and \eqref{global:local-second}, we draw upon the \textbf{bi-center oscillatory estimate method} of Chen-Ji~\cite[Lemma~4.6]{ChenJi} and employ a cancellation condition adapted to the 
phase~\cite[Section~3.2]{ChenJi}.
Specifically, by freezing the first variable of the phase at the center $c_L$ of the stopping cube $L$, we modify the localized block $b_L$ supported on $L$ so that it satisfies
\begin{equation}\label{eqdf:adapted_moment}
\int_L e^{iP(c_L,y)}b_L(y)\,dy = 0.
\end{equation}

Upon expanding the square of the $L^2$ norm, a correlation kernel involving the phase difference $P(x,y) - P(x,z)$ emerges. The bi-center estimate separates the two rough kernel factors via changes of coordinates adapted to $y$ and $z$, yielding oscillatory decay without differentiating $\Omega$. Combining the aforementioned cancellation condition with a microlocal decomposition, we split the contribution of the localized block into a main term exhibiting $L^2$ decay in scale and a summable remainder.

Subsequently, we employ a support decomposition~\cite[Section~3.3]{Wu2026} to control the supremum over dyadic truncation intervals. Together with local average estimates to sum over scales, this yields the localized block estimate required for \eqref{global:local-first}. The estimate \eqref{global:local-second} follows from the local $L^{p'}$ estimate and Hölder's inequality, and is utilized to control the bounded function terms arising from the modification of the localized blocks.

\subsection{Main results}~~

We introduce the smooth finite dyadic truncations and the sparse forms used below. These truncations also serve to approximate sharp truncations at arbitrary positive radii.

For $f_1,f_2\in C_c^\infty(\mathbb R^n)$, we define the bilinear forms as follows:
\[
\Lambda(f_1,f_2)
\coloneqq \int_{\mathbb R^n}(T_{P,\Omega}f_1)(x)f_2(x)\,dx.
\]
The kernel associated with $\Lambda$ is
$K^P(x,y)\coloneqq e^{iP(x,y)}K_\Omega(x-y)$ for $x\ne y$.
For $1<r<\infty$ and $f_1\in L^r(\mathbb R^n)$,
$f_2\in L^{r'}(\mathbb R^n)$ with compact and disjoint supports,
the off-diagonal representation is
\[
\Lambda(f_1,f_2)
=
\int_{\mathbb R^n}\int_{\mathbb R^n}
K^P(x,y)f_1(y)f_2(x)\,dy\,dx,
\]
where the integral converges absolutely.

Choose a nonnegative function $\phi\in C_c^\infty((1/2,2))$ such that
\begin{equation}\label{eqdf:smooth_cutoff_function}
\sum_{j\in\mathbb Z}\phi(2^{-j}r)=1,\qquad r>0.
\end{equation}
For $j\in\mathbb Z$, set
$k_j(z)\coloneqq |z|^{-n}\phi(2^{-j}|z|)$ for $z\ne0$,
with $k_j(0)=0$. For $x\ne y$, we have
\[
K_j^P(x,y)\coloneqq e^{iP(x,y)}\Omega(x-y)k_j(x-y),
\qquad
K^P(x,y)=\sum_{j\in\mathbb Z}K_j^P(x,y).
\]
Set $K_j^P(x,x)=0$. For $\mu,\nu\in\mathbb Z$, define the associated
truncated bilinear forms by
\begin{equation}\label{main:kernel-window}
\Lambda_\mu^\nu(f_1,f_2)
\coloneqq
\sum_{\mu\le j<\nu}
\int_{\mathbb R^n}\int_{\mathbb R^n}
K_j^P(x,y)f_1(y)f_2(x)\,dy\,dx.
\end{equation}
We use bilinear pairings without conjugation and take empty sums to be zero.
When the phase is fixed, we write $K$ and $K_j$ for $K^P$ and $K_j^P$, respectively.

Set $T_{j,\Omega}^P f(x)\coloneqq
\int_{\mathbb R^n}K_j^P(x,y)f(y)\,dy$, and write $T_{j,\Omega}=T_{j,\Omega}^P$ when the phase is fixed.
The associated dyadic maximal truncation is
\begin{align}\label{main:dyadicmax}
&\mathcal T_{P,\Omega}^{\max} f(x)\coloneqq
\sup_{\substack{\mu,\nu\in\mathbb Z\\ \mu<\nu}}\biggl\lvert
\sum_{\mu\le j<\nu}
T_{j,\Omega}^P f(x)\biggr\rvert.
\end{align}

For $1<q<\infty$, define
\begin{align}\label{main:angular}
&\begin{aligned}
[\Omega]_{L^{q,1}\log L}
&\coloneqq q\int_0^\infty\log(e+u)
\sigma\{\theta:|\Omega(\theta)|>u\}^{1/q}\,du,\\
\|\Omega\|_{L^{q,1}\log L}
&\coloneqq\inf\{\lambda>0:[\Omega/\lambda]_{L^{q,1}\log L}\le1\}.
\end{aligned}
\end{align}
The quantity $[\Omega]_{L^{q,1}\log L}$ is the unnormalized distribution-function integral used in~\cite{CDPO}. Its level-one normalization, as in~\cite[Section~5]{Laukkarinen}, gives the absolutely homogeneous quasi-norm $\|\Omega\|_{L^{q,1}\log L}$. Both quantities are finite on the same class of kernels. See~\Secref{aux:proofs}.

We now present the main results. 
\Thmref{thm:sparse_domain} gives a sparse bound uniform in the finite dyadic truncation indices. \Remref{rem:principal-value} identifies the principal-value limit on dual $L^r$ pairs.
\Thmref{thm:maximal} gives the corresponding sparse bound for the maximal truncation over all positive radii.

\begin{theorem}\label{thm:sparse_domain}
Let $n,D\ge2$ and $P(x,y)$ be a real polynomial on $\mathbb R^n\times\mathbb R^n$ of total degree at most $D$.
Let $\Omega\in L^1(\mathbb S^{n-1})$ be as in \eqref{eqdf:omega} and $\phi$ satisfy \eqref{eqdf:smooth_cutoff_function}.
Then for any $f_1\in L^1(\mathbb R^n)$ and $f_2\in L^p(\mathbb R^n)$
\begin{align*}
\sup_{\mu,\nu\in\mathbb Z}\bigl\lvert\Lambda_\mu^\nu(f_1,f_2)\bigr\rvert
&\le C
p'\sup_{\mathcal S}
\operatorname{PSF}_{\mathcal S}^{1,p}(f_1,f_2)
\begin{cases}
\lVert\Omega\rVert_{L^{q,1}\log L}, & 1<q<\infty,\;\; q'\le p<\infty,\\
\lVert\Omega\rVert_\infty, & 1<p<\infty,
\end{cases}
\end{align*}
where the constant $C$ only depends on $n,D,\phi$.
\end{theorem}

\begin{remark}\label{rem:principal-value}
Under the same hypotheses as in \Thmref{thm:sparse_domain}, for any $1<r<\infty$ and all $f_1\in L^r(\mathbb R^n)$ and $f_2\in L^{r'}(\mathbb R^n)$, we have
\[
\Biggl\lvert\int_{\mathbb R^n}(T_{P,\Omega}f_1)(x)f_2(x)\,dx\Biggr\rvert
\le Cp'\sup_{\mathcal S}\operatorname{PSF}_{\mathcal S}^{1,p}(f_1,f_2)
\begin{cases}
\lVert\Omega\rVert_{L^{q,1}\log L}, & 1<q<\infty,\quad q'\le p<\infty,\\
\lVert\Omega\rVert_\infty, & 1<p<\infty,
\end{cases}
\]
with the same constant $C$ as in \Thmref{thm:sparse_domain}. 
The derivation of the from the finite-truncation bound to this estimate uses the convergence
\[
\lim_{\substack{\mu\to-\infty\\ \nu\to+\infty}}
\Lambda_\mu^\nu(f_1,f_2)
=
\int_{\mathbb R^n}(T_{P,\Omega}f_1)(x)f_2(x)\,dx.
\]
The limiting argument is given in \Secref{global:proof-sparse}.
\end{remark}

Next, we establish the corresponding $(1,p)$-sparse bound for the maximal truncation $T_{P,\Omega}^*$.

\begin{theorem}\label{thm:maximal}
Let $n$, $P$, and $\Omega$ be as in \Thmref{thm:sparse_domain}. 
Then for any $f_1\in L^1(\mathbb R^n)$ and $f_2\in L^p(\mathbb R^n)$
\begin{align*}
\int_{\mathbb R^n} T_{P,\Omega}^{*}f_1(x)|f_2(x)|\,dx
&\le Cp'\sup_{\mathcal S}\operatorname{PSF}_{\mathcal S}^{1,p}(f_1,f_2)
\begin{cases}
\lVert\Omega\rVert_{L^{q,1}\log L}, & 1<q<\infty,\quad q'\le p<\infty,\\
\lVert\Omega\rVert_\infty, & 1<p<\infty,
\end{cases}
\end{align*}
where the constant $C$ only depends on $n,D$.
\end{theorem}

\begin{remark}\label{rem:sparse-comparison}
For general real polynomial phases $P(x,y)$, Choudhary, Shrivastava, and Shuin~\cite[Theorem~1.3]{CSS} proved $(r,s)$ sparse bounds for the principal value operator $T_{P,\Omega}$ under the condition $\Omega \in L^q(\mathbb{S}^{n-1})$, $1 < q < \infty$, where $(2q)' < r < 2$ and $q' \le s < \infty$. In the case $\Omega \in L^{q,1}\log L(\mathbb{S}^{n-1})$, where both results are applicable, the principal value estimate derived from \Thmref{thm:sparse_domain} yields $(1,s)$ sparse bounds, and the second averaging exponent can still be taken as $q' \le s < \infty$. 

For the maximal truncation operator $T_{P,\Omega}^*$, they~\cite[Theorem~1.2]{CSS} obtained $(r,r)$ sparse bounds when $\Omega \in L^\infty(\mathbb{S}^{n-1})$, where $1 < r < 2$. Under the same kernel conditions, \Thmref{thm:maximal} yields $(1,r)$ sparse bounds. \Thmref{thm:maximal} also allows $\Omega \in L^{q,1}\log L(\mathbb{S}^{n-1})$, in which case the $(1,p)$ sparse bounds are applicable for $q' \le p < \infty$, including the endpoint $p = q'$.

Sun and Wang~\cite{SunWang2025} also studied the maximal truncation operator under general real polynomial phases. They allowed the Calderón-Zygmund kernels to be of non-convolution type and obtained $(r,r)$ sparse bounds under Hölder regularity conditions, where $1 < r < 2$. In the case of smooth homogeneous convolution kernels, where both results are applicable, \Thmref{thm:maximal} reduces the first averaging exponent from $r$ to $1$.
\end{remark}

As a consequence of \Thmref{thm:maximal}, we also obtain the following quantitative weighted bounds for $T_{P,\Omega}^*$.
Let $1< p <\infty$,
for a weight function $w(x)$ on $\mathbb{R}^n$, and $w(Q)\coloneqq \int_Q w$, we define the following weight constants
\begin{align*}
[w]_{A_p}
&\coloneqq 
\sup_Q\langle w\rangle_{1,Q}
\langle w^{1-p'}\rangle_{1,Q}^{p-1},
\quad
[w]_{RH_p}
\coloneqq
\sup_Q
\frac{\langle w\rangle_{p,Q}}{\langle w\rangle_{1,Q}}
\\
[w]_{A_1}
&\coloneqq 
\biggl\lVert \frac{M_1w}{w} \biggr\rVert_{\infty},
\quad
[w]_{A_\infty}
\coloneqq \sup_Q \frac{1}{w(Q)}\int_Q M_1(w\mathbf{1}_Q)(x)\,dx.
\end{align*}

\begin{corollary}\label{main:weighted}
Let $n$, $P$, and $\Omega$ be as in \Thmref{thm:maximal}. 
\begin{enumerate}[label=\textup{(\roman*)},leftmargin=2em]
\item 
Let $\Omega\in L^\infty(\mathbb S^{n-1})$.
If $1<p<\infty$ and $w\in A_p$, 
then
\[
\|T_{P,\Omega}^*f\|_{L^p(w)}
\lesssim_{n,D,p}
\|\Omega\|_\infty [w]_{A_p}^{1/p}[w]_{A_\infty}
\bigl([w]_{A_\infty}^{1/p'}+[w^{1-p'}]_{A_\infty}^{1/p}\bigr)
\|f\|_{L^p(w)}.
\]

\item 
Let $\Omega\in L^\infty(\mathbb S^{n-1})$.
For $w\in A_1$,
\[
\|T_{P,\Omega}^*f\|_{L^{1,\infty}(w)}
\lesssim_{n,D}
\|\Omega\|_\infty [w]_{A_1}[w]_{A_\infty}
\log\bigl(e+[w]_{A_\infty}\bigr)\|f\|_{L^1(w)}.
\]

\item 
Let $1<q<\infty$ and $\Omega\in L^{q,1}\log L$. 
For $1<p<q$ and $w\in A_p\cap RH_{(q/p)'}$,
\[
\|T_{P,\Omega}^*f\|_{L^p(w)}
\lesssim_{n,D,p,q}
\|\Omega\|_{L^{q,1}\log L}
\bigl([w]_{A_p}[w]_{RH_{(q/p)'}}\bigr)^{\gamma_{p,q}}
\|f\|_{L^p(w)},
\]
where $\gamma_{p,q}=\max\{1/(p-1),(q-1)/(q-p)\}$. For $w\in A_1\cap RH_{q'}$,
\[
\|T_{P,\Omega}^*f\|_{L^{1,\infty}(w)}
\lesssim_{n,D,q}
\|\Omega\|_{L^{q,1}\log L}
[w]_{A_1}[w]_{RH_{q'}}[w^{q'}]_{A_\infty}
\|f\|_{L^1(w)}.
\]
\end{enumerate}
\end{corollary}

\subsection{Organization}~~

\Secref{sec:preliminaries} introduces the smooth dyadic truncations, spherical function spaces, stopping cube families, and the associated local function spaces. \Secref{prelim:sparse-principles} provides the sparse domination criteria for finitely truncated dyadic operators and dyadic maximal truncations.

\Secref{sec:main-proofs} first verifies two local testing conditions and, combined with the global \(L^2\) estimate, obtains the sparse bounds for the dyadic maximal truncations. From this, uniform sparse bounds for finitely truncated dyadic operators are derived, which are then passed to the principal value pairing via uniform \(L^r\) boundedness and density. The section subsequently compares the truncations outside the ball with the dyadic truncations to obtain sparse bounds for the maximal truncation taken over all positive radii, and based on this, proves quantitative weighted estimates.

\Secref{sec:auxiliary} first deduces the local block estimates by utilizing the decomposition into the main terms \(G_{j,s}\) and error terms \(E_{j,s}\), and then constructs this decomposition according to the phase types and dyadic scales. Finally, this section proves the global boundedness estimates for the dyadic maximal truncations used in \Secref{sec:main-proofs}.

\subsection{Notation}
\begin{itemize}[leftmargin=*,label={$\bullet$},topsep=3pt,itemsep=2pt,parsep=0pt,partopsep=0pt]

\item We write $A\lesssim B$ when $A\le CB$ and $A\eqsim B$ when both
inequalities hold. The notation $A\lesssim_{\alpha,\beta}B$ indicates
that the constant depend on $\alpha,\beta$.

\item 
For a cube $Q$, let $c_Q$ be its center and
$\ell(Q)$ its side length. Set $k_Q\coloneqq\log_2\ell(Q)$.
The dilation $aQ$ has the same center and side length $a\ell(Q)$.
We write $\widehat Q\coloneqq32Q$ and use $\mathbf1_Q$ for the indicator function of $Q$.

\item For a weight function $w(x)$ on $\mathbb R^n$ and $1\le r<\infty$, 
we define the norm or quasi-norm of the Lebesgue spaces $L^r(w)$ and $L^{r,\infty}(w)$ as follows:
\begin{align*}
\lVert f\rVert_{L^r(w)}
&\coloneqq \biggl(\int_{\mathbb R^n}|f(x)|^r w(x)\,dx\biggr)^{1/r},\\
\lVert f\rVert_{L^{r,\infty}(w)}
&\coloneqq \sup_{\lambda>0}\lambda
\biggl(\int_{\{x\in\mathbb R^n:\,|f(x)|>\lambda\}}w(x)\,dx\biggr)^{1/r}.
\end{align*}
When $w\equiv1$, we write $L^r$ and $L^{r,\infty}$ and abbreviate $\lVert f\rVert_{L^r}$ to $\lVert f\rVert_r$.

\item The Fourier transform is defined by
\begin{align*}
&\widehat f(\xi)\coloneqq\int_{\mathbb R^n}e^{-ix\cdot\xi}f(x)\,dx,
\qquad
f(x)=(2\pi)^{-n}\int_{\mathbb R^n}e^{ix\cdot\xi}\widehat f(\xi)\,d\xi.
\end{align*}

\item For $1\le p<\infty$, the $p$-Hardy--Littlewood maximal function is defined by
\begin{align*}
M_p h(x)
\coloneqq
\sup_{Q\ni x}
\biggl(\frac{1}{|Q|}\int_Q |h(y)|^p\,dy\biggr)^{1/p}.
\end{align*}

{\color{magenta}
}
\end{itemize}

\section{Preliminaries}\label{sec:preliminaries}

\subsection{Dyadic truncations}\label{global:sharp}~~

Recall the fixed nonnegative function $\phi \in C_c^\infty((1/2, 2))$ satisfying \eqref{eqdf:smooth_cutoff_function}, we define the following 
\begin{align*}
K_j^P(x,y)
&\coloneqq
e^{iP(x,y)}\frac{\Omega(x-y)}{|x-y|^n}\phi(2^{-j}|x-y|),\qquad x\ne y,\\
T_{j,\Omega}^P f(x)
&\coloneqq
\int_{\mathbb R^n}K_j^P(x,y)f(y)\,dy.
\end{align*}
For any $\mu, \nu \in \mathbb{Z}$, define the finite truncation by
\begin{align*}
\mathcal T_{P,\Omega}^{\mu,\nu} f(x) \coloneqq \sum_{\mu \leq j < \nu} T_{j,\Omega}^P f(x),
\end{align*}
when $\mu \ge \nu$, we take $\mathcal T_{P,\Omega}^{\mu,\nu} f(x)\coloneqq 0$.
For $f_1, f_2 \in L^{\infty}_c(\mathbb{R}^n)$, the bilinear form in \eqref{main:kernel-window} can be written as
\begin{align*}
\Lambda_\mu^\nu(f_1, f_2) 
= 
\int_{\mathbb{R}^n} \mathcal T_{P,\Omega}^{\mu,\nu} f_1(x) f_2(x) \, dx
=
\sum_{\mu \leq j < \nu} \iint K_j^P(x,y) f_1(y) f_2(x) \, dy \, dx.
\end{align*}
The corresponding dyadic maximal truncation is defined by
\[
\mathcal T_{P,\Omega}^{\max}f(x)=\sup_{\substack{\mu,\nu\in\mathbb Z\\\mu<\nu}}\biggl|\sum_{\mu\le j<\nu}T_{j,\Omega}^P f(x)\biggr|,
\]
which is consistent with the definition in \eqref{main:dyadicmax}.
For $f\in L^{\infty}_c(\mathbb{R}^n)$ and $\varepsilon > 0$, we denote
\[
T_{P,\Omega}^{\varepsilon}f(x)\coloneqq\int_{|x-y|>\varepsilon}e^{iP(x,y)}\frac{\Omega(x-y)}{|x-y|^n}f(y)\,dy.
\]

The following comparison allows us to apply the existing estimates for the maximal truncation operator in \eqref{eqdf:maximal} to the dyadic maximal truncation.
\begin{lemma}\label{prelim:truncation-comparison}
For $\Omega\in L^1(\mathbb S^{n-1})$ and $f\in L^{\infty}_c(\mathbb{R}^n)$, we have
\begin{align*}
\mathcal T_{P,\Omega}^{\max}f&\le C_\phi T_{P,\Omega}^{*}f,
\end{align*}
where $C_\phi\coloneqq 2\int_0^\infty|\phi'(u)|\,du$.
\end{lemma}
\begin{proof}
Fix integers $\mu < \nu$, and denote $\Phi_{\mu,\nu}(r) = \sum_{\mu \leq j < \nu} \phi(2^{-j}r)$. By the support property of $\phi$, $\Phi_{\mu,\nu}$ vanishes identically near the origin; hence $\Phi_{\mu,\nu}(r) = \int_0^r \Phi_{\mu,\nu}'(u) \, du$. Therefore, by Fubini's theorem
\begin{align*}
\left| \mathcal T_{P,\Omega}^{\mu,\nu} f(x) \right| 
&= 
\left| \int_{\mathbb{R}^n} e^{iP(x,y)} \frac{\Omega(x - y)}{|x - y|^n} \Phi_{\mu,\nu}(|x - y|) f(y) \, dy \right| 
\\&= 
\left| \int_{\mathbb{R}^n} e^{iP(x,y)} \frac{\Omega(x - y)}{|x - y|^n} \left( \int_0^{|x - y|} \Phi_{\mu,\nu}'(u) \, du \right) f(y) \, dy \right| 
\\&=
\left| \int_0^\infty \Phi_{\mu,\nu}'(u) T_{P,\Omega}^u f(x) \, du \right|
\\&\leq
\int_0^\infty \left| \Phi_{\mu,\nu}'(u) \right| \left| T_{P,\Omega}^u f(x) \right| \, du \\
&\leq T_{P,\Omega}^* f(x) \int_0^\infty \left| \Phi_{\mu,\nu}'(u) \right| \, du 
\\&\leq 
2 T_{P,\Omega}^* f(x) \int_0^\infty |\phi'(u)| \, du 
\\&= 
C_\phi T_{P,\Omega}^* f(x).
\end{align*}
Finally, taking the supremum over all integers $\mu < \nu$ yields \Lemref{prelim:truncation-comparison}..
\end{proof}

\subsection{Function spaces on the sphere}\label{prelim:spherical-spaces}~~

For a measurable function $u$ on $\mathbb{S}^{n-1}$, we define the Luxemburg norm by
\begin{align*}
\|u\|_{L \log L} := \inf \left\{ \lambda > 0 : \int_{\mathbb{S}^{n-1}} \frac{|u(\theta)|}{\lambda} \log \left( e + \frac{|u(\theta)|}{\lambda} \right) d\sigma(\theta) \leq 1 \right\}.
\end{align*}
Henceforth, we use the $L^{q,1} \log L$ quasi-norm defined in \eqref{main:angular}.

Let $1 < q < \infty$. For $u \in L^{q,1} \log L(\mathbb{S}^{n-1})$, we have
\begin{align}\label{global:gauge-Lq}
q\|u\|_q \leq q \int_0^\infty \sigma\{|u| > t\}^{1/q} dt \leq \|u\|_{L^{q,1} \log L},
\end{align}
and we claim that
\begin{align}\label{eq:LlogL_estimate}
\|u\|_{L\log L}\lesssim_n
\begin{cases}
\|u\|_{L^{q,1}\log L}, 
& u\in L^{q,1}\log L(\mathbb S^{n-1}),\quad 1<q<\infty,
\\
\|u\|_\infty, 
& u\in L^\infty(\mathbb S^{n-1}),
\end{cases}
\end{align}
where, the implicit constant is independent of $q$.

In fact, taking $\lambda > 0$ such that $\left[ \frac{u}{\lambda} \right]_{L^{q,1} \log L} \leq 1$.
By Minkowski's inequality and $\log(e + t) \geq 1$,
\begin{align*}
q \left\| \frac{u}{\lambda} \right\|_q \leq q \int_0^\infty \sigma\left\{ \left| \frac{u}{\lambda} \right| > t \right\}^{1/q} dt \leq \left[ \frac{u}{\lambda} \right]_{L^{q,1} \log L} \leq 1.
\end{align*}
Multiplying by $\lambda$ and taking the infimum, we obtain \eqref{global:gauge-Lq}.

For the case $u\in L^{q,1}\log L(\mathbb S^{n-1})$, $1<q<\infty$. 
Since the sphere has finite measure, for $E \subseteq \mathbb{S}^{n-1}$ we have $\sigma(E) \lesssim_n \sigma(E)^{1/q}$.
Thus
\begin{align*}
\int_{\mathbb{S}^{n-1}} \frac{|u|}{\lambda} \log \left( e + \frac{|u|}{\lambda} \right) d\sigma
&= 
\int_0^\infty \left( \log(e + t) + \frac{t}{e + t} \right) \sigma\left\{ \frac{|u|}{\lambda} > t \right\} dt 
\\&\lesssim_n
\int_0^\infty \log(e + t) \sigma\left\{ \frac{|u|}{\lambda} > t \right\}^{1/q} dt 
\leq \frac{C_n}{q}.
\end{align*}
Let $A_n \geq \max\{1, C_n\}$. Since $q > 1$,
\begin{align*}
\int_{\mathbb{S}^{n-1}} \frac{|u|}{A_n \lambda} \log \left( e + \frac{|u|}{A_n \lambda} \right) d\sigma 
\leq 
\frac{1}{A_n} \int_{\mathbb{S}^{n-1}} \frac{|u|}{\lambda} \log \left( e + \frac{|u|}{\lambda} \right) d\sigma \leq \frac{C_n}{A_n q} \leq 1.
\end{align*}
Therefore, by the definition of the Luxemburg norm, $\|u\|_{L \log L} \leq A_n \lambda$ holds.
Taking the infimum over all such $\lambda$ yields
\begin{align*}
\|u\|_{L \log L} \leq A_n \inf \left\{ \lambda > 0 : \left[ \frac{u}{\lambda} \right]_{L^{q,1} \log L} \leq 1 \right\} = A_n \|u\|_{L^{q,1} \log L}.
\end{align*}
where $A_n$ is independent of $q$.

For the case $u\in L^\infty(\mathbb S^{n-1})$. 
When $\|u\|_\infty = 0$, the conclusion holds trivially.
assume $\|u\|_\infty > 0$, and take
$\lambda = A_n \|u\|_\infty$, $A_n \geq \max\{1, \sigma(\mathbb{S}^{n-1}) \log(e + 1)\}$
Therefore,
\begin{align*}
\int_{\mathbb{S}^{n-1}} \frac{|u|}{\lambda} \log \left( e + \frac{|u|}{\lambda} \right) d\sigma 
\leq \frac{\sigma(\mathbb{S}^{n-1})}{A_n} \log \left( e + \frac{1}{A_n} \right) \leq \frac{\sigma(\mathbb{S}^{n-1}) \log(e + 1)}{A_n} \leq 1.
\end{align*}
Hence,
\begin{align*}
\|u\|_{L \log L} \leq \lambda = A_n \|u\|_\infty \lesssim_n \|u\|_\infty.
\end{align*}
Combining two cases above, we obtain \eqref{eq:LlogL_estimate}.

\subsection{Stopping collections and localized spaces}\label{subsec:Stopping_collections}~~

The stopping collections and localized spaces were initially introduced by Conde-Alonso, Culiuc, Di Plinio and Ou, in\cite[Section~2]{CDPO}. 
Di Plinio, Hyt\"onen and Li~\cite[Section~2]{DHL} adapted this framework to maximal truncations. 
We employ the definition of stopping collections given in the latter.

\begin{definition}[({\cite{DHL}} Stopping collections)]\label{def:stopping_collections}
Fix a dyadic lattice $\mathcal D$ in $\mathbb{R}^n$ and let $Q\in\mathcal D$ be a fixed dyadic cube.
A collection  $\mathcal Q\subseteq\mathcal D$ of dyadic cubes is called a \emph{stopping collection with top cube $Q$} if the following conditions hold.
\begin{enumerate}[label=\textup{(\roman*)},leftmargin=2em]
\item The cubes in $\mathcal Q$ are contained in $3Q$ and have pairwise disjoint interiors:
\[
L\subseteq 3Q\quad(L\in\mathcal Q),\qquad
\operatorname{int}(L)\cap\operatorname{int}(L')=\varnothing
\quad(L,L'\in\mathcal Q,\ L\ne L').
\]

\item The cubes satisfy the separation conditions:
\begin{equation}\label{eqdf:stopping}
\begin{gathered}
3L\cap3L'\ne\varnothing
\quad\Longrightarrow\quad |k_L-k_{L'}|\le 8
\quad(L,L'\in\mathcal Q),\\
\bigcup_{\substack{L\in\mathcal Q\\3L\cap2Q\ne\varnothing}}9L
\subseteq \operatorname{sh}\mathcal Q
\coloneqq \bigcup_{L\in\mathcal Q}L.
\end{gathered}
\end{equation}
\end{enumerate}
\end{definition}
Here $\operatorname{sh}\mathcal Q$ denotes the union of the stopping cubes. 

Throughout the paper, we use the stopping collections of \hyperref[def:stopping_collections]{Definition~\ref*{def:stopping_collections}}. The stopping collections in \cite[Section~2]{CDPO} satisfy
\[
|k_L-k_{L'}|\ge8 \quad\Longrightarrow\quad 7L\cap7L'=\varnothing.
\]
This condition is stronger than the corresponding condition in \hyperref[def:stopping_collections]{Definition~\ref*{def:stopping_collections}}.
Hence the localized function spaces and uniform estimates below also apply to them.

\begin{definition}[({\cite{CDPO}} Localized function spaces)]
Let $\mathcal Q$ be a stopping collection with top cube $Q$ and let $1\le p\le\infty$. Set
\[
\mathcal Y_p(\mathcal Q)
\coloneqq
\bigl\{h\in L^p(\mathbb R^n):
\operatorname{supp}h\subseteq 3Q,\ 
\|h\|_{\mathcal Y_p(\mathcal Q)}<\infty\bigr\},
\]
where we take $\widehat L=32L$ and
\begin{align}\label{prelim:Y}
\|h\|_{\mathcal Y_p(\mathcal Q)}
\coloneqq
\begin{cases}
\displaystyle
\max\Bigl\{
\|h\mathbf1_{\mathbb R^n\setminus\operatorname{sh}\mathcal Q}\|_\infty,\,
\sup_{L\in\mathcal Q}\inf_{z\in\widehat L}M_p h(z)
\Bigr\}, & 1\le p<\infty,\\[3pt]
\|h\|_\infty, & p=\infty.
\end{cases}
\end{align}
We next define the space of local blocks by
\begin{align}\label{prelim:X}
\mathcal X_p(\mathcal Q)
\coloneqq
\Biggl\{b\in\mathcal Y_p(\mathcal Q):
b=\sum_{L\in\mathcal Q}b_L,\ 
\operatorname{supp}b_L\subseteq L\quad(L\in\mathcal Q)
\Biggr\}.
\end{align}
The corresponding subspace with mean-zero blocks is given by
\[
\dot{\mathcal X}_p(\mathcal Q)
\coloneqq
\biggl\{b\in\mathcal X_p(\mathcal Q):
\int_L b_L(y)\,dy=0\quad(L\in\mathcal Q)
\biggr\}.
\]
Both subspaces inherit the norm of $\mathcal Y_p(\mathcal Q)$. We omit $\mathcal Q$ from the notation when the stopping collection is clear from the context.
\end{definition}

We first present the basic estimates for the local norms.
Let \(1 \leq r < \infty\) and \(h \in \mathcal{Y}_{r}\). 
For $L \in \mathcal{Q}$ and $z \in \widehat{L}$, choose a cube \(R_{L,z}\) centered at \(z\) that contains \(3L\) and satisfies $|R_{L,z}| \leq C_n|L|$. By the definition of the maximal function,
\begin{align*}
\int_{3L} |h(x)|^r dx \leq \int_{R_{L,z}} |h(x)|^r dx \leq |R_{L,z}|(M_rh(z))^r \lesssim_n |L|(M_rh(z))^r.
\end{align*}
Taking the infimum over \(z \in \widehat{L}\), and combining this with the \(L^\infty\) control on \(3Q \setminus \operatorname{sh} \mathcal{Q}\) and \(\sum_{L \in \mathcal{Q}} |L| \leq |3Q|\), we obtain
\begin{align}\label{global:local-Y}
\|h\mathbf{1}_{3L}\|_r \lesssim_n |L|^{1/r}\|h\|_{\mathcal{Y}_r}, \qquad \|h\mathbf{1}_{3Q}\|_r \lesssim_n |Q|^{1/r}\|h\|_{\mathcal{Y}_r}.
\end{align}
For $b\in\mathcal X_1$, $|L\cap L'|=0$ for $L\ne L'$ implies $b_L=b\mathbf1_L$ a.e. Taking $r=1$ and summing over $L$, we obtain
\begin{align}\label{joint:local-mass}
\|b_L\|_1 \lesssim_n |L| \|b\|_{\mathcal{X}_1}, \qquad \sum_{L \in \mathcal{Q}} \|b_L\|_1 \lesssim_n |Q| \|b\|_{\mathcal{X}_1}.
\end{align}

We next define the localized form used in the sparse domination principles.
Fix a finite integer interval \(J_0\). Let $a, b : \mathbb{R}^n \to \mathbb{Z}$ and $\zeta : \mathbb{R}^n \to \mathbb{C}$ be measurable functions with $|\zeta| \leq 1$. 
Denote $\ell = (a, b, \zeta)$, and set
\begin{align*}
\chi_j(x) := \zeta(x)\mathbf{1}_{\{j \in J_0 : a(x) \leq j < b(x)\}}.
\end{align*}
Fix $J_0$ and $\ell$, and let $R\in\mathcal D$ be an arbitrary cube. We use the same $J_0$ and $\ell$ for $R=Q$ and $R=L$ with $L\in\mathcal Q$, $L\subseteq Q$, and define
\begin{align}\label{global:local-selector}
&\begin{aligned}
\Lambda_R^\ell(f, g) 
&:= 
\sum_{j < k_R} \int_{3R} \chi_j(x)T_{j, \Omega}(f\mathbf{1}_R)(x)g(x) \, dx
=
\Lambda_R^\ell(f\mathbf1_R,g\mathbf1_{3R}), 
\\
\Lambda_{\mathcal{Q}}^\ell(f, g) 
&:= 
\Lambda_Q^\ell(f, g) - \sum_{\substack{L \in \mathcal{Q} \\ L \subsetneq Q}} \Lambda_L^\ell(f, g)
=
\Lambda_{\mathcal Q}^\ell(f\mathbf1_Q,g\mathbf1_{3Q}).
\end{aligned}
\end{align}
When the endpoints \(\mu < \nu\) are fixed, taking $J_0 = [\mu, \nu) \cap \mathbb{Z}$ and \(\ell = (\mu, \nu, 1)\) yields the local form corresponding to the finite truncation.

We finally present the single-scale estimate from \cite[Lemma~3.1]{CDPO} adapted to the annular decomposition of this paper.
\begin{lemma}\label{prelim:single-scale}
Let $1 < q \leq \infty$, $\Theta \in L^q(\mathbb{S}^{n-1})$.
Fix $s \in \mathbb{Z}_{\geq 0}$. If $h \in L^{q'}_{\text{loc}}(\mathbb{R}^n)$, $L \in \mathcal{Q}$, and $j = k_L + s$, then
\begin{align}\label{joint:annular-size}
\int_{\mathbb{R}^n} |\Theta(x - y)k_j(x - y)||h(x)| \, dx \lesssim_{n, \phi} \|\Theta\|_q M_{q'} h(z), \quad y \in L, \ z \in \widehat{L}.
\end{align}
For any $\mathcal{A} \subseteq \mathcal{Q}$ and blocks satisfying
$b_L \in L^1(\mathbb{R}^n)$ with $ \operatorname{supp} b_L \subseteq L$, we have
\begin{align}\label{prelim:single-scale-blocks}
&\sum_j \sum_{\substack{L \in \mathcal{A} \\ k_L = j - s}}
\int_{\mathbb{R}^n}
\int_{L} 
|\Theta(x - y)k_j(x - y)b_L(y)||h(x)| \, dy \, dx\notag\\
&\qquad\lesssim_{n, \phi} 
\|\Theta\|_q \sum_{L \in \mathcal{A}} \|b_L\|_1 \inf_{z \in \widehat{L}} M_{q'} h(z).
\end{align}
Furthermore, if 
$b = \sum_{L \in \mathcal{Q}} b_L \in \mathcal{X}_1$ and $h \in \mathcal{Y}_{q'}$, we have
\begin{align}\label{prelim:single-scale-local}
\sum_j \sum_{\substack{L \in \mathcal{A} \\ k_L = j - s}} 
\int_{\mathbb{R}^n}
\int_{L} 
|\Theta(x - y)k_j(x - y)b_L(y)||h(x)| \, dy \, dx
\lesssim_{n, \phi} \|\Theta\|_q |Q| \|b\|_{\mathcal{X}_1} \|h\|_{\mathcal{Y}_{q'}}.
\end{align}
The constants are uniform with respect to $q, s$, where $q' = 1$ when $q = \infty$. We do not require $\Theta$ or $b_L$ to have vanishing mean.
\end{lemma}
\begin{proof}
Fix $y \in L$, $z \in \widehat{L}$, and take a cube \(R_{j, z}\) centered at \(z\) with \(\ell(R_{j,z})=40 \cdot 2^j\).
By $\widehat{L} = 32L$ and $\ell(L) = 2^{j-s} \leq 2^j$, we have
\begin{align*}
\operatorname{supp}(k_j(\cdot - y)) \subseteq B(y, 2^{j+1}) \subseteq R_{j, z},
\end{align*}
Integration in polar coordinates yields $\|\Theta k_j\|_q \lesssim_{n,\phi} 2^{-jn/q'} \|\Theta\|_q$. By Hölder's inequality,
\begin{align*}
\int_{\mathbb{R}^n} |\Theta(x - y)k_j(x - y)||h(x)| \, dx 
\leq 
\|\Theta k_j\|_q |R_{j,z}|^{1/q'} M_{q'} h(z) 
\lesssim_{n,\phi} 
\|\Theta\|_q M_{q'} h(z).
\end{align*}
This proves \eqref{joint:annular-size}. Taking the infimum over $z\in\widehat L$, integrating against $|b_L(y)|$, and summing over $L\in\mathcal A$ gives \eqref{prelim:single-scale-blocks}, since $j=k_L+s$ is uniquely determined by $L$.
When $b \in \mathcal{X}_1, h \in \mathcal{Y}_{q'}$,
\begin{align*}
\sum_{L \in \mathcal{A}} \|b_L\|_1 \inf_{z \in \widehat{L}} M_{q'} h(z) \leq 
\|h\|_{\mathcal{Y}_{q'}} \sum_{L \in \mathcal{A}} \|b_L\|_1 \lesssim_n 
|Q| \|b\|_{\mathcal{X}_1} \|h\|_{\mathcal{Y}_{q'}},
\end{align*}
which yields \eqref{prelim:single-scale-local}.
\end{proof}

\subsection{Sparse domination principles}\label{prelim:sparse-principles}~~

As the localized bilinear forms defined 
in \eqref{global:local-selector}, 
this section presents the sparse domination criteria for fixed finite truncations and dyadic maximal truncations, respectively.

By the kernel decomposition, for $1<q\le\infty$ and $\Omega\in L^q(\mathbb S^{n-1})$,
\begin{align}\tag{SS}\label{prelim:SS}
&\begin{aligned}
\operatorname{supp}K_j
&\subseteq
\{(x,y):2^{j-1}<|x-y|<2^{j+1}\},
\\
[K]_{0,q}
\coloneqq
\sup_{j\in\mathbb Z}2^{(j+1)n/q'}
&\sup_{x\in\mathbb R^n}
\bigl(\|K_j(x,x+\cdot)\|_q+\|K_j(x+\cdot,x)\|_q\bigr)
\lesssim_{n,\phi}\|\Omega\|_q .
\end{aligned}
\end{align} 
For the fixed finite truncations $\mathcal T_{P,\Omega}^{\mu,\nu}$,
we require \eqref{global:all-strong} hold for some $1<r<\infty$
\begin{align}\tag{T}\label{global:all-strong}
&C_T(r)\coloneqq\sup_{\mu<\nu}
\|\mathcal T_{P,\Omega}^{\mu,\nu}\|_{L^r\to L^r}<\infty,\qquad 1<r<\infty.
\end{align}
We also need the following local testing. 
Fix $1 \le p_1,p_2 < \infty$, there exists a constant \(C_L\) such that
\begin{align}
&|\Lambda_{\mathcal Q}^{\ell}(b,h)|
\le 
C_L|Q|\|b\|_{\dot{\mathcal X}_{p_1}}\|h\|_{\mathcal Y_{p_2}},
\tag{\ensuremath{\mathrm L_1}}\label{global:local-first}
\\
&|\Lambda_{\mathcal Q}^{\ell}(h,b)|
\le 
C_L|Q|\|h\|_{\mathcal Y_\infty}\|b\|_{\mathcal X_{p_2}}.
\tag{\ensuremath{\mathrm L_2}}\label{global:local-second}
\end{align}
\eqref{global:local-first} and \eqref{global:local-second} hold uniformly over all dyadic lattices $\mathcal D$, top cubes $Q$, stopping collections $\mathcal Q$, and measurable linearizations $\ell$, with constants independent of the finite index interval $J_0$.
For $(p_1,p_2)=(1,p)$ and $\Omega$ as in \Thmref{thm:maximal}, the testing constant will satisfy
\begin{align}\label{prelim:test-constant}
&C_L\lesssim_{n,D,\phi} p'
\begin{cases}
\|\Omega\|_{L^{q,1}\log L},&1<q<\infty,\quad q'\le p<\infty,
\\
\|\Omega\|_\infty,&1<p<\infty .
\end{cases}
\end{align}
\begin{lemma}[{\cite[Theorem~C]{CDPO}}]\label{prelim:fixed-sparse}
Let $\Lambda$ be a bilinear form satisfying \eqref{prelim:SS}, \eqref{global:all-strong}, \eqref{global:local-first}, and \eqref{global:local-second}.
If $1\le p_1,p_2 < \infty$, then
\begin{align*}
&\sup_{\mu<\nu}|\Lambda_\mu^\nu(f_1,f_2)|
\lesssim_n \bigl(C_T(r)+C_L\bigr)
\sup_{\mathcal S}\operatorname{PSF}_{\mathcal S}^{p_1,p_2}(f_1,f_2).
\end{align*}
holds for any compactly supported functions $f_j\in L^{p_j}(\mathbb{R}^n)$ with $j=1,2$.
\end{lemma}
Di Plinio, Hytönen, and Li extended \Lemref{prelim:fixed-sparse} to maximal truncations.
\begin{lemma}[{\cite[Theorem~3.3]{DHL}}]\label{prelim:maximal-sparse}
Assume \eqref{prelim:SS} holds at \(q = \infty\), \(\mathcal T_{P,\Omega}^{\max}\) is bounded on \(L^2\), and \eqref{global:local-first} and \eqref{global:local-second} hold uniformly for all the above linearizations. 
If $1\le p_1,p_2 < \infty$, then
\begin{align*}
&\int_{\mathbb R^n}\mathcal T_{P,\Omega}^{\max} f_1\,|f_2|
\lesssim_n (\|\mathcal T_{P,\Omega}^{\max}\|_{L^2\to L^2}+C_L)
\sup_{\mathcal S}\operatorname{PSF}_{\mathcal S}^{p_1,p_2}(f_1,f_2).
\end{align*}
holds for any compactly supported functions $f_j\in L^{p_j}(\mathbb{R}^n)$ with $j=1,2$.
\end{lemma}

To align with the scale conventions in Conde-Alonso, Culiuc, Di Plinio, and Ou \cite[Theorem~C]{CDPO}, as well as in Di Plinio, Hytönen, and Li \cite[Theorem~3.3]{DHL},
Within the same finite range of scales, the normalized localized form in \cite[(3.5)]{DHL} corresponds to $|Q|^{-1}\Lambda_{\mathcal Q}^{(t_1, t_2, 1)}$. 
Furthermore, since $\dot{\mathcal{X}}_{p_2} \subseteq \mathcal{X}_{p_2}$, the second local testing condition in this paper satisfies the requirements on the second local testing condition in both \cite[Theorem~C]{CDPO} and \cite[Theorem~3.3]{DHL}.

\section{Proofs of the main theorems}\label{sec:main-proofs}~~


We first prove sparse domination for the dyadic maximal truncation. For bounded $\Omega$, we apply the maximal criterion in \Secref{prelim:sparse-principles} using the support and size condition \eqref{prelim:SS}, the maximal $L^2$ bound \eqref{global:bg-bounded}, and the localized estimates \eqref{global:local-first} and \eqref{global:local-second}. We then pass to finite $q$ by approximation. The dyadic estimate gives the maximal bound over all positive radii and the bound for finite dyadic truncations. The latter passes to the principal-value pairing by the uniform $L^r$ bound \eqref{global:all-strong} and density.

\subsection{Localized estimates and dyadic sparse domination}\label{global:sparse-proof}~~

We first verify \eqref{global:local-first}. 
We group the blocks in \eqref{global:gap-identity} according to the scale difference \(s = j - k_L\). \Lemref{global:block-estimate} provides the required phase-adapted block estimates, the proof of which is given in \Secref{aux:proofs}.

Fix a dyadic grid $\mathcal{D}$, and take top cube $Q \in \mathcal{D}$. 
Let $\mathcal{Q} \subseteq \mathcal{D}$ be a family of cubes with pairwise disjoint interiors such that every $L \in \mathcal{Q}$ is contained in $3Q$. 
Given $\alpha \geq 0$, for each $L \in \mathcal{Q}$ asssume
\begin{align}\label{core:blocks}
\operatorname{supp} b_L \subseteq L, \quad \|b_L\|_1 \leq \alpha|L|. 
\end{align}
Fix a nonnegative integer \(C_0\). For each integer \(s \geq 0\), choose a subfamily \(\mathcal{Q}_s \subseteq \mathcal{Q}\) such that every \(L \in \mathcal{Q}_s\) satisfies \(k_L + s \leq k_Q + C_0\). Denote
\begin{align*}
B_{j-s} = \sum_{\substack{L \in \mathcal{Q} \\ k_L = j-s}} b_L, \quad B_{j-s}^s = \sum_{\substack{L \in \mathcal{Q}_s \\ k_L = j-s}} b_L.
\end{align*}
Here and below, \(\sup_I\) is taken over all nonempty finite intervals of integers \(I\).

\begin{lemma}\label{global:block-estimate}
Let $n, D, P, \phi$ be as in \Thmref{thm:sparse_domain}.
Assume each block $b_L$ satisfies \eqref{core:blocks} and the phase-adapted cancellation condition \eqref{eqdf:adapted_moment}. 
Then for any $h \in \mathcal{Y}_p$, we have
\begin{align*}
&\sum_{s \ge 0} \int_{3Q} \sup_I \left| \sum_{j \in I} T_{j, \Omega} B_{j-s}^s \right| |h| \, dx
\le 
C p' \alpha |Q| \|h\|_{\mathcal{Y}_p}
\begin{cases}
\|\Omega\|_{L^{q,1} \log L}, &1 < q < \infty, \quad q' \le p < \infty \\
\|\Omega\|_\infty, &1 < p < \infty.
\end{cases}
\end{align*}
The constant $C$ depends only on $n, D, \phi, C_0$, and is uniform with respect to the choice of the subfamilies $\mathcal{Q}_s$.
\end{lemma}
The following estimate provides the $L^2$ bound for the dyadic maximal truncation, and is also used to derive the local $L^{p'}$ bound. The proof is given in \Secref{aux:background}.

\begin{lemma}\label{global:bg-lemma}
Let $n,D,P$ and $\phi$ be as in \Thmref{thm:sparse_domain}, and let the kernel $u\in L^1(\mathbb S^{n-1})$ satisfy $\int_{\mathbb S^{n-1}}u\,d\sigma=0$.

\begin{enumerate}[label=\textup{(\roman*)},leftmargin=2em]
\item If $u\in L^\infty(\mathbb S^{n-1})$, then
\begin{align}\label{global:bg-bounded}
\left\{
\begin{aligned}
\|\mathcal T_{P,u}^{\max}\|_{L^2\to L^2}
&\lesssim \|u\|_\infty,\\
\|\mathcal T_{P,u}^{\max}\|_{L^r\to L^{r,\infty}}
&\lesssim r\|u\|_\infty,
\qquad 2\le r<\infty.
\end{aligned}
\right.
\end{align}

\item If $u\in L\log L(\mathbb S^{n-1})$, then
\begin{align}\label{global:bg-lux}
\|\mathcal T_{P,u}^{\max}\|_{L^2\to L^2}
\lesssim \|u\|_{L\log L}.
\end{align}

\item For $2\le r<\infty$, we have
\begin{align}\label{global:bg-lorentz}
\|\mathcal T_{P,u}^{\max}\|_{L^r\to L^r}
\lesssim r^2\int_0^\infty \sigma\{|u|>t\}^{1/r}\,dt
\end{align}
whenever the integral is finite.
\end{enumerate}
The implicit constants depend only on $n,D,\phi$.
\end{lemma}

\begin{lemma}\label{global:local-moment}
Let $n$, $P$, $\Omega$ and $\phi$ be as in \Thmref{thm:sparse_domain}. For every cube $R$ and bounded $u$, we have
\begin{align*}
\|\mathcal{T}_{P,\Omega}^{\max}(u\mathbf{1}_R)\|_{L^{p'}(3R)} \leq C p' |R|^{1/p'} \|u\|_\infty 
\begin{cases}
\|\Omega\|_{L^{q,1} \log L}, &1 < q < \infty, \quad q' \le p < \infty \\
\|\Omega\|_\infty, &1 < p < \infty.
\end{cases}
\end{align*}
The constant $C$ depends only on $n, D, \phi$.
\end{lemma}
\begin{proof}
If $\Omega \in L^\infty$, taking $r = 2p'$ in the weak-type estimate of \Lemref{global:bg-lemma}(i), we obtain~\cite[Section~3.6]{Wu2026}
\begin{align*}
\|\mathcal{T}_{P,\Omega}^{\max}(u\mathbf{1}_R)\|_{L^{p'}(3R)} 
\lesssim
|3R|^{1/(2p')} \|\mathcal{T}_{P,\Omega}^{\max}(u\mathbf{1}_R)\|_{L^{2p',\infty}} 
\lesssim
p' \|\Omega\|_\infty |R|^{1/p'} \|u\|_\infty.
\end{align*}
If $\Omega \in L^{q,1}\log L$, then $p' \leq q$. 
When $p' \leq 2$, by Hölder's inequality, \Lemref{global:bg-lemma}(ii), and \eqref{eq:LlogL_estimate},
\begin{align*}
\|\mathcal{T}_{P,\Omega}^{\max}(u\mathbf{1}_R)\|_{L^{p'}(3R)} 
\leq 
|3R|^{1/p' - 1/2} \|\mathcal{T}_{P,\Omega}^{\max}(u\mathbf{1}_R)\|_2 
\lesssim 
\|\Omega\|_{L^{q,1}\log L} |R|^{1/p'} \|u\|_\infty.
\end{align*}
When $2 < p' \leq q$, taking $r = p'$ in \Lemref{global:bg-lemma}(iii). By $1/p' \geq 1/q$ and \eqref{global:gauge-Lq}, we obtain
\begin{align*}
\|\mathcal{T}_{P,\Omega}^{\max}(u\mathbf{1}_R)\|_{L^{p'}(3R)} &\lesssim (p')^2 |R|^{1/p'} \|u\|_\infty \int_0^\infty \sigma\{|\Omega| > t\}^{1/p'} dt \\
&\lesssim \frac{(p')^2}{q} \|\Omega\|_{L^{q,1}\log L} |R|^{1/p'} \|u\|_\infty \\
&\leq p' \|\Omega\|_{L^{q,1}\log L} |R|^{1/p'} \|u\|_\infty.\qedhere
\end{align*}
\end{proof}

We verify \eqref{global:local-first} and \eqref{global:local-second} using the block estimate from \Lemref{global:block-estimate} and the local $L^{p'}$ bound from \Lemref{global:local-moment}.
\begin{lemma}\label{global:local-lemma}
Let $n$, $P$, $\Omega$ and $\phi$ be as in \Thmref{thm:sparse_domain}, taking $(p_1, p_2) = (1, p)$.
For any $\mathcal{Q}$ satisfying \eqref{eqdf:stopping}, finite index interval and  $\ell$, 
the local form $\Lambda_{\mathcal{Q}}^\ell$ defined by \eqref{global:local-selector} satisfies \eqref{global:local-first} and \eqref{global:local-second}. 
The common constant \(C_L\) for \eqref{global:local-first} and \eqref{global:local-second} can be taken as
\begin{align*}
C_L = C p' 
\begin{cases}
\|\Omega\|_{L^{q,1}\log L}, & 1 < q < \infty, \quad q' \leq p < \infty, \\
\|\Omega\|_\infty, & 1 < p < \infty,
\end{cases}
\end{align*}
where $C$ depends only on $n, D, \phi$.
\end{lemma}
\begin{proof}
Take a bounded function $u$ and $h \in \mathcal{Y}_p$. 
Let $R = Q$, $R = L$ be a stopping cube contained in $Q$. 
By the support property in \eqref{global:local-selector} and Hölder's inequality,
\begin{align*}
|\Lambda_R^\ell(u, h)| \le \|\mathcal T_{P,\Omega}^{\max}(u\mathbf{1}_R)\|_{L^{p'}(3R)} \|h\|_{L^p(3R)}.
\end{align*}
By \Lemref{global:local-moment} and \eqref{global:local-Y}, taking the sum of terms in \eqref{global:local-selector}, and using $\sum_{L \subseteq Q} |L| \le |Q|$, we obtain
\begin{align}\label{global:bounded-difference}
|\Lambda_{\mathcal{Q}}^\ell(u, h)| \lesssim p' |Q| \|u\|_\infty \|h\|_{\mathcal{Y}_p}
\begin{cases}
\|\Omega\|_{L^{q,1} \log L}, & 1 < q < \infty, \quad q' \le p < \infty \\
\|\Omega\|_\infty, & 1 < p < \infty.
\end{cases}
\end{align}

We next verify the condition \eqref{global:local-first}.
Taking a finite sum of blocks $b = \sum_{L \in \mathcal{Q}} b_L \in \dot{\mathcal{X}}_1$. By the dyadic nesting and \eqref{eqdf:stopping}, only the blocks with $L \subseteq Q$ contribute. For such $L$, when $j < k_L$, the parent and child terms in \eqref{global:local-selector} use the same $\chi_j$, and $T_{j,\Omega}b_L$ is supported in \(3L\); hence, these terms cancel out. Thus
\begin{align}\label{global:gap-identity}
\Lambda_{\mathcal{Q}}^\ell(b, h) = \sum_{\substack{L \in \mathcal{Q} \\ L \subseteq Q}} \sum_{k_L \le j < k_Q} \int_{3Q} \chi_j(x) T_{j,\Omega} b_L(x) h(x) \, dx.
\end{align}
To ensure that each block satisfies the phase cancellation condition in \Lemref{global:block-estimate}, we set
\begin{align*}
g_L(y) = \frac{e^{-iP(c_L, y)} \mathbf{1}_L(y)}{|L|} \int_L e^{iP(c_L, z)} b_L(z) \, dz, \quad b_L^\natural = b_L - g_L.
\end{align*}
By definition, $b_L^\natural$ satisfies \eqref{eqdf:adapted_moment}, and $\|b_L^\natural\|_1 \le 2\|b_L\|_1$. Since the supports of the $g_L$'s are pairwise disjoint, by \eqref{joint:local-mass} we obtain
\begin{align*}
\left\| \sum_L g_L \right\|_\infty \le \sup_{L \in \mathcal{Q}} \frac{\|b_L\|_1}{|L|} \lesssim \|b\|_{\mathcal{X}_1}.
\end{align*}
Apply \eqref{global:gap-identity} to $\sum_L b_L^\natural$, group by $s = j - k_L$, and take
\begin{align*}
\mathcal{Q}_s = \{L \in \mathcal{Q} : L \subseteq Q, k_L + s < k_Q\}.
\end{align*}
For each $x$, the indices selected by $\chi_j(x)$ form an interval or the empty set. Since $|\zeta| \le 1$, the contribution of each group can be controlled by the supremum over intervals in \Lemref{global:block-estimate}. Taking $C_0 = 0$ and applying \Lemref{global:block-estimate} with $\|b_L^\natural\|_1 \lesssim |L|\|b\|_{\mathcal{X}_1}$. The correction term $\sum_L g_L$ is then controlled by \eqref{global:bounded-difference}. Therefore
\begin{align*}
|\Lambda_{\mathcal{Q}}^\ell(b, h)| 
\le 
\left| \Lambda_{\mathcal{Q}}^\ell \left( \sum_L b_L^\natural, h \right) \right| + \left| \Lambda_{\mathcal{Q}}^\ell \left( \sum_L g_L, h \right) \right| 
\le 
C_L |Q| \|b\|_{\mathcal{X}_1} \|h\|_{\mathcal{Y}_p},
\end{align*}
where \(C_L\) can be chosen as stated in \Lemref{global:local-lemma}. This proves \eqref{global:local-first} for the case of finite sums of blocks.

Pass from finite sums of blocks to countable sums of blocks. Take $b^{(N)}$ to be the finite partial sums formed by successively incorporating all blocks. By \eqref{joint:local-mass} and the disjointness of the supports of the blocks,
\begin{align*}
\sum_{L \in \mathcal{Q}} \|b_L\|_1 < \infty \implies \|b - b^{(N)}\|_1 \to 0, \quad |b^{(N)}| \leq |b| \implies \|b^{(N)}\|_{\mathcal{X}_1} \leq \|b\|_{\mathcal{X}_1}.
\end{align*}
By \eqref{global:local-selector}, Young's inequality, and the pairwise disjoint interiors of the stopping subcubes,
\begin{align*}
|\Lambda_{\mathcal{Q}}^\ell(b - b^{(N)}, h)| 
&\leq 
\left( \sum_{j \in J_0} \|\Omega k_j\|_{p'} \right) \|h\|_p \left( \|(b - b^{(N)})\mathbf{1}_Q\|_1 + \sum_{\substack{L \in \mathcal{Q} \\ L \subsetneq Q}} \|(b - b^{(N)})\mathbf{1}_L\|_1 \right) 
\\&\leq 
2 \left( \sum_{j \in J_0} \|\Omega k_j\|_{p'} \right) \|h\|_p \|b - b^{(N)}\|_1 \longrightarrow 0.
\end{align*}
where \(J_0\) is finite, and \(\Omega k_j \in L^{p'}\) holds under both kernel conditions. Therefore,
\begin{align*}
|\Lambda_{\mathcal{Q}}^\ell(b, h)| = \lim_{N \to \infty} |\Lambda_{\mathcal{Q}}^\ell(b^{(N)}, h)| \leq C_L |Q| \|b\|_{\mathcal{X}_1} \|h\|_{\mathcal{Y}_p},
\end{align*}
which yields \eqref{global:local-first}.

We finally verify \eqref{global:local-second}.
Taking $h \in \mathcal{Y}_\infty$ and $b \in \mathcal{X}_p \subseteq \mathcal{Y}_p$ in \eqref{global:bounded-difference}, we obtain
\begin{align*}
|\Lambda_{\mathcal{Q}}^\ell(h, b)| \leq C_L |Q| \|h\|_\infty \|b\|_{\mathcal{Y}_p} = C_L |Q| \|h\|_{\mathcal{Y}_\infty} \|b\|_{\mathcal{X}_p}.
\end{align*}
\end{proof}

\Lemref{global:local-lemma} provides \eqref{global:local-first} and \eqref{global:local-second}. When $\Omega \in L^\infty(\mathbb{S}^{n-1})$, we apply \Lemref{prelim:maximal-sparse}. For the case of finite $q$, we approximate $\Omega$ by $\Omega_N \in L^\infty(\mathbb{S}^{n-1})$ with $\int_{\mathbb{S}^{n-1}} \Omega_N d\sigma = 0$.

Let $f, g \in L_c^\infty(\mathbb{R}^n)$. For any $\eta$-sparse family $\mathcal{S}$, from $|E_Q| \geq \eta|Q|$ and the pairwise disjointness of the $E_Q$'s, we obtain
\begin{align*}
\operatorname{PSF}_{\mathcal{S}}^{1,p}(f,g) \leq \eta^{-1} \sum_{Q \in \mathcal{S}} \int_{E_Q} M_1 f M_p g \, dx \leq \eta^{-1} \int_{\mathbb{R}^n} M_1 f M_p g \, dx < \infty.
\end{align*}

\begin{lemma}\label{global:dyadic-sparse-lemma}
Let $n, P, \Omega, \phi$ be as in \Thmref{thm:sparse_domain}. Then for any $f, g \in L_c^\infty(\mathbb{R}^n)$, we have
\begin{align*}
\int_{\mathbb{R}^n} \mathcal{T}_{P,\Omega}^{\max} f(x) |g(x)| \, dx 
\leq 
C p' \sup_{\mathcal{S}} \operatorname{PSF}_{\mathcal{S}}^{1,p}(f,g)
\begin{cases}
\|\Omega\|_{L^{q,1} \log L}, & 1 < q < \infty, \quad q' \leq p < \infty, \\
\|\Omega\|_\infty, & 1 < p < \infty.
\end{cases}
\end{align*}
where $C$ depends only on $n, D, \phi$.
\end{lemma}
\begin{proof}
Assume $\Omega \in L^\infty(\mathbb{S}^{n-1})$. Fix a nonempty finite integer interval $J = [j_-, j_+) \cap \mathbb{Z}$, and define
\begin{align*}
\mathcal{T}_{P,\Omega}^{\max,J} f(x) = \max_{\substack{j_- \le \mu < \nu \leq j_+ \\ \mu, \nu \in \mathbb{Z}}} \left| \sum_{\mu \le j < \nu} T_{j,\Omega}^P f(x) \right|.
\end{align*}
After setting the kernels outside $J$ to zero, the resulting kernel family still satisfies \eqref{prelim:SS} for $q = \infty$.
By $\mathcal{T}_{P,\Omega}^{\max,J} f \le \mathcal{T}_{P,\Omega}^{\max} f$ and \Lemref{global:bg-lemma}(i), we obtain the $L^2$ bound on finite windows.

Take $J_0 = J$. \Lemref{global:local-lemma} yields, for all $\ell = (a, b, \zeta)$,
\begin{align*}
\sup_\ell |\Lambda_{\mathcal{Q}}^\ell(v, h)| &\le C_L |Q| \|v\|_{\mathcal{X}_1} \|h\|_{\mathcal{Y}_p}, \quad v \in \dot{\mathcal{X}}_1, \quad h \in \mathcal{Y}_p, \\
\sup_\ell |\Lambda_{\mathcal{Q}}^\ell(h, v)| &\le C_L |Q| \|h\|_{\mathcal{Y}_\infty} \|v\|_{\mathcal{X}_p}, \quad h \in \mathcal{Y}_\infty, \quad v \in \mathcal{X}_p.
\end{align*}
In particular, taking $\zeta = 1$ and dividing by $|Q|$, we obtain the normalized testing required in \Lemref{prelim:maximal-sparse}~\cite[(3.6)]{DHL}. The second condition also applies to $\mathcal{X}_p \subseteq \mathcal{Y}_p$.
Denote the nonempty integer subintervals of $J$ in a fixed order as $I_m = [a_m, b_m) \cap \mathbb{Z}, 1 \le m \le N$. Let
\begin{align*}
W_m(x) = \sum_{j \in I_m} T_{j,\Omega}^P f(x), \quad m(x) = \min \left\{ m : |W_m(x)| = \max_{1 \le k \le N} |W_k(x)| \right\}.
\end{align*}
Since
\begin{align*}
\{x : m(x) = m\} = \bigcap_{k < m} \{|W_m| > |W_k|\} \cap \bigcap_{k > m} \{|W_m| \ge |W_k|\},
\end{align*}
we see that $m(x)$ is measurable. Therefore, $(a(x), b(x)) = (a_{m(x)}, b_{m(x)})$ is measurable. Also let
\begin{align*}
\zeta(x) = 
\begin{cases}
\overline{W_{m(x)}(x)} / |W_{m(x)}(x)|, & W_{m(x)}(x) \neq 0, \\
1, & W_{m(x)}(x) = 0.
\end{cases}
\end{align*}
Thus $|\zeta| = 1$, and
\begin{align*}
\int_{\mathbb{R}^n} \mathcal{T}_{P,\Omega}^{\max,J} f |g| \, dx = \int_{\mathbb{R}^n} \zeta(x) \sum_{a(x) \le j < b(x)} T_{j,\Omega}^P f(x) |g(x)| \, dx.
\end{align*}
For the above $\ell = (a, b, \zeta)$, take $(p_1, p_2) = (1, p)$ and $f_i \in \mathcal{Y}_{p_i}$. Replace $f_i$ by its average value on each stopping cube \(L\)~\cite[proof of Theorem~3.3, (3.8)]{DHL}~\cite[Lemma~2.7, (2-13)--(2-14)]{CDPO}, letting
\begin{align*}
g_i = f_i \mathbf{1}_{\mathbb{R}^n \setminus \operatorname{sh} \mathcal{Q}} + \sum_{L \in \mathcal{Q}} \mathbf{1}_L \frac{1}{|L|} \int_L f_i, \quad b_i = f_i - g_i.
\end{align*}
By \eqref{global:local-Y} to control the averages on each block, and then using $M_{p_i} b_i \le M_{p_i} f_i + \|g_i\|_\infty$, we obtain $\|g_i\|_\infty + \|b_i\|_{\dot{\mathcal{X}}_{p_i}} \lesssim_n \|f_i\|_{\mathcal{Y}_{p_i}}$.
Expanding the local form,
\begin{align*}
\Lambda_{\mathcal{Q}}^\ell(f_1, f_2) = \Lambda_{\mathcal{Q}}^\ell(b_1, f_2) + \Lambda_{\mathcal{Q}}^\ell(g_1, b_2) + \Lambda_{\mathcal{Q}}^\ell(g_1, g_2).
\end{align*}
The first two terms are controlled by \eqref{global:local-first} and \eqref{global:local-second}, respectively. For the last term, by the support property in \eqref{global:local-selector} and the global $L^2$ bound, for both the top cube and its stopping subcubes $R$, we have
\begin{align*}
|\Lambda_R^\ell(g_1, g_2)| &\le \|\mathcal{T}_{P,\Omega}^{\max}\|_{L^2 \to L^2} \|g_1 \mathbf{1}_R\|_2 \|g_2 \mathbf{1}_{3R}\|_2 \\
&\lesssim_n \|\mathcal{T}_{P,\Omega}^{\max}\|_{L^2 \to L^2} |R| \|g_1\|_\infty \|g_2\|_\infty.
\end{align*}
Using the fact that the total volume of the stopping subcubes does not exceed $|Q|$, we obtain
\begin{align*}
|\Lambda_{\mathcal{Q}}^\ell(f_1, f_2)| \lesssim_n (\|\mathcal{T}_{P,\Omega}^{\max}\|_{L^2 \to L^2} + C_L) |Q| \|f_1\|_{\mathcal{Y}_1} \|f_2\|_{\mathcal{Y}_p}.
\end{align*}

Take $\lambda \geq 1$, and for each top cube $Q$, define the bad set~\cite[(3.11)--(3.12)]{DHL}
\begin{align*}
E_Q = \bigcup_{i=1}^2 \{x \in 3Q : M_{p_i}(f_i\mathbf{1}_{3Q})(x) > \lambda \langle f_i \rangle_{p_i, 3Q}\}.
\end{align*}
Applying the weak $(1,1)$ bound of $M_1$ to $|f_i|^{p_i}\mathbf{1}_{3Q}$. Since $(p_1, p_2) = (1, p)$, we obtain
\begin{align*}
|E_Q| \leq C_n(\lambda^{-1} + \lambda^{-p})|3Q|.
\end{align*}
If some average is zero, the corresponding set is empty.
Let $\mathcal{N}(Q)$ denote the family of top cubes $Q'$ in the recursion~\cite[(3.12)]{DHL} that are in the same generation as $Q$ and satisfy $3Q' \cap 3Q \neq \varnothing$. These cubes have pairwise disjoint interiors and side lengths comparable to that of $Q$, and therefore
\begin{align*}
\sum_{Q' \in \mathcal{N}(Q)} |3Q'| \lesssim_n |Q|.
\end{align*}
Consequently, for a sufficiently large $\lambda$ depending only on $n$, we have
\begin{align*}
\left| Q \cap \bigcup_{Q' \in \mathcal{N}(Q)} E_{Q'} \right| \leq C_n(\lambda^{-1} + \lambda^{-p})|Q| \leq 2C_n\lambda^{-1}|Q| \leq \frac{1}{2}|Q|.
\end{align*}
Here we used $p > 1$ and $\lambda \geq 1$, so $\lambda$ can be chosen uniformly.
After removing the stopping subcubes of the next generation, the resulting retained sets $F_Q$ are pairwise disjoint, and
\begin{align*}
F_Q \subseteq Q \subseteq 3Q, \quad |F_Q| \geq \frac{1}{2}|Q| = \eta|3Q|, \quad \eta = (2 \cdot 3^n)^{-1}.
\end{align*}
Since $J = [j_-, j_+) \cap \mathbb{Z}$, when the recursion reaches $k_Q \leq j_-$, the corresponding local truncation vanishes. Combining this with the previous estimates for the local forms, we obtain
\begin{align*}
\int_{\mathbb{R}^n} \mathcal{T}_{P,\Omega}^{\max,J} f(x)|g(x)| \, dx \lesssim_n (\|\mathcal{T}_{P,\Omega}^{\max}\|_{L^2 \to L^2} + C_L) \sup_{\mathcal{S}} \operatorname{PSF}_{\mathcal{S}}^{1,p}(f,g).
\end{align*}
When $\Omega \in L^\infty(\mathbb{S}^{n-1})$, by \Lemref{global:bg-lemma}(i) and \Lemref{global:local-lemma},
\begin{align*}
\|\mathcal{T}_{P,\Omega}^{\max}\|_{L^2 \to L^2} + C_L \lesssim p' \|\Omega\|_\infty, \quad 1 < p < \infty.
\end{align*}
Letting $J$ increase monotonically to $\mathbb{Z}$, the monotone convergence theorem yields the conclusion for $\Omega \in L^\infty$.

For the case of \(1 < q < \infty\) and \(q' \le p < \infty\). We first estimate the quasi-norm after subtracting the spherical mean. Denote $c = \frac{1}{\sigma(\mathbb{S}^{n-1})} \int_{\mathbb{S}^{n-1}} u \, d\sigma$.
Take $\lambda > 0$ such that $[u/\lambda]_{L^{q,1} \log L} \le 1$. By Hölder's inequality and \eqref{global:gauge-Lq},
\begin{align*}
q\sigma(\mathbb{S}^{n-1})^{1/q} \frac{|c|}{\lambda} \le q\|u/\lambda\|_q \le 1.
\end{align*}
Therefore, directly computing the distribution integral of the constant function, we obtain
\begin{align*}
[c/\lambda]_{L^{q,1} \log L} \le q\sigma(\mathbb{S}^{n-1})^{1/q} \frac{|c|}{\lambda} \log \left( e + \frac{|c|}{\lambda} \right) \lesssim_n 1.
\end{align*}
Furthermore, from $\{|u - c| > 2\lambda t\} \subseteq \{|u| > \lambda t\} \cup \{|c| > \lambda t\}$ and $1/q \le 1$,
\begin{align*}
[(u - c)/(2\lambda)]_{L^{q,1} \log L} \le [u/\lambda]_{L^{q,1} \log L} + [c/\lambda]_{L^{q,1} \log L} \lesssim_n 1.
\end{align*}
Using $[w/A]_{L^{q,1} \log L} \le A^{-1}[w]_{L^{q,1} \log L}$ ($A \ge 1$), and then taking the infimum over all $\lambda$ satisfying $[u/\lambda] \le 1$, we obtain
\begin{align*}
|c| + \|u - c\|_{L^{q,1} \log L} \lesssim_n \|u\|_{L^{q,1} \log L}.
\end{align*}
Now truncate the high-amplitude part of $\Omega$, and then subtract the spherical mean. Denote
\begin{align*}
u_N = \Omega \mathbf{1}_{\{|\Omega| \le N\}}, \quad \Omega_N = u_N - \frac{1}{\sigma(\mathbb{S}^{n-1})} \int_{\mathbb{S}^{n-1}} u_N \, d\sigma.
\end{align*}
Then $\Omega_N \in L^\infty(\mathbb{S}^{n-1})$, and $\int \Omega_N \, d\sigma = 0$. From $|u_N| \le |\Omega|$ and the above mean-subtracted estimate, as well as $u_N \to \Omega$ in $L^q$ and $L^1$, we have
\begin{align*}
\sup_N \|\Omega_N\|_{L^{q,1} \log L} \lesssim_n \|\Omega\|_{L^{q,1} \log L}, \quad \|\Omega_N - \Omega\|_1 + \|\Omega_N - \Omega\|_q \longrightarrow 0.
\end{align*}
Applying the previously obtained finite-window estimate to each $\Omega_N$. By \Lemref{global:bg-lemma}(ii), \eqref{eq:LlogL_estimate}, and the local testing bounds for finite $q$ in \Lemref{global:local-lemma}, its coefficient satisfies
\begin{align*}
\|\mathcal{T}_{P, \Omega_N}^{\max}\|_{L^2 \to L^2} + C_L(\Omega_N) \lesssim p' \|\Omega_N\|_{L^{q,1} \log L} \lesssim p' \|\Omega\|_{L^{q,1} \log L}.
\end{align*}
Therefore, the right-hand side of this estimate is uniform in $N$.
Fix $J$. From
\begin{align*}
\left| \mathcal{T}_{P, \Omega_N}^{\max, J} f - \mathcal{T}_{P, \Omega}^{\max, J} f \right| \le \sum_{j \in J} \left| T_{j, \Omega_N - \Omega}^P f \right|
\end{align*}
and Young's inequality,
\begin{align*}
\int_{\mathbb{R}^n} \left| \mathcal{T}_{P, \Omega_N}^{\max, J} f - \mathcal{T}_{P, \Omega}^{\max, J} f \right| |g| \, dx \le C_\phi |J| \|\Omega_N - \Omega\|_1 \|f\|_1 \|g\|_\infty \longrightarrow 0.
\end{align*}
First letting $N \to \infty$, we obtain the sparse bound for $\Omega$ on the fixed window $J$. Then letting $J$ increase monotonically to $\mathbb{Z}$, the conclusion follows from the monotone convergence theorem. 
\end{proof}

\subsection{Proof of Theorem~\ref{thm:sparse_domain} and Remark~\ref{rem:principal-value}}\label{global:proof-sparse}~~

We first establish uniform $L^r$ estimates in \eqref{global:all-strong} with respect to the truncation parameter. 
To this end, we use the weak-type $(1, 1)$ estimate for $T^*_{P,\Omega}$ due to Chen and Ji.
\begin{lemma}[{\cite[Theorem 1.2]{ChenJi}}]\label{global:weak-lemma}
Let $n, D, P$ be as in \Thmref{thm:sparse_domain}, and let $\Omega \in L \log^+ L(\mathbb{S}^{n-1})$ satisfy \eqref{eqdf:omega}. Then for any $f \in L^1(\mathbb{R}^n)$ and $\lambda > 0$, we have
\begin{align*}
\lambda|\{x \in \mathbb{R}^n : T^*_{P,\Omega}f(x) > \lambda\}| \leq C \left(1 + \int_{\mathbb{S}^{n-1}} |\Omega|\log(2 + |\Omega|) \, d\sigma\right) \|f\|_1,
\end{align*}
where the constant $C$ depends only on $n$ and $D$.
\end{lemma}
When $\Omega$ or $f$ is complex-valued, the same estimate can also be obtained by decomposing into real and imaginary parts and using the quasi-triangle inequality in $L^{1,\infty}$.

Fix integers $\mu < \nu$. By $|e^{iP(x,y)}| = 1$, Young's inequality, and integration in polar coordinates, for $1 \leq r \leq \infty$, we have
\begin{align}
\|\mathcal T_{P,\Omega}^{\mu,\nu}\|_{L^r \to L^r}
\leq
\|\Omega\|_1 \int_0^\infty \left( \sum_{\mu \leq j < \nu} \phi(2^{-j}u) \right) \frac{du}{u}
\leq 
(\nu - \mu + 1) \log 2 \, \|\Omega\|_1.
\label{global:crude-window}
\end{align}
The last step uses the support condition of $\phi$ and \eqref{eqdf:smooth_cutoff_function}. The sum inside the parentheses is bounded by \(1\), and is possibly nonzero only when $2^{\mu-1} < u < 2^\nu$.

Let $P^*(x,y) = -P(y,x)$ and $\Omega^*(\theta) = \overline{\Omega(-\theta)}$. Swapping \(x\) and \(y\) in the \(L^2\) pairing yields
\begin{align}\label{global:adjoint}
(\mathcal T_{P,\Omega}^{\mu,\nu})^* = \mathcal T_{P^*,\Omega^*}^{\mu,\nu}. 
\end{align}
Here $P^*$ remains a real polynomial of total degree at most \(D\). Since the reflection $\theta \mapsto -\theta$ preserves the spherical measure,
\begin{align*}
\int_{\mathbb{S}^{n-1}} \Omega^* \, d\sigma = 0, \quad \sigma\{|\Omega^*| > t\} = \sigma\{|\Omega| > t\}, \quad t > 0.
\end{align*}
By \Lemref{prelim:truncation-comparison} and \eqref{global:adjoint}, for $f \in C_c^\infty(\mathbb{R}^n)$, we have
\begin{align*}
|\mathcal T_{P,\Omega}^{\mu,\nu} f| \leq C_\phi T_{P,\Omega}^{*} f, \quad |(\mathcal T_{P,\Omega}^{\mu,\nu})^* f| \leq C_\phi T_{P^*,\Omega^*}^{*} f.
\end{align*}

Applying \Lemref{global:weak-lemma} to $(P,\Omega)$ and $(P^*,\Omega^*)$ respectively, we obtain weak-type $(1,1)$ bounds independent of $\mu$ and $\nu$.

Fix $\mu < \nu$. For $f \in L^1(\mathbb{R}^n)$, choose $f_k \in C_c^\infty(\mathbb{R}^n)$ such that $\|f_k - f\|_1 \to 0$. By \eqref{global:crude-window},
\begin{align*}
\|\mathcal T_{P,\Omega}^{\mu,\nu} f_k - \mathcal T_{P,\Omega}^{\mu,\nu} f\|_1 \leq (\nu - \mu + 1) \log 2 \|\Omega\|_1 \|f_k - f\|_1 \longrightarrow 0.
\end{align*}
Pass to a subsequence such that $\mathcal T_{P,\Omega}^{\mu,\nu} f_{k_j} \to \mathcal T_{P,\Omega}^{\mu,\nu} f$ almost everywhere. By Fatou's lemma, for any $t > 0$,
\begin{align*}
t|\{ |\mathcal T_{P,\Omega}^{\mu,\nu} f| > t \}| \leq \liminf_{j \to \infty} t|\{ |\mathcal T_{P,\Omega}^{\mu,\nu} f_{k_j}| > t \}|.
\end{align*}
Taking the supremum over $t > 0$, and then using the weak-type estimate for $f_{k_j}$, together with $\|f_{k_j}\|_1 \to \|f\|_1$, we obtain
\begin{align*}
\|\mathcal T_{P,\Omega}^{\mu,\nu} f\|_{L^{1,\infty}} 
\leq 
\liminf_{j \to \infty} \|\mathcal T_{P,\Omega}^{\mu,\nu} f_{k_j}\|_{L^{1,\infty}} 
\leq C_{n,D,\phi} 
\left( 1 + \int_{\mathbb{S}^{n-1}} |\Omega|\log(2 + |\Omega|) \, d\sigma \right) \|f\|_1.
\end{align*}
By \eqref{global:adjoint}, applying the same argument to the adjoint operator $(\mathcal T_{P,\Omega}^{\mu,\nu})^*$ yields the same weak-type $(1,1)$ bound.
Consequently,
\begin{align}\label{global:weak-both}
\sup_{\mu<\nu} \left( \|\mathcal T_{P,\Omega}^{\mu,\nu}\|_{L^1 \to L^{1,\infty}} + \|(\mathcal T_{P,\Omega}^{\mu,\nu})^*\|_{L^1 \to L^{1,\infty}} \right) 
\leq C_{n,D,\phi} \left( 1 + \int_{\mathbb{S}^{n-1}} |\Omega|\log(2 + |\Omega|) \, d\sigma \right).
\end{align}

In order to handle the principal value limit via a density argument in \Remref{rem:principal-value}, we first establish uniform $L^r$ estimates in \eqref{global:all-strong} for finitely truncated dyadic operators. 
Take $\lambda > 0$ such that
\begin{align*}
\int_{\mathbb{S}^{n-1}} \frac{|\Omega|}{\lambda} \log \left( e + \frac{|\Omega|}{\lambda} \right) d\sigma \leq 1.
\end{align*}
Apply \eqref{global:weak-both} to $\Omega/\lambda$. Since $\log(2+t) \leq \log(e+t)$, both the normalized operator and its adjoint satisfy weak-type $(1,1)$ bounds uniformly in $\mu$ and $\nu$. On the other hand, since
\begin{align*}
|\mathcal T_{P,\Omega/\lambda}^{\mu,\nu}f| \leq \mathcal T_{P,\Omega/\lambda}^{\max}f, \quad \|\Omega/\lambda\|_{L\log L} \leq 1,
\end{align*}
\eqref{global:bg-lux} yields uniform $L^2$ bounds for the normalized operators. The adjoint operators share the same $L^2$ operator norm.
Multiplying by $\lambda$ gives
\begin{align*}
\|\mathcal T_{P,\Omega}^{\mu,\nu}\|_{L^1 \to L^{1,\infty}} + \|(\mathcal T_{P,\Omega}^{\mu,\nu})^*\|_{L^1 \to L^{1,\infty}} + \|\mathcal T_{P,\Omega}^{\mu,\nu}\|_{L^2 \to L^2} + \|(\mathcal T_{P,\Omega}^{\mu,\nu})^*\|_{L^2 \to L^2} \lesssim \lambda.
\end{align*}
By the Marcinkiewicz interpolation theorem and duality, taking the supremum over $\mu < \nu$, and then the infimum over all $\lambda$ satisfying the above integral condition, we obtain
\begin{align*}
C_T(r) \leq C_{n,D,\phi,r} \|\Omega\|_{L\log L}, \quad 1 < r < \infty.
\end{align*}

\textbf{Proof of \Thmref{thm:sparse_domain}.} For the case $1 < q < \infty$ and $q' \leq p < \infty$. For $f_1, f_2 \in L_c^\infty(\mathbb{R}^n)$, by \Lemref{global:dyadic-sparse-lemma},
\begin{align*}
|\Lambda_\mu^\nu(f_1, f_2)| \leq \int_{\mathbb{R}^n} \mathcal T_{P,\Omega}^{\max} f_1(x) |f_2(x)| dx 
\lesssim p' \|\Omega\|_{L^{q,1}\log L} \sup_{\mathcal{S}} \operatorname{PSF}_{\mathcal{S}}^{1,p}(f_1, f_2).
\end{align*}
For arbitrary $f_1 \in L^1(\mathbb{R}^n)$ and $f_2 \in L^p(\mathbb{R}^n)$, take
\begin{align*}
f_{i,N} = f_i \mathbf{1}_{B(0,N)} \mathbf{1}_{\{|f_i| \leq N\}}, \quad i = 1, 2.
\end{align*}
By the dominated convergence theorem, $f_{1,N} \to f_1$ in $L^1$, and $f_{2,N} \to f_2$ in $L^p$.
Fix $\mu < \nu$. Since $\Omega \in L^q(\mathbb{S}^{n-1})$, $p' \leq q$, and the support condition of $k_j$, we have $\Omega k_j \in L^{p'}(\mathbb{R}^n)$. Therefore, Young's inequality and Hölder's inequality yield
\begin{align*}
|\Lambda_\mu^\nu(u, v)| \leq \left( \sum_{\mu \leq j < \nu} \|\Omega k_j\|_{p'} \right) \|u\|_1 \|v\|_p.
\end{align*}
Hence $\Lambda_\mu^\nu(f_{1,N}, f_{2,N}) \to \Lambda_\mu^\nu(f_1, f_2)$. On the other hand, since $|f_{i,N}| \leq |f_i|$, for every sparse family $\mathcal{S}$ we have
\begin{align*}
\operatorname{PSF}_{\mathcal{S}}^{1,p}(f_{1,N}, f_{2,N}) \leq \operatorname{PSF}_{\mathcal{S}}^{1,p}(f_1, f_2).
\end{align*}
Letting $N \to \infty$ for fixed $\mu < \nu$, and then taking the supremum over $\mu < \nu$, we obtain
\begin{align}\label{global:finite-sparse-bound}
\sup_{\mu < \nu} |\Lambda_\mu^\nu(f_1, f_2)| \lesssim p' \|\Omega\|_{L^{q,1}\log L} \sup_{\mathcal{S}} \operatorname{PSF}_{\mathcal{S}}^{1,p}(f_1, f_2). 
\end{align}

For the case $\Omega \in L^\infty(\mathbb{S}^{n-1})$, then $\Omega k_j \in L^{p'}$ for all $1 < p < \infty$. Applying \Lemref{global:dyadic-sparse-lemma} and the same approximation argument above, we obtain \eqref{global:finite-sparse-bound}, with the kernel norm replaced by $\|\Omega\|_\infty$.

\textbf{Proof of \Remref{rem:principal-value}.}
Take $f_1 \in C_c^\infty(\mathbb{R}^n)$ and $f_2 \in L_c^\infty(\mathbb{R}^n)$. Choose a compact set $E \supset \operatorname{supp} f_2$ and $R > 1$ sufficiently large such that for every $x \in E$, we have $\operatorname{supp} f_1 \subset B(x,R)$. Let
\begin{align*}
H(x,y) = e^{iP(x,y)}f_1(y) - e^{iP(x,x)}f_1(x)\mathbf{1}_{\{|x-y|<1\}}.
\end{align*}
For $x \in E$, $H(x,y) = 0$ when $|x-y| > R$. 
Since the spherical mean of $\Omega$ is zero, we obtaining
\begin{align}\label{global:frozen-pairing}
\Lambda_\mu^\nu(f_1, f_2) = \int_E f_2(x) \int_{B(x,R)} \left( \sum_{\mu \leq j < \nu} \phi(2^{-j}|x-y|) \right) \frac{\Omega(x-y)}{|x-y|^n} H(x,y) \,dy\,dx. 
\end{align}
By the mean value theorem, when $x \in E$ and $|x-y| < 1$, we have $|H(x,y)| \leq C_{P,f_1,E}|x-y|$.
Thus we have
\begin{align*}
\int_{B(x,R)} \left| \frac{\Omega(x-y)}{|x-y|^n} H(x,y) \right| dy \leq C_{P,f_1,E} \|\Omega\|_1 \left( \int_0^1 dt + \int_1^R \frac{dt}{t} \right).
\end{align*}

Making the same subtraction in the truncation outside the ball, the dominated convergence theorem yields
\begin{align*}
T_{P,\Omega}f_1(x) = \int_{B(x,R)} \frac{\Omega(x-y)}{|x-y|^n} H(x,y)dy, \quad x \in E.
\end{align*}

Assume $2^\mu \leq 1$ and $2^{\nu-1} \geq R$. By \eqref{eqdf:smooth_cutoff_function} and the support condition of $\phi$, the radial sum in the dyadic truncation equals \(1\) on $2^\mu \leq |x-y| \leq R$, and lies between \(0\) and \(1\) for other radii. Therefore,
\begin{align*}
\sup_{x \in E} \left| \mathcal T_{P,\Omega}^{\mu,\nu}f_1(x) - T_{P,\Omega}f_1(x) \right|
&\leq
\sup_{x \in E} \int_{|x-y|<2^\mu} \left| \frac{\Omega(x-y)}{|x-y|^n} H(x,y) \right| dy 
\\&\leq
C_{P,f_1,E}\|\Omega\|_1 \int_0^{2^\mu} dt = C_{P,f_1,E}\|\Omega\|_1 2^\mu.
\end{align*}
When $2^\mu \leq 1$ and $2^{\nu-1} \geq R$, from the above pointwise estimate, we have
\begin{align*}
\left| \Lambda_\mu^\nu(f_1, f_2) - \int_{\mathbb{R}^n} (T_{P,\Omega}f_1)f_2 \,dx \right| &\leq \|f_2\|_1 \sup_{x \in E} \left| \mathcal T_{P,\Omega}^{\mu,\nu}f_1(x) - T_{P,\Omega}f_1(x) \right| \\
&\leq C_{P,f_1,E}\|\Omega\|_1\|f_2\|_1 2^\mu.
\end{align*}
Once $2^{\nu-1} \geq R$, the right-hand side is independent of $\nu$. Therefore, the pairing still converges when taking the limits $\mu \to -\infty$ and $\nu \to +\infty$ independently.
The above pointwise convergence holds on any compact set. In particular, for $f \in C_c^\infty(\mathbb{R}^n)$, we have $\mathcal T_{P,\Omega}^{-N,N} f(x) \to T_{P,\Omega} f(x)$. Fixing $1 < r < \infty$, by Fatou's lemma and \eqref{global:all-strong},
\begin{align*}
\|T_{P,\Omega}f\|_r^r \leq \liminf_{N \to \infty} \|\mathcal T_{P,\Omega}^{-N,N} f\|_r^r \leq C_T(r)^r \|f\|_r^r.
\end{align*}
By density, $T_{P,\Omega}$ extends boundedly to $L^r$, and by the common smooth approximation, it follows that these extensions coincide almost everywhere on the respective intersections.

Now take $f_1 \in L^r, f_2 \in L^{r'}$, and choose $h_1, h_2 \in C_c^\infty$ approximating $f_1, f_2$ in the respective norms. By \eqref{global:all-strong} and the $L^r$ bound for $T_{P,\Omega}$,
\begin{align*}
\left| \Lambda_\mu^\nu(f_1, f_2) - \int_{\mathbb{R}^n} (T_{P,\Omega}f_1)f_2 dx \right|
&\leq \left| \Lambda_\mu^\nu(h_1, h_2) - \int_{\mathbb{R}^n} (T_{P,\Omega}h_1)h_2 dx \right| \\
&\quad + 2C_T(r)(\|f_1 - h_1\|_r \|f_2\|_{r'} + \|h_1\|_r \|f_2 - h_2\|_{r'}).
\end{align*}
Fixing $h_1, h_2$, letting $\mu \to -\infty$ and $\nu \to +\infty$, and then letting $\|f_1 - h_1\|_r + \|f_2 - h_2\|_{r'} \to 0$, we obtain
\begin{align}\label{global:independent-limit}
\lim_{\substack{\mu \to -\infty \\ \nu \to +\infty}} \Lambda_\mu^\nu(f_1, f_2) = \int_{\mathbb{R}^n} (T_{P,\Omega}f_1)f_2 dx. 
\end{align}

Finally, take $f_{j,N} = f_j \mathbf{1}_{B(0,N)} \mathbf{1}_{\{|f_j| \leq N\}}, \, j = 1, 2$.
By the dominated convergence theorem, $f_{1,N} \to f_1$ in $L^r$, and $f_{2,N} \to f_2$ in $L^{r'}$. Also, since $|f_{j,N}| \leq |f_j|$, for every sparse family $\mathcal{S}$ we have
\begin{align*}
\operatorname{PSF}_{\mathcal{S}}^{1,p}(f_{1,N}, f_{2,N}) \leq \operatorname{PSF}_{\mathcal{S}}^{1,p}(f_1, f_2).
\end{align*}
When $1 < q < \infty$ and $q' \leq p < \infty$, by the $L^r$ bound for $T_{P,\Omega}$, \eqref{global:independent-limit}, and \eqref{global:finite-sparse-bound}, we successively obtain
\begin{align}
\left| \int_{\mathbb{R}^n} (T_{P,\Omega}f_1)f_2 dx \right| &= \lim_{N \to \infty} \left| \int_{\mathbb{R}^n} (T_{P,\Omega}f_{1,N})f_{2,N} dx \right| \notag \\
&\leq \limsup_{N \to \infty} \sup_{\mu < \nu} |\Lambda_\mu^\nu(f_{1,N}, f_{2,N})| \notag \\
&\leq C_{n,D,\phi} p' \|\Omega\|_{L^{q,1}\log L} \sup_{\mathcal{S}} \operatorname{PSF}_{\mathcal{S}}^{1,p}(f_1, f_2).\label{global:full-sparse}
\end{align}
When $\Omega \in L^\infty(\mathbb{S}^{n-1})$, applying the corresponding estimate in \eqref{global:finite-sparse-bound}, we similarly obtain for $1 < p < \infty$
\begin{align}\label{global:full-sparse-bounded}
\left| \int_{\mathbb{R}^n} (T_{P,\Omega}f_1)f_2 dx \right| \leq C_{n,D,\phi} p' \|\Omega\|_\infty \sup_{\mathcal{S}} \operatorname{PSF}_{\mathcal{S}}^{1,p}(f_1, f_2). 
\end{align}

\subsection{Proof of Theorem~\ref{thm:maximal}}\label{global:continuous}~~

First take $f, g \in L_c^\infty(\mathbb{R}^n)$. To estimate $M_1$ in what follows, take $3^n$ adjacent dyadic grids
\begin{align}\label{prelim:adjacent-grid-definition}
\mathcal{D}^t = \left\{2^k(m + (-1)^k t + [0, 1)^n) : k \in \mathbb{Z}, m \in \mathbb{Z}^n\right\}, \quad t \in \left\{0, \frac{1}{3}, \frac{2}{3}\right\}^n.
\end{align}
In fact, for any axis-parallel cube $R$ and any integer $k$ satisfying $3\ell(R) < 2^k$, there exist some $t$ and $R' \in \mathcal{D}^t$ such that $R \subseteq R', \quad \ell(R') = 2^k.$
In particular, one can choose $R'$ such that $\ell(R') \leq 6\ell(R)$.
By the covering property
\begin{align*}
M_1 f \lesssim_n \sum_{t \in \{0, \frac{1}{3}, \frac{2}{3}\}^n} M_{\mathcal{D}^t} f.
\end{align*}
Fix one of the grids $\mathcal{D}$ and an integer $K$, and let $M_{\mathcal{D},K}$ denote the dyadic maximal operator taking the supremum only over cubes with side length at most $2^K$.

Starting with cubes of side length $2^K$, recursively construct the stopping family $\mathcal{S}$. For each $R \in \mathcal{S}$, let $\operatorname{ch}_{\mathcal{S}}(R)$ be the collection of maximal proper dyadic subcubes $L \subseteq R$ satisfying $\langle f \rangle_{1,L} > 2\langle f \rangle_{1,R}$.

When $\langle f \rangle_{1,R} > 0$, since the cubes in $\operatorname{ch}_{\mathcal{S}}(R)$ are pairwise disjoint,
\begin{align*}
\sum_{L \in \operatorname{ch}_{\mathcal{S}}(R)} |L| 
\leq 
\frac{1}{2\langle f \rangle_{1,R}} \sum_{L \in \operatorname{ch}_{\mathcal{S}}(R)} \int_L |f(y)| \, dy
\leq 
\frac{1}{2\langle f \rangle_{1,R}} \int_R |f(y)| \, dy = \frac{|R|}{2}.
\end{align*}
When $\langle f \rangle_{1,R} = 0$, $\operatorname{ch}_{\mathcal{S}}(R) = \varnothing$. Therefore, $\mathcal{S}$ is a $1/2$-sparse family. By the stopping condition, the average over any cube participating in $M_{\mathcal{D},K}$ is at most twice the average over the smallest stopping cube containing it, hence
\begin{align*}
M_{\mathcal{D},K} f \leq 2 \sum_{R \in \mathcal{S}} \langle f \rangle_{1,R} \mathbf{1}_R.
\end{align*}

Using $\langle g \rangle_{1,R} \leq \langle g \rangle_{p,R}$, we obtain
\begin{align*}
\int_{\mathbb{R}^n} M_{\mathcal{D},K} f |g| \, dx 
\leq 
2 \sum_{R \in \mathcal{S}} |R| \langle f \rangle_{1,R} \langle g \rangle_{1,R}
\leq 
2 \operatorname{PSF}_{\mathcal{S}}^{1,p}(f,g) \leq 2 \sup_{\mathcal{S}} \operatorname{PSF}_{\mathcal{S}}^{1,p}(f,g).
\end{align*}
Letting $K \to \infty$, by the monotone convergence theorem, and then summing over all grids, we obtain
\begin{align*}
\int_{\mathbb{R}^n} M_1 f |g| \, dx \lesssim_n \sup_{\mathcal{S}} \operatorname{PSF}_{\mathcal{S}}^{1,p}(f,g).
\end{align*}
Since the spherical means of both $\Omega$ and $\Theta$ are zero, we can apply \Lemref{global:dyadic-sparse-lemma} to $\mathcal T_{P,\Omega}^{\max} f$ and $\mathcal T_{0,\Theta}^{\max} |f|$ respectively. Assume $1 < q < \infty$ and $q' \leq p < \infty$. By (3.15), the previous estimate for $M_\Omega f$, and the above inequality,
\begin{align*}
\int_{\mathbb{R}^n} T_{P,\Omega}^* f |g| \, dx &\lesssim_{n,\phi} \int_{\mathbb{R}^n} (\mathcal T_{P,\Omega}^{\max} f + \mathcal T_{0,\Theta}^{\max} |f| + a_\Omega M_1 f) |g| \, dx \\
&\lesssim_{n,D,\phi} p' [(\|\Omega\|_{L^{q,1}\log L} + \|\Theta\|_{L^{q,1}\log L}) + a_\Omega] \sup_{\mathcal{S}} \operatorname{PSF}_{\mathcal{S}}^{1,p}(f,g) \\
&\lesssim_{n,D,\phi} p' \|\Omega\|_{L^{q,1} \log L} \sup_{\mathcal{S}} \operatorname{PSF}_{\mathcal{S}}^{1,p}(f,g).
\end{align*}
If $\Omega \in L^\infty(\mathbb{S}^{n-1})$, the same argument holds for $1 < p < \infty$, with $\|\Omega\|_{L^{q,1} \log L}$ replaced by $\|\Omega\|_\infty$. 

Finally, for general $f \in L^1(\mathbb{R}^n)$ and $g \in L^p(\mathbb{R}^n)$, take
\begin{align*}
f_N = f \mathbf{1}_{B(0,N)} \mathbf{1}_{\{|f| \leq N\}}, \quad g_N = g \mathbf{1}_{B(0,N)} \mathbf{1}_{\{|g| \leq N\}}.
\end{align*}
Under both kernel conditions, we have $\Omega \in L^{p'}(\mathbb{S}^{n-1})$. For $\varepsilon > 0$, let
\begin{align*}
K_\varepsilon(z) = \mathbf{1}_{\{|z| > \varepsilon\}} \frac{|\Omega(z/|z|)|}{|z|^n}.
\end{align*}
By integration in polar coordinates and Young's inequality,
\begin{align*}
\bigl\|K_\varepsilon * |f|\bigr\|_{p'}
\le
\|K_\varepsilon\|_{p'}\|f\|_1
=
\|\Omega\|_{L^{p'}(\mathbb S^{n-1})}
\left(\int_\varepsilon^\infty r^{-n(p'-1)-1}\,dr\right)^{1/p'}
\|f\|_1
<\infty.
\end{align*}
For almost every \(x\), \(K_{1/m} * |f|(x) < \infty\) holds simultaneously for all \(m \geq 1\). Given \(\varepsilon > 0\), take \(m\) such that \(1/m < \varepsilon\). Taking \(K_{1/m}(x - \cdot)|f|\) as a dominating function, the truncated integral converges absolutely, and by the dominated convergence theorem, the truncation is continuous with respect to the radius, and we have
\begin{align*}
|T_{P,\Omega}^\varepsilon f_N(x) - T_{P,\Omega}^\varepsilon f(x)| \leq \int_{\mathbb{R}^n} K_{1/m}(x - y) |f_N(y) - f(y)| \, dy \longrightarrow 0.
\end{align*}
Therefore, on the same full measure set,
\begin{align*}
T_{P,\Omega}^* f(x) = \sup_{\varepsilon > 0} \lim_{N \to \infty} |T_{P,\Omega}^\varepsilon f_N(x)| \leq \liminf_{N \to \infty} T_{P,\Omega}^* f_N(x).
\end{align*}
Also, since $|f_N| \leq |f|$ and $|g_N| \leq |g|$, for every sparse family $\mathcal{S}$ we have
\begin{align*}
\operatorname{PSF}_{\mathcal{S}}^{1,p}(f_N, g_N) \leq \operatorname{PSF}_{\mathcal{S}}^{1,p}(f, g).
\end{align*}
Using $|g_N|\uparrow |g|$, we apply Fatou's lemma and $L_c^\infty$ case of \Thmref{thm:maximal}, we obtain
\begin{align*}
\int_{\mathbb{R}^n} T_{P,\Omega}^* f |g| \, dx &\leq \liminf_{N \to \infty} \int_{\mathbb{R}^n} T_{P,\Omega}^* f_N |g_N| \, dx \\
&\leq C_{n,D} p' \sup_{\mathcal{S}} \operatorname{PSF}_{\mathcal{S}}^{1,p}(f,g) \begin{cases} \|\Omega\|_{L^{q,1}\log L}, & 1 < q < \infty, \quad q' \leq p < \infty, \\ \|\Omega\|_\infty, & 1 < p < \infty. \end{cases}
\end{align*}

\subsection{Proof of \Corref{main:weighted}}\label{global:weighted}~~

\begin{proof}
Denote \(U = T_{P,\Omega}^*\). First assume that \(f, g\) are bounded with compact support. Let \(1 < \tau < \infty\) be the averaging exponent for \(g\) in the sparse form, and take \(\eta = (2 \cdot 3^n)^{-1}\) as in \Thmref{thm:maximal}. For each \(Q\) in the \(\eta\)-sparse family \(\mathcal{S}\), 
by the covering property of the dyadic grids defined in \eqref{prelim:adjacent-grid-definition},
one can choose \(R_Q\) from \(\mathcal{D}^1, \ldots, \mathcal{D}^N\) such that \(Q \subseteq R_Q\) and \(\ell(R_Q) \leq 6\ell(Q)\). Then
\begin{align*}
|Q|\langle f \rangle_{1,Q}\langle g \rangle_{\tau,Q} 
\leq 
\left( \frac{|R_Q|}{|Q|} \right)^{1/\tau} |R_Q|\langle f \rangle_{1,R_Q}\langle g \rangle_{\tau,R_Q} 
\leq 
6^{n/\tau}|R_Q|\langle f \rangle_{1,R_Q}\langle g \rangle_{\tau,R_Q}.
\end{align*}

Let \(\eta_* = 6^{-n}\eta\). The sparsity gives sets \(E_Q \subseteq Q\) satisfying \(|E_Q| \geq \eta_*|R_Q|\). Since these sets are pairwise disjoint, for each \(R\) we have
\begin{align*}
\#\{Q \in \mathcal{S} : R_Q = R\}\eta_*|R| \leq \sum_{\substack{Q \in \mathcal{S} \\ R_Q = R}} |E_Q| \leq |R|.
\end{align*}

Keeping one corresponding \(E_Q\) for each distinct \(R_Q\), and assigning \(R_Q\) to a grid containing it, we thereby obtain an \(\eta_*\)-sparse family \(\mathcal{S}_\alpha\) in each grid \(\mathcal{D}^\alpha\). Combining the comparison of averages and the multiplicity bound,
\begin{align*}
\mathrm{PSF}_{\mathcal{S}}^{1,\tau}(f,g) 
\leq 
6^{n/\tau}\eta_*^{-1} \sum_{\alpha=1}^N \mathrm{PSF}_{\mathcal{S}_\alpha}^{1,\tau}(f,g) 
\lesssim_n \max_{1 \leq \alpha \leq N} \mathrm{PSF}_{\mathcal{S}_\alpha}^{1,\tau}(f,g).
\end{align*}

From \(\mathrm{PSF}_{\mathcal{S}}^{1,\tau}(f,g) \leq \eta^{-1} \int_{\mathbb{R}^n} M_1 f M_\tau g \,dx\), the sparse supremum in \Thmref{thm:maximal} is finite. Since the sparse sums and the individual terms are nonnegative, one can take a finite sparse family \(\mathcal{S}_0\) such that its sparse sum is at least half of the supremum. When the supremum is zero, take the empty family. Applying the above grid comparison to \(\mathcal{S}_0\), and then selecting the grid that maximizes the sparse sum, we obtain from \Thmref{thm:maximal} some finite \(\eta_*\)-sparse family \(\mathcal{S} \subseteq \mathcal{D}^\alpha\) such that
\begin{align}
\int_{\mathbb{R}^n} (Uf)|g| \,dx \leq C_{\mathrm{sp}}(\tau)\mathrm{PSF}_{\mathcal{S}}^{1,\tau}(f,g), \label{weighted:dyadic}
\end{align}
where
\begin{align*}
C_{\mathrm{sp}}(\tau) \lesssim_{n,D} \tau' \begin{cases} \|\Omega\|_\infty,  &1 < \tau < \infty, 
\\ \|\Omega\|_{L^{q,1} \log L}, & 1 < q < \infty, \quad q' \leq \tau < \infty. \end{cases}
\end{align*}

\textbf{(i) The strong \(L^p(w)\) estimate for \(\Omega\in L^\infty(\mathbb{S}^{n-1})\).}\enspace

Denote \(A = [w]_{A_\infty}\) and \(v = w^{-1/(p-1)}\). Take \(\tau = 1 + \varepsilon < p'\), where \(\varepsilon = (p' - 1)/(1 + c_n A p')\), and \(c_n\) is the reverse Hölder constant from~\cite[Lemma~2.1]{LPRR}. Then
\begin{align*}
1 + \frac{\varepsilon p'}{p' - \tau} = 1 + \frac{1}{c_n A}, \qquad \tau' = 1 + \varepsilon^{-1} \lesssim_{n,p} A.
\end{align*}
Substituting the weighted sparse estimate from~\cite[Section~4]{LPRR} into \eqref{weighted:dyadic}, we obtain
\begin{align*}
\int_{\mathbb{R}^n} (Uf)|g| \, dx &\leq C_{\mathrm{sp}}(\tau)\mathrm{PSF}_{\mathcal{S}}^{1,\tau}(f, g) \\
&\lesssim_{n,D,p} \tau' \|\Omega\|_\infty [w]_{A_p}^{1/p} (A^{1/p'} + [v]_{A_\infty}^{1/p}) \|f\|_{L^p(w)} \|g\|_{L^{p'}(v)} \\
&\lesssim_{n,D,p} \|\Omega\|_\infty [w]_{A_p}^{1/p} A (A^{1/p'} + [v]_{A_\infty}^{1/p}) \|f\|_{L^p(w)} \|g\|_{L^{p'}(v)}.
\end{align*}
Taking the supremum over all \(g\) with bounded compact support satisfying \(\|g\|_{L^{p'}(v)} \leq 1\) yields item (i).

\textbf{Common reduction for the weak-type estimates.} 
Normalize \(\|f\|_{L^1(w)} = 1\), denote \(H = [w]_{A_1}\), take \(0 < w(E) < \infty\), and let \(\lambda = 2NH/w(E)\). Since the grid in \eqref{weighted:dyadic} can vary with the test function, for each \(\mathcal{D}^\alpha\), take the family of maximal cubes \(\mathcal{P}_\alpha\) satisfying \(\langle f \rangle_{1,P} > \lambda\), and let
\begin{align*}
\mathcal{O}_\alpha = \{M_1^\alpha f > \lambda\} = \bigcup_{P \in \mathcal{P}_\alpha} P, \qquad E' = E \setminus \bigcup_{\alpha=1}^N \mathcal{O}_\alpha.
\end{align*}
By the \(A_1\) condition, \(\lambda w(P) \leq H \int_P |f|w \, dx\). Thus
\begin{align*}
w(\mathcal{O}_\alpha) = \sum_{P \in \mathcal{P}_\alpha} w(P) \leq \frac{H}{\lambda} \sum_{P \in \mathcal{P}_\alpha} \int_P |f|w \, dx \leq \frac{w(E)}{2N}, \qquad w(E') \geq \frac{1}{2}w(E).
\end{align*}
Replace \(|f|\) on each \(P \in \mathcal{P}_\alpha\) by its average. By the dyadic differentiation and the average bound on the parent cubes,
\begin{align*}
G_\alpha = |f|\mathbf{1}_{\mathcal{O}_\alpha^c} + \sum_{P \in \mathcal{P}_\alpha} \langle f \rangle_{1,P}\mathbf{1}_P, \qquad \|G_\alpha\|_\infty \leq 2^n \lambda.
\end{align*}
If \(Q \in \mathcal{D}^\alpha\) and \(|Q \cap E'| > 0\), then by the dyadic nesting property and \(P \cap E' = \varnothing\), every \(P \in \mathcal{P}_\alpha\) with \(|P \cap Q| > 0\) is contained in \(Q\). Hence
\begin{align*}
\langle G_\alpha \rangle_{1,Q} = \langle f \rangle_{1,Q}.
\end{align*}
Take \(1 < u < s < \infty\) and \(a > 1\), denote \(t = a(s/u)'\) and \(c_{u,s} = u'((u'/s')')^{1/s'}\), and assume \(w \in L_{\text{loc}}^t\). Let \(M_t^\alpha f = (M_1^\alpha(|f|^t))^{1/t}\). On each \(P \in \mathcal{P}_\alpha\), the averages over subcubes vanish, and the remaining averages are taken over common ancestor cubes; hence \(M_t^\alpha(w\mathbf{1}_{E'})\) is constant almost everywhere on \(P\). Since the integrals of \(G_\alpha\) and \(|f|\) over \(P\) coincide,
\begin{align*}
\int_{\mathbb{R}^n} G_\alpha M_t^\alpha(w\mathbf{1}_{E'}) \, dx = \int_{\mathbb{R}^n} |f|M_t^\alpha(w\mathbf{1}_{E'}) \, dx \leq \int_{\mathbb{R}^n} |f|M_t w \, dx.
\end{align*}

For \(0 \leq h \leq \mathbf{1}_{E'}\) with \(hw \in L_c^\infty\), take the admissible \(\tau = s'\) in \eqref{weighted:dyadic}. The contributing cubes satisfy \(|Q \cap E'| > 0\), so the first average can be replaced by \(G_\alpha\). Applying the dyadic estimate of~\cite[Lemma~3.1]{FreyNieraeth} to the weight \(w\mathbf{1}_{E'}\), the approximation by simple functions over finite sparse families follows from monotone convergence. Combining the boundedness of \(G_\alpha\) and the weighted integral identity, we obtain
\begin{align*}
\int_{E'} (Uf)hw \, dx &\leq C_{\mathrm{sp}}(s')\mathrm{PSF}_{\mathcal{S}}^{1,s'}(G_\alpha, hw) \\
&\lesssim_n C_{\mathrm{sp}}(s')c_{u,s}(a')^{1/u'} \|G_\alpha\|_{L^u(M_t^\alpha(w\mathbf{1}_{E'}))} \|h\|_{L^{u'}(w)} \\
&\lesssim_n C_{\mathrm{sp}}(s')c_{u,s}(a')^{1/u'} (2^n \lambda w(E'))^{1/u'} \left( \int_{\mathbb{R}^n} |f|M_t w \, dx \right)^{1/u} \\
&\lesssim_n C_{\mathrm{sp}}(s')c_{u,s}(a')^{1/u'} H^{1/u'} \left\| \frac{M_t w}{w} \right\|_\infty^{1/u}.
\end{align*}
Take \(E = \{Uf > \rho\} \cap B(0, L)\), and assume \(w(E) > 0\). Let \(h_m = \mathbf{1}_{E' \cap B(0,m) \cap \{w \leq m\}}\). Then \(h_m w \in L_c^\infty\), and \(h_m\) increases to \(\mathbf{1}_{E'}\). By monotone convergence and \(w(E') \geq \frac{1}{2}w(E)\),
\begin{align}
\frac{1}{2}\rho w(E) \leq \int_{E'} Uf w \, dx 
\lesssim_n C_{\mathrm{sp}}(s')c_{u,s}(a')^{1/u'} H^{1/u'} \left\| \frac{M_t w}{w} \right\|_\infty^{1/u}. \label{weighted:weak-reduction}
\end{align}

\textbf{(ii) The weak \(L^1(w)\) estimate for \(\Omega\in L^\infty(\mathbb{S}^{n-1})\).}\enspace

Denote $A = [w]_{A_\infty}$, $\ell = \log(e + A)$, and $B = K_n A$, where $K_n$ is sufficiently large. In \eqref{weighted:weak-reduction}, take $s = 1 + B, a = 1 + B^{-1}, u = 1 + \ell^{-1}$.
Then
\begin{align*}
t = a(s/u)' = \frac{(1 + B)^2}{B(B - \ell^{-1})} \le 1 + \frac{5}{B} \le 1 + \frac{1}{c_n A}.
\end{align*}
By the sharp reverse Hölder inequality in~\cite[Lemma~2.1]{LPRR} and the $A_1$ condition,
\begin{align*}
M_t w \le 2M_1 w \le 2H w, \qquad H = [w]_{A_1}.
\end{align*}
Also, $a' = 1 + B$, $u' = 1 + \ell$, and $(u'/s')' = (1 + \ell)/(\ell - B^{-1}) \lesssim 1$. Combining with \eqref{weighted:dyadic},
\begin{align*}
(a')^{1/u'} \lesssim_n 1, \qquad c_{u,s} \lesssim \ell, \qquad C_{\mathrm{sp}}(s') \lesssim_{n,D} s\|\Omega\|_\infty \lesssim_{n,D} A\|\Omega\|_\infty.
\end{align*}
Substituting these into \eqref{weighted:weak-reduction} and letting $L \to \infty$, we obtain
\begin{align*}
\rho w\{Uf > \rho\} \lesssim_{n,D} \|\Omega\|_\infty A \ell H^{1/u'} H^{1/u} = \|\Omega\|_\infty H A \log(e + A).
\end{align*}
Taking the supremum over $\rho > 0$, and then restoring the factor $\|f\|_{L^1(w)}$ by homogeneity, we obtain item (ii).

\textbf{(iii) The case \(\Omega\in L^{q,1}\log L(\mathbb{S}^{n-1})\), \(1<q<\infty\).}\enspace

First, we prove the strong-type estimate. Assume $1 < p < q$ and $w \in A_p \cap RH_b$, where $b = (q/p)'$. Using the weight transformation from~\cite[Proposition~6.4]{BFP}, let $\sigma_w = w^{-1/(p-1)}$, $W = w^b$, and $t_0 = 1 + b(p-1)$, so that $W^{-1/(t_0-1)} = \sigma_w$. By the reverse Hölder condition and the \(A_p\) condition,
\begin{align*}
K := [W]_{A_{t_0}} &= \sup_Q \langle W \rangle_{1,Q} \langle \sigma_w \rangle_{1,Q}^{t_0-1} \\
&\leq [w]_{RH_b}^b \left( \sup_Q \langle w \rangle_{1,Q} \langle \sigma_w \rangle_{1,Q}^{p-1} \right)^b = ([w]_{A_p}[w]_{RH_b})^b.
\end{align*}
Let $d = \max\{1/q', 1/(t_0 - 1)\}$. Since \(b = (q/p)'\),
\begin{align*}
\frac{t_0}{p'} = \frac{t_0 - 1}{q'}, \qquad bd = \max\left\{ \frac{q - 1}{q - p}, \frac{1}{p - 1} \right\} = \gamma_{p,q}.
\end{align*}
For $Q \in \mathcal{S}$, denote
\begin{align*}
X = \frac{W(Q)}{|Q|}, \qquad Y = \frac{\sigma_w(Q)}{|Q|}, \qquad x = \frac{W(E_Q)}{|Q|}, \qquad y = \frac{\sigma_w(E_Q)}{|Q|}.
\end{align*}
By the \(A_{t_0}\) condition, \(XY^{t_0-1} \leq K\). Applying Hölder's inequality to \(W^{1/t_0}\sigma_w^{(t_0-1)/t_0} = 1\) on \(E_Q\), we obtain
\begin{align*}
\eta_*^{t_0} \leq \left( \frac{|E_Q|}{|Q|} \right)^{t_0} \leq \frac{W(E_Q)\sigma_w(E_Q)^{t_0-1}}{|Q|^{t_0}} = xy^{t_0-1}.
\end{align*}
By the choice of \(d\), \(1/q' - d \leq 0\) and \(1 - (t_0 - 1)d \leq 0\). Combining \(X \geq x\), \(Y \geq y\), and \(t_0/p' = (t_0 - 1)/q'\),
\begin{align*}
YX^{1/q'} &= (XY^{t_0-1})^d X^{1/q'-d} Y^{1-(t_0-1)d} \\
&\leq K^d x^{1/q'-d} y^{1-(t_0-1)d} \\
&= K^d y^{1/p} x^{1/p'} (xy^{t_0-1})^{1/q'-d-1/p'} \\
&\lesssim_{n,p,q} K^d y^{1/p} x^{1/p'}.
\end{align*}
Let \(\langle \cdot \rangle_{j,Q}^\mu\) denote the \(L^j\)-average with respect to \(\mu\). Take \(F = |f|/\sigma_w\) and \(G = |g|W^{-1/q'}\). Substituting the cube estimates into the sparse form, and then applying Hölder's inequality. Since the \(E_Q\) are pairwise disjoint, and \(p > 1, p' > q'\), the two sums are controlled by the corresponding weighted dyadic maximal operators, respectively. Therefore,
\begin{align*}
\mathrm{PSF}_{\mathcal{S}}^{1,q'}(f,g) &= \sum_{Q \in \mathcal{S}} |Q|YX^{1/q'} \langle F \rangle_{1,Q}^{\sigma_w} \langle G \rangle_{q',Q}^W \\
&\lesssim_{n,p,q} K^d \left( \sum_{Q \in \mathcal{S}} \sigma_w(E_Q)(\langle F \rangle_{1,Q}^{\sigma_w})^p \right)^{1/p} 
\left( \sum_{Q \in \mathcal{S}} W(E_Q)(\langle G \rangle_{q',Q}^W)^{p'} \right)^{1/p'} \\
&\lesssim_{n,p,q} K^d \|F\|_{L^p(\sigma_w)} \|G\|_{L^{p'}(W)} \\
&= K^d \|f\|_{L^p(w)} \|g\|_{L^{p'}(\sigma_w)}.
\end{align*}
The last equality uses \(\sigma_w^{1-p} = w\) and \(W^{1-p'/q'} = \sigma_w\). Taking \(\tau = q'\) in \eqref{weighted:dyadic}, and then taking the supremum over \(\|g\|_{L^{p'}(\sigma_w)} \leq 1\), using the estimate for \(K\) and \(bd = \gamma_{p,q}\), we obtain
\begin{align*}
\|Uf\|_{L^p(w)} \lesssim_{n,D,p,q} \|\Omega\|_{L^{q,1}\log L}([w]_{A_p}[w]_{RH_b})^{\gamma_{p,q}} \|f\|_{L^p(w)}.
\end{align*}

\textbf{The weak-type estimate for item (iii).}

Assume \(w \in A_1 \cap RH_{q'}\), and denote \(H = [w]_{A_1}\), \(V = w^{q'}\), \(A_V = [V]_{A_\infty}\), and \(R = [w]_{RH_{q'}}\). By the reverse Hölder condition and the \(A_1\) condition,
\begin{align*}
\langle V \rangle_{1,Q}^{1/q'} \leq R\langle w \rangle_{1,Q} \leq RH \operatorname*{ess\,inf}_Q w.
\end{align*}
Hence \(V \in A_1\), and \([V]_{A_1}^{1/q'} \leq RH\). In the weak-type reduction \eqref{weighted:weak-reduction}, take \(s = q\), let \(B = 2c_n A_V\), and take
\begin{align*}
u = 1 + \frac{q - 1}{1 + B}, \qquad a = 1 + \frac{1}{1 + B}.
\end{align*}
Since \(t = a(q/u)'\), we have \(t/q' = 1 + 2/B = 1 + 1/(c_n A_V)\). Applying the reverse Hölder inequality of~\cite[Lemma~2.1]{LPRR} to \(V\), we obtain
\begin{align*}
M_t w = (M_{t/q'} V)^{1/q'} \leq (2M_1 V)^{1/q'} \leq 2^{1/q'} R H w.
\end{align*}
Also, \(u' = (q + B)/(q - 1)\), \(a' = 2 + B\), and \((u'/q')' = 1 + q/B\). Combining with \eqref{weighted:dyadic},
\begin{align*}
c_{u,q} \lesssim_{n,q} A_V, \qquad (a')^{1/u'} \lesssim_q 1, \qquad C_{\mathrm{sp}}(q') \lesssim_{n,D} q\|\Omega\|_{L^{q,1} \log L}.
\end{align*}
Under the normalization \(\|f\|_{L^1(w)} = 1\), substituting these estimates into \eqref{weighted:weak-reduction} and then letting \(L \to \infty\), we obtain
\begin{align*}
\rho w\{Uf > \rho\} &\lesssim_{n,D,q} \|\Omega\|_{L^{q,1} \log L} A_V H^{1/u'} (RH)^{1/u} \\
&\lesssim_{n,D,q} \|\Omega\|_{L^{q,1} \log L} A_V H R.
\end{align*}
Taking the supremum over \(\rho > 0\), and then restoring the factor \(\|f\|_{L^1(w)}\) by homogeneity, we obtain the weak-type estimate for item (iii).

For general \(f\), take bounded compactly supported functions \(f_j\) approximating \(f\) in the corresponding input space. 
By \(|Uf_j - Uf_k| \leq U(f_j - f_k)\) and the already proven strong-type or weak-type bounds, \(Uf_j\) is a Cauchy sequence with respect to the weighted measure, and its limit gives the extension of \(Uf\). Passing to a subsequence along which the norm tends to the limit inferior, and then passing to an almost everywhere convergent subsequence, applying Fatou's lemma to the integral or to the strict superlevel sets yields
\begin{align*}
\|Uf\|_Y \leq \liminf_{j \to \infty} \|Uf_j\|_Y, \qquad Y = L^p(w) \text{ or } L^{1,\infty}(w).
\end{align*}
This proves the corollary. 
\end{proof}

\section{Proofs of the core estimates}\label{sec:auxiliary}
\subsection{The decomposition and the block estimate}\label{aux:proofs}~~

To prove \Lemref{global:block-estimate}, we first present the following decomposition. Let $\ell(L) = 2^{k_L}$ and $s = j - k_L$; then the annular scale $2^j$ is $2^s$ times the block side length $\ell(L)$. The proof of the decomposition is given in \Secref{joint:section}.

In this construction, once the phase and the family of cubes are fixed, $G_{j,s}$ and $E_{j,s}$ are determined only by $\Omega_s$ and the blocks satisfying $L \in \mathcal{Q}_s$ and $k_L = j - s$, and are complex-linear with respect to these blocks.

\begin{lemma}\label{joint:decomposition-lemma}
Fix an integer $s_* > 3$. For each integer $s \ge s_*$, given $\Omega_s \in L^\infty(\mathbb{S}^{n-1})$, there is a decomposition
\begin{align}
T_{j,\Omega_s} B_{j-s}^s = G_{j,s} + E_{j,s}, \qquad j \in \mathbb{Z},\label{joint:identity}
\end{align}
satisfying the following estimates.
\begin{enumerate}[label=\textup{(\roman*)},leftmargin=2em]
\item For any finite set of indices $\mathcal{J}_s \subseteq \mathbb{Z}$,
\begin{align}
\left\| \sum_{j \in \mathcal{J}_s} G_{j,s} \right\|_2^2 \lesssim \alpha \|\Omega_s\|_\infty^2 2^{-cs} \sum_{L \in \mathcal{Q}_s} \|b_L\|_1.\label{joint:energy}
\end{align}

\item Let \(I\) range over all nonempty finite intervals of integers. Then
\begin{align}
\left\| \sup_I \left| \sum_{j \in I} G_{j,s} \right| \right\|_2 \lesssim \alpha \|\Omega_s\|_\infty (1 + s) 2^{-\tau s} |Q|^{1/2}.\label{joint:max-energy}
\end{align}

\item For any $1 < q \le \infty$ and any nonnegative function $v \in L_{\text{loc}}^{q'}(\mathbb{R}^n)$,
\begin{align}
\sum_{s \ge s_*} \sum_{j \in \mathbb{Z}} \int_{\mathbb{R}^n} |E_{j,s}| v \, dx \lesssim \left( \sup_{s \ge s_*} \|\Omega_s\|_q \right) \sum_{L \in \mathcal{Q}} \|b_L\|_1 \inf_{z \in L} M_{q'} v(z).\label{joint:error}
\end{align}
\end{enumerate}
where the implicit constants depend only on $n, D, \phi, C_0$. 
\end{lemma}
\begin{proof}[Proof of \Lemref{global:block-estimate}]
Let $m_L = \|b_L\|_1 \le \alpha|L|$. Fix an integer $s \ge 0$. For $1 < q \le \infty$ and $\Theta \in L^q(\mathbb{S}^{n-1})$, by the triangle inequality and \eqref{prelim:single-scale-blocks},
\begin{align}
\int_{3Q} \sup_I \left| \sum_{j \in I} T_{j,\Theta} B_{j-s}^s \right| |h| \, dx &\le \int_{3Q} \sum_{j \in \mathbb{Z}} |T_{j,\Theta} B_{j-s}^s| |h| \, dx \notag\\
&\le \sum_{j \in \mathbb{Z}} \sum_{\substack{L \in \mathcal{Q}_s \\ k_L = j-s}} \int_{\mathbb{R}^n} \int_L |\Theta(x-y)k_j(x-y)b_L(y)h(x)| \, dy \, dx \notag\\
&\lesssim \|\Theta\|_q \sum_{L \in \mathcal{Q}_s} m_L \inf_{z \in \widehat L} M_{q'} h(z).\label{joint:block-size}
\end{align}
When $0 \le s < s_*$, it suffices to take $\Theta = \Omega$ in \eqref{joint:block-size}. Now fix $s \ge s_*$, decompose the kernel \(\Omega_s\) as in \eqref{joint:identity}, and let $F_s = \sup_I \left| \sum_{j \in I} G_{j,s} \right|$.

By \eqref{joint:identity}, and then applying \eqref{joint:block-size} to the annular terms and \eqref{joint:error} to the remainder terms, both with $q = \infty$, we obtain
\begin{align}
\int_{3Q} F_s |h| \, dx &\le \int_{3Q} \left( \sum_{j \in \mathbb{Z}} |T_{j,\Omega_s} B_{j-s}^s| + \sum_{j \in \mathbb{Z}} |E_{j,s}| \right) |h| \, dx \notag\\
&\lesssim \|\Omega_s\|_\infty \sum_{L \in \mathcal{Q}} m_L \inf_{z \in \widehat L} M_1 h(z) \notag\\
&\le \|\Omega_s\|_\infty \|h\|_{\mathcal Y_1} \sum_{L \in \mathcal{Q}} m_L \notag\\
&\lesssim \|\Omega_s\|_\infty \alpha |Q| \|h\|_{\mathcal Y_1}.\label{joint:Y1}
\end{align}
Here, in applying \eqref{joint:error} we take $v = |h|$ and set the kernels at the remaining scales to zero. 
The last step uses $\sum_{L \in \mathcal{Q}} m_L \le \alpha|3Q|$.

On the other hand, by the Cauchy-Schwarz inequality and \eqref{joint:max-energy},
\begin{align}
\int_{3Q} F_s |h| \, dx 
\le |3Q|^{1/2} \|F_s\|_2 \|h\|_\infty
\lesssim \|\Omega_s\|_\infty \alpha |Q| (1+s) 2^{-\tau s} \|h\|_\infty.\label{joint:Yinfty}
\end{align}
Assume $1 < p < \infty$ and $\|h\|_{\mathcal Y_p} > 0$. Let $d_s = (1+s)2^{-\tau s}$ and $t_s = d_s^{-1/p} \|h\|_{\mathcal Y_p}$, and split $|h|$ into two parts~\cite[Section~3.6]{Wu2026}.
\begin{align*}
h_{\le t_s} = |h|\mathbf{1}_{\{|h| \le t_s\}}, \qquad h_{> t_s} = |h|\mathbf{1}_{\{|h| > t_s\}}.
\end{align*}
Since $h_{\le t_s} \le t_s$, $h_{> t_s} \le t_s^{1-p}|h|^p$, and $M_1(|h|^p) = (M_p h)^p$,
\begin{align*}
\|h_{\le t_s}\|_\infty \le t_s, \qquad \|h_{> t_s}\|_{\mathcal Y_1} \le t_s^{1-p} \||h|^p\|_{\mathcal Y_1} = t_s^{1-p} \|h\|_{\mathcal Y_p}^p.
\end{align*}
Applying \eqref{joint:Yinfty} and \eqref{joint:Y1} respectively, we obtain
\begin{align}
\int_{3Q} F_s |h| \, dx &= \int_{3Q} F_s h_{\le t_s} \, dx + \int_{3Q} F_s h_{> t_s} \, dx \notag\\
&\lesssim \|\Omega_s\|_\infty \alpha |Q| (d_s t_s + t_s^{1-p} \|h\|_{\mathcal Y_p}^p) \notag\\
&= 2\|\Omega_s\|_\infty \alpha |Q| d_s^{1/p'} \|h\|_{\mathcal Y_p} \notag\\
&\lesssim \|\Omega_s\|_\infty \alpha |Q| 2^{-\tau s/(2p')} \|h\|_{\mathcal Y_p}.\label{joint:Yp}
\end{align}
The last step uses the boundedness of \((1+s)2^{-\tau s/2}\), and \(0 < 1/p' < 1\), so the implicit constant is uniform in \(p\).

\textbf{The case $\Omega \in L^{q,1}\log L(\mathbb{S}^{n-1}), 1<q<\infty$.}

Let $q' \leq p < \infty$ and choose $\lambda > 0$ such that $[\Omega/\lambda]_{L^{q,1}\log L} \leq 1$. By \eqref{global:gauge-Lq} and $p \geq q'$, we have $\|\Omega/\lambda\|_q \leq \frac{1}{q}$ and $M_{q'} h \leq M_p h$.
Let $\delta = \tau/(8p')$ and $a_s = 2^{\delta s}$, and for $s \geq s_*$ write $\Omega/\lambda = \Omega_s + \Delta_s$~\cite[proof of Proposition~4.2]{Wu2026}, where we denote
\begin{align*}
\Omega_s = \frac{\Omega}{\lambda} \mathbf{1}_{\{|\Omega|/\lambda \leq a_s\}}, \qquad \Delta_s = \frac{\Omega}{\lambda} \mathbf{1}_{\{|\Omega|/\lambda > a_s\}}.
\end{align*}

We first estimate the main term and the remainder term corresponding to $\Omega_s$. By $\|\Omega_s\|_\infty \leq a_s$ and \eqref{joint:Yp},
\begin{align*}
\sum_{s \geq s_*} \int_{3Q} F_s |h| \, dx &\lesssim \alpha |Q| \|h\|_{\mathcal Y_p} \sum_{s \geq s_*} a_s 2^{-\tau s/(2p')} \\
&= \alpha |Q| \|h\|_{\mathcal Y_p} \sum_{s \geq s_*} 2^{-3\tau s/(8p')} \\
&\lesssim p' \alpha |Q| \|h\|_{\mathcal Y_p}.
\end{align*}
Also, by $\sup_{s \geq s_*} \|\Omega_s\|_q \leq 1/q$, \eqref{joint:error}, and $M_{q'} h \leq M_p h$,
\begin{align*}
\sum_{s \geq s_*} \sum_{j \in \mathbb{Z}} \int_{3Q} |E_{j,s}| |h| \, dx &\lesssim \frac{1}{q} \sum_{L \in \mathcal{Q}} m_L \inf_{z \in \widehat L} M_p h(z) \\
&\leq \frac{1}{q} \|h\|_{\mathcal Y_p} \sum_{L \in \mathcal{Q}} m_L \lesssim \frac{\alpha}{q} |Q| \|h\|_{\mathcal Y_p}.
\end{align*}

Next, we sum the $L^q$ norms of \(\Delta_s\). For $v \geq 0$ and $a > 0$, we have
\begin{align*}
v\mathbf{1}_{\{v > a\}} \leq 2 \int_{a/2}^\infty \mathbf{1}_{\{v > u\}} \, du.
\end{align*}
Apply this with $v = |\Omega|/\lambda$ and $a = a_s$. By Minkowski's inequality and Tonelli's theorem
\begin{align}
\sum_{s \geq s_*} \|\Delta_s\|_q &\leq 2 \sum_{s \geq s_*} \int_{a_s/2}^\infty \sigma\left\{ \frac{|\Omega|}{\lambda} > u \right\}^{1/q} du \notag\\
&= 2 \int_0^\infty \#\{s \in \mathbb{Z} : s \geq s_*, 2^{\delta s} \leq 2u\} \sigma\left\{ \frac{|\Omega|}{\lambda} > u \right\}^{1/q} du \notag\\
&\lesssim \frac{1}{\delta} \int_0^\infty \log(e+u) \sigma\left\{ \frac{|\Omega|}{\lambda} > u \right\}^{1/q} du \notag\\
&= \frac{1}{q\delta} [\Omega/\lambda]_{L^{q,1}\log L} \lesssim \frac{p'}{q}.\label{joint:angular-tail}
\end{align}
%
Now we combine the estimates. 
For $s \geq s_*$, we use \eqref{joint:identity}, \eqref{joint:block-size} and \eqref{joint:angular-tail}.
For $0 \leq s < s_*$, we simply take $\Theta = \Omega/\lambda$ in \eqref{joint:block-size}. Therefore,
\begin{align*}
\sum_{s \geq 0} \int_{3Q} \sup_I \left| \sum_{j \in I} T_{j,\Omega/\lambda} B_{j-s}^s \right| |h| \, dx 
&\lesssim 
\sum_{s \geq s_*} \int_{3Q} F_s |h| \, dx + \sum_{s \geq s_*} \sum_{j \in \mathbb{Z}} \int_{3Q} |E_{j,s}| |h| \, dx \\
&\quad + \alpha |Q| \|h\|_{\mathcal Y_p} \left( \sum_{s \geq s_*} \|\Delta_s\|_q + s_* \|\Omega/\lambda\|_q \right) 
\\&\lesssim 
\alpha |Q| \|h\|_{\mathcal Y_p} \left( p' + \frac{1}{q} + \frac{p'}{q} + \frac{s_*}{q} \right) \lesssim p' \alpha |Q| \|h\|_{\mathcal Y_p}.
\end{align*}

The last step uses $p' \leq q$.
By the linearity of the operators , multiplying by $\lambda$ and then taking the infimum over all $\lambda$ in \eqref{main:angular} yields the estimate for this case.

\textbf{The case $\Omega \in L^\infty(\mathbb{S}^{n-1})$. }

For $s \geq s_*$, take $\Omega_s = \Omega$. We estimate the main term and remainder term by \eqref{joint:Yp} and \eqref{joint:error} respectively, and use \eqref{joint:block-size} for $0 \leq s < s_*$. 
Using $M_1 h \leq M_p h$, we obtain
\begin{align*}
\sum_{s \geq 0} \int_{3Q} \sup_I \left| \sum_{j \in I} T_{j,\Omega} B_{j-s}^s \right| |h| \, dx 
&\lesssim 
\|\Omega\|_\infty \alpha |Q| \|h\|_{\mathcal Y_p} \left( \sum_{s \geq s_*} 2^{-\tau s/(2p')} + 1 + s_* \right) \\
&\lesssim p' \|\Omega\|_\infty \alpha |Q| \|h\|_{\mathcal Y_p}.
\end{align*}
This concludes the proof.
\end{proof}

\subsection{Construction of the decomposition}\label{joint:section}~~

This section proves \Lemref{joint:decomposition-lemma}. 
For separable phases $P_x(x) + P_y(y)$ are reduced to convolution estimates via modulation. 
For the normalized mixed phases, the cases \(j > \varrho s\) and \(1 \le j \le \varrho s\) are estimated directly, 
while for \(j \le 0\), we argue by induction on the maximum mixed bidegree.

\subsubsection{Annular estimates and separated phases}\label{core:annular-section}~~

Fix an integer $s \ge s_*$. Let $\Omega_s \in L^\infty(\mathbb{S}^{n-1})$. Denote
\begin{align}
H_j(z) = \Omega_s(z)k_j(z), \qquad T_{j,\Omega_s}^P f(x) = \int_{\mathbb{R}^n} e^{iP(x,y)}H_j(x-y)f(y) \,dy. \label{core:annular-kernel}
\end{align}
where \(H_j(0) = 0\).

We adopt the directional decomposition of Chen-Ji~\cite[Section~6.1]{ChenJi}.
Let \(\rho_s = 2^{-s-10}/n\), and take a maximal family of directions \(\{e_v^s\}_v\) on the sphere satisfying \(|e_v^s - e_w^s| > \rho_s\) (\(v \neq w\)). By maximality, the spherical caps centered at \(e_v^s\) with radius \(\rho_s\) cover the sphere. Assigning each point, in order, to the first cap containing it, we obtain
\begin{align*}
\mathbb{S}^{n-1} = \bigsqcup_v E_v^s, \qquad e_v^s \in E_v^s \subseteq \{\theta : |\theta - e_v^s| \leq \rho_s\}.
\end{align*}
Since the caps of radius \(\rho_s/2\) are pairwise disjoint, we have \(\#\{v\} \lesssim_n 2^{s(n-1)}\). The measure of each \(E_v^s\) is at most \(C_n 2^{-s(n-1)}\), and its diameter is at most \(2\rho_s \leq 2^{-s}\). Take \(\kappa = 1 - \frac{1}{2(n+1)}\), and take a real even function \(\psi \in C_c^\infty(\mathbb{R})\) such that \(\operatorname{supp} \psi \subseteq [-4, 4]\) and \(\psi = 1\) on \([-2, 2]\). Define
\begin{align}
H_{j,v}^s(x) = H_j(x)\mathbf{1}_{E_v^s}(x/|x|),
\quad \widehat{P_v^s}(\xi) = \psi \left( 2^{s(1-\kappa)} \frac{\langle \xi, e_v^s \rangle}{|\xi|} \right),
\quad \Gamma_j^s = \sum_v P_v^s * H_{j,v}^s, \label{core:angular-projection}
\end{align}
where \(H_{j,v}^s(0) = \widehat{P_v^s}(0) = 0\), and \(P_v^s = \mathcal{F}^{-1}(\widehat{P_v^s}) \in \mathcal{S}'\).

Next, we estimate \(H_j - \Gamma_j^s\). From the directional partition of the sphere,
\begin{align*}
\widehat{H_j - \Gamma_j^s} = \sum_v (1 - \widehat{P_v^s})\widehat{H_{j,v}^s}.
\end{align*}
If \(\xi \neq 0\) and \(1 - \widehat{P_v^s}(\xi) \neq 0\), then by the choice of \(\psi\), for \(\theta \in E_v^s\), we have
\begin{align*}
|\langle \xi, \theta \rangle|
\geq |\langle \xi, e_v^s \rangle| - \rho_s |\xi| 
\geq 
(2 \cdot 2^{-s(1-\kappa)} - \rho_s)|\xi| 
\geq 
2^{-s(1-\kappa)}|\xi|.
\end{align*}
Let \(R = 2^j\) and \(N_* = 5(n+1)\). By the smoothness and support condition of \(\phi\), integration by parts along the radial direction yields
\begin{align*}
\left| \int_0^\infty e^{-ir\langle \xi, \theta \rangle} \phi(r/R) \frac{dr}{r} \right| = \left| \int_0^\infty e^{-iRu\langle \xi, \theta \rangle} \frac{\phi(u)}{u} \,du \right| \lesssim (1 + R|\langle \xi, \theta \rangle|)^{-N_*}.
\end{align*}
Combining this 
and summing over the spherical caps, we obtain
\begin{align*}
|\widehat{H_j - \Gamma_j^s}(\xi)| &\lesssim \sum_v \int_{E_v^s} |\Omega_s(\theta)|(1 + R 2^{-s(1-\kappa)}|\xi|)^{-N_*} \,d\sigma(\theta) \\
&= \|\Omega_s\|_1 (1 + R 2^{-s(1-\kappa)}|\xi|)^{-N_*}.
\end{align*}
Therefore, for \(m = 0, 1\), the change of variables \(\eta = R 2^{-s(1-\kappa)}\xi\) gives
\begin{align*}
\int_{\mathbb{R}^n} |\xi|^m |\widehat{H_j - \Gamma_j^s}(\xi)| \,d\xi &\lesssim \|\Omega_s\|_1 \int_{\mathbb{R}^n} |\xi|^m (1 + R 2^{-s(1-\kappa)}|\xi|)^{-N_*} \,d\xi \\
&= \|\Omega_s\|_1 R^{-n-m} 2^{(n+m)(1-\kappa)s} \int_{\mathbb{R}^n} |\eta|^m (1 + |\eta|)^{-N_*} \,d\eta \\
&\lesssim \|\Omega_s\|_1 R^{-n-m} 2^{(n+m)(1-\kappa)s}.
\end{align*}
By Fourier inversion, \(H_j - \Gamma_j^s\) has a bounded \(C^1\) representative. Using \((n+1)(1-\kappa) = 1/2\), we obtain
\begin{align}
\|H_j - \Gamma_j^s\|_\infty &\lesssim \|\Omega_s\|_1 R^{-n} 2^{n(1-\kappa)s}, \notag \\
\|\nabla(H_j - \Gamma_j^s)\|_\infty &\lesssim \|\Omega_s\|_1 R^{-n-1} 2^{s/2}. \label{core:near}
\end{align}
On the other hand, since \(\Omega_s\) is bounded and \(H_{j,v}^s\) is supported on the annulus, \(H_{j,v}^s \in L^2\). By Plancherel's theorem,
\begin{align*}
\|P_v^s * H_{j,v}^s\|_2 \leq \|\psi\|_\infty \|H_{j,v}^s\|_2 < \infty.
\end{align*}

Next, we estimate the decay of the smooth Fourier cut-off kernel \(P_v^s\) away from the origin~\cite[proof of Lemma~2.2]{Seeger}.
Take a real-valued function \(\beta \in C_c^\infty(\mathbb{R}^n)\) whose support is contained in \(\{1/2 \leq |\xi| \leq 2\}\), such that
\begin{align*}
\sum_{k \in \mathbb{Z}} \beta^2(2^{-k}\xi) = 1 \quad (\xi \neq 0), \qquad P_{v,k}^s := \mathcal{F}^{-1}[\beta^2(2^{-k}\cdot)\widehat{P_v^s}].
\end{align*}
By the Leibniz's rule,
\begin{align*}
|\partial_\xi^\mu \widehat{P_v^s}(\xi)| \lesssim 2^{|\mu|(1-\kappa)s}, \quad \frac{1}{2} \leq |\xi| \leq 2, \quad |\mu| \leq n + 2.
\end{align*}

Fix \(x \neq 0\) and \(|\gamma| \leq 1\), and choose \(i\) such that \(|x_i| \geq |x|/\sqrt{n}\). By the homogeneity of degree zero of \(\widehat{P_v^s}\), making the change of variables \(\xi = 2^k\zeta\), and then estimating the integral directly and integrating by parts \(n+2\) times along \(\zeta_i\), respectively, we obtain
\begin{align*}
|\partial_x^\gamma P_{v,k}^s(x)| &= (2\pi)^{-n} 2^{k(n+|\gamma|)} \left| \int_{\mathbb{R}^n} e^{i2^k x \cdot \zeta} (i\zeta)^\gamma \beta^2(\zeta) \widehat{P_v^s}(\zeta) \, d\zeta \right| \\
&\lesssim 2^{k(n+|\gamma|)} \min\{1, 2^{(n+2)(1-\kappa)s} (2^k|x_i|)^{-n-2}\} \\
&\lesssim 2^{(n+2)(1-\kappa)s} 2^{k(n+|\gamma|)} (1 + 2^k|x|)^{-n-2}.
\end{align*}

For \(m = 0, 1\) and \(x \neq 0\), summing separately according to whether \(2^k|x|\) exceeds 1, we obtain
\begin{align*}
\sum_{k \in \mathbb{Z}} 2^{k(n+m)} (1 + 2^k|x|)^{-n-2}
\leq
\sum_{2^k|x| \leq 1} 2^{k(n+m)} + |x|^{-n-2} \sum_{2^k|x| > 1} 2^{k(m-2)}
\lesssim 
|x|^{-n-m}.
\end{align*}
The partial sums of the frequency decomposition satisfy \(\sum_{|k| \leq N} \beta^2(2^{-k}\xi) \leq 1\), so by the dominated convergence theorem, \(\sum_k P_{v,k}^s = P_v^s\) holds in \(\mathcal{S}'\).

On the other hand, the above estimates show that 
\(P_v^s\) has a \(C^1\) representative on \(\mathbb{R}^n \setminus \{0\}\), and
\begin{align*}
|\partial^\gamma P_v^s(x)| \lesssim 2^{(n+2)(1-\kappa)s}|x|^{-n-|\gamma|}, \quad x \neq 0, \quad |\gamma| \leq 1.
\end{align*}
When \(|x| > 4R\), since \(\operatorname{supp} H_{j,v}^s \subseteq \{|z| \leq 2R\}\), we always have \(|x - z| > |x|/2\) in the integral. 
\begin{align*}
\partial_x^\gamma (P_v^s * H_{j,v}^s)(x) = \int_{\operatorname{supp} H_{j,v}^s} \partial^\gamma P_v^s(x - z) H_{j,v}^s(z) \, dz, \quad |\gamma| \leq 1.
\end{align*}
Since \(H_j(x) = 0\), 
we obtain
\begin{align*}
|\nabla(H_j - \Gamma_j^s)(x)| &\leq \sum_v \int_{\operatorname{supp} H_{j,v}^s} |\nabla P_v^s(x - z)| |H_{j,v}^s(z)| \, dz \\
&\lesssim 2^{(n+2)(1-\kappa)s} |x|^{-n-1} \sum_v \|H_{j,v}^s\|_1 \\
&= 2^{(n+2)(1-\kappa)s} |x|^{-n-1} \|\Omega_s\|_1 \int_0^\infty |\phi(u)| \frac{du}{u} \\
&\lesssim \|\Omega_s\|_1 2^{(n+2)(1-\kappa)s} |x|^{-n-1}.
\end{align*}
Combining this with \eqref{core:near}, we obtain
\begin{align}
|\nabla(H_j - \Gamma_j^s)(x)| \lesssim \|\Omega_s\|_1 R^{-n-1} 2^{(n+2)(1-\kappa)s} \left(1 + \frac{|x|}{R}\right)^{-n-1}, \quad x \in \mathbb{R}^n. \label{core:complement-gradient}
\end{align}

Let $\ell(L) = R2^{-s}$, and let $f_L \in L^1(\mathbb{R}^n)$ be supported on $L$ with $\int_L f_L(y)dy = 0$. For $y \in L$ and $u \in [c_L, y]$, we have
\begin{align*}
|y - c_L| \lesssim_n R2^{-s}, \qquad 1 + \frac{|x - u|}{R} \approx_n 1 + \frac{|x - c_L|}{R}.
\end{align*}
By the mean value estimate and \eqref{core:complement-gradient}, we obtain
\begin{align}\label{core:complement-pointwise}
|[(H_j - \Gamma_j^s) * f_L](x)| 
&=\notag
\left| \int_L [(H_j - \Gamma_j^s)(x - y) - (H_j - \Gamma_j^s)(x - c_L)] f_L(y)dy \right| 
\\&\leq\notag
\int_L |y - c_L| \sup_{u \in [c_L, y]} |\nabla(H_j - \Gamma_j^s)(x - u)| |f_L(y)|dy 
\\&\lesssim
\|\Omega_s\|_1 \|f_L\|_1 R^{-n} 2^{-ns/[2(n+1)]} \left( 1 + \frac{|x - c_L|}{R} \right)^{-n-1},
\end{align}
where the last step uses $1 - (n + 2)(1 - \kappa) = n/[2(n + 1)]$.

Take $h \in L_{\text{loc}}^1(\mathbb{R}^n)$. For any $z \in \widehat{L}$ and integer $k \geq 0$, the ball $B(c_L, 2^{k+1}R)$ is contained in a cube centered at $z$ with side length $C_n 2^k R$. Decomposing according to dyadic scales of the distance to $c_L$, we obtain
\begin{align*}
R^{-n} \int_{\mathbb{R}^n} \left(1 + \frac{|x - c_L|}{R}\right)^{-n-1} |h(x)|dx &\lesssim \sum_{k \geq 0} 2^{-k}(2^k R)^{-n} \int_{|x - c_L| < 2^{k+1}R} |h(x)|dx \\
&\lesssim \sum_{k \geq 0} 2^{-k} M_1 h(z) \lesssim M_1 h(z).
\end{align*}

Substituting this into the above pointwise estimate and then taking the infimum over $z \in \widehat{L}$, we obtain
\begin{align}
\int_{\mathbb{R}^n} |(H_j - \Gamma_j^s) * f_L| |h|dx \lesssim \|\Omega_s\|_1 2^{-ns/[2(n+1)]} \|f_L\|_1 \inf_{z \in \widehat{L}} M_1 h(z). \label{core:complement}
\end{align}
When $f_L = 0$ or $\Omega_s = 0$, the right-hand side is conventionally set to 0. In all other cases, the right-hand side is allowed to be $+\infty$. Taking $h \equiv 1$ immediately yields the corresponding $L^1$ estimate.

The $L^2$ estimate of the main term uses a lemma of Seeger. Let $j \in \mathbb{Z}$, $r > 0$, and $\theta \in \mathbb{S}^{n-1}$. The kernel \(H_j\) satisfies the conditions
\begin{align*}
\operatorname{supp} H_j \subseteq \{x : 2^{j-2} \leq |x| \leq 2^{j+2}\}, \qquad \sup_{j,r,\theta} \max_{0 \leq \ell \leq N} r^{n+\ell} |\partial_r^\ell H_j(r\theta)| \leq \mathfrak{M}_N \quad (N\in \mathbb{Z}_{+}).
\end{align*}
The spherical partition constructed earlier satisfies $\operatorname{diam}(E_v^s) \leq 2^{-s}$. Since $\ell(L) = 2^{k_L}$, the scale condition $2^{m-1} < \ell(L) \leq 2^m$ in Seeger's lemma is equivalent to $k_L = m$ here.
\begin{lemma}[{\cite[Lemma 2.1]{Seeger}}]\label{core:seeger-lemma}
Let \(0 < \kappa < 1\), integer \(s > 3\), and let \(\Gamma_j^s\) be given by \eqref{core:angular-projection}. Assume that the interiors of the dyadic cubes \(L\) are pairwise disjoint, and
\begin{align*}
\operatorname{supp} f_L \subseteq L, \qquad \|f_L\|_1 \leq \alpha|L|, \qquad \sum_L \|f_L\|_1 < \infty.
\end{align*}

Let $F_m = \sum_{k_L=m} f_L$. Then
\begin{align*}
\left\| \sum_{j \in \mathbb{Z}} \Gamma_j^s * F_{j-s} \right\|_2^2 \lesssim \mathfrak{M}_0^2 2^{-s(1-\kappa)} \alpha \sum_L \|f_L\|_1.
\end{align*}

The blocks \(f_L\) may have nonzero means.
\end{lemma}
To show that the series converges in $L^2$, take \(M \geq 0\) and an arbitrary finite set \(J \subseteq \{j \in \mathbb{Z} : |j| > M\}\). Applying the finite sum estimate to the blocks satisfying \(k_L + s \in J\), we obtain
\begin{align*}
\left\| \sum_{j \in J} \Gamma_j^s * F_{j-s} \right\|_2^2 &\lesssim \mathfrak{M}_0^2 2^{-s(1-\kappa)} \alpha \sum_{k_L+s \in J} \|f_L\|_1 \\
&\leq \mathfrak{M}_0^2 2^{-s(1-\kappa)} \alpha \sum_{|k_L+s| > M} \|f_L\|_1 \to 0 \quad (M \to \infty).
\end{align*}
The right-hand side is independent of \(J\). hence, by the Cauchy criterion, the series converges in $L^2$.

For the kernel \(H_j\) in this paper, the annular support is given by the support condition of $\phi$.
Taking a bounded representative of \(\Omega_s\), let \(u = 2^{-j}r\). Fixing $\theta$ and differentiating radially, we have
\begin{align*}
r^{n+\ell} \partial_r^\ell H_j(r\theta) = \Omega_s(\theta) u^{n+\ell} \partial_u^\ell [u^{-n} \phi(u)].
\end{align*}
Since $\phi$ is smooth and supported away from the origin, the right-hand side is uniformly bounded with respect to $j, r, \theta$, and one may take \(\mathfrak{M}_0 = \|\phi\|_\infty \|\Omega_s\|_\infty\). Given a finite set \(\mathcal{J}_s \subseteq \mathbb{Z}\), applying \Lemref{core:seeger-lemma} to the blocks satisfying \(k_L + s \in \mathcal{J}_s\), we obtain
\begin{align}
\left\| \sum_{j \in \mathcal{J}_s} \Gamma_j^s * F_{j-s} \right\|_2^2 \lesssim \|\Omega_s\|_\infty^2 2^{-s(1-\kappa)} \alpha \sum_L \|f_L\|_1. \label{core:seeger}
\end{align}
The implicit constant depends only on $n$ and the fixed $\phi, \psi$.

Next, we treat the separable phases using the main term estimate of \eqref{core:seeger} and the block-wise estimate of \eqref{core:complement}.
\begin{lemma}\label{core:pure-lemma}
Under the assumptions of \eqref{core:blocks}, fix $s \ge s_*$, and let $P(x,y) = P_x(x) + P_y(y)$. Define
\begin{align}
G_{j,s} := e^{iP_x}[\Gamma_j^s * (e^{iP_y} B_{j-s})], \quad E_{j,s} := e^{iP_x}[(H_j - \Gamma_j^s) * (e^{iP_y} B_{j-s})]. \label{core:pure-decomposition}
\end{align}
Then $T_{j,\Omega_s} B_{j-s} = G_{j,s} + E_{j,s}$ holds almost everywhere. For any finite set $\mathcal{J}_s \subseteq \mathbb{Z}$, we have
\begin{align}
\left\| \sum_{j \in \mathcal{J}_s} G_{j,s} \right\|_2^2 \lesssim \|\Omega_s\|_\infty^2 2^{-s/[2(n+1)]} \alpha \sum_{L \in \mathcal{Q}} \|b_L\|_1. \label{core:pure-energy}
\end{align}
If the blocks also satisfy \eqref{eqdf:adapted_moment}, then for any measurable function $h$, we have
\begin{align}
\sum_{j \in \mathcal{J}_s} \int_{\mathbb{R}^n} |E_{j,s}| |h| \, dx \lesssim \|\Omega_s\|_1 2^{-ns/[2(n+1)]} \sum_{L \in \mathcal{Q}} \|b_L\|_1 \inf_{z \in \widehat{L}} M_1 h(z). \label{core:pure-error}
\end{align}
\end{lemma}
\begin{proof}
For each fixed $j$, from $H_j = \Omega_s k_j$ we have $H_j \in L^\infty$, and \eqref{core:near} gives $H_j - \Gamma_j^s \in L^\infty$; hence \(\Gamma_j^s\) also has a bounded representative. Since $B_{j-s} \in L^1$, the convolution integrals in \eqref{core:pure-decomposition} converge absolutely. Then we obtain
\begin{align*}
T_{j,\Omega_s} B_{j-s}(x) &= e^{iP_x(x)} \int_{\mathbb{R}^n} H_j(x-y) e^{iP_y(y)} B_{j-s}(y) \, dy \\
&= e^{iP_x(x)} [\Gamma_j^s * (e^{iP_y} B_{j-s}) + (H_j - \Gamma_j^s) * (e^{iP_y} B_{j-s})](x) \\
&= G_{j,s}(x) + E_{j,s}(x).
\end{align*}

Let $f_L = e^{iP_y} b_L$. Modulation preserves the support and the $L^1$ norm of the blocks, and $F_{j-s} = \sum_{k_L=j-s} f_L = e^{iP_y} B_{j-s}$. Since all \(G_{j,s}\) share the common factor $e^{iP_x}$, we can first sum the convolution terms, and then use $|e^{iP_x}| = 1$ and \eqref{core:seeger} to obtain
\begin{align*}
\left\| \sum_{j \in \mathcal{J}_s} G_{j,s} \right\|_2^2 = \left\| \sum_{j \in \mathcal{J}_s} \Gamma_j^s * F_{j-s} \right\|_2^2 
&\lesssim 
\|\Omega_s\|_\infty^2 2^{-s(1-\kappa)} \alpha \sum_{L \in \mathcal{Q}} \|f_L\|_1 
\\&= 
\|\Omega_s\|_\infty^2 2^{-s/[2(n+1)]} \alpha \sum_{L \in \mathcal{Q}} \|b_L\|_1,
\end{align*}
where the last step uses $1 - \kappa = 1/[2(n+1)]$. This yields \eqref{core:pure-energy}.

To estimate the error term, we first translate \eqref{eqdf:adapted_moment} into the zero-mean condition for the modulated blocks. 
From $P(c_L,y) = P_x(c_L) + P_y(y)$,
\begin{align*}
\int_L f_L(y) \, dy = e^{-iP_x(c_L)} \int_L e^{iP(c_L,y)} b_L(y) \, dy = 0.
\end{align*}
Moreover, the convolution $(H_j - \Gamma_j^s) * (\cdot)$ maps $L^1$ continuously into $L^\infty$, and
\begin{align*}
\sum_{k_L=j-s} \|(H_j - \Gamma_j^s) * f_L\|_\infty \le \|H_j - \Gamma_j^s\|_\infty \sum_{k_L=j-s} \|b_L\|_1 < \infty.
\end{align*}
Therefore, $(H_j - \Gamma_j^s) * F_{j-s}$ can be expanded as an absolutely convergent sum of block convolutions.
Taking $h \in L_{\text{loc}}^1(\mathbb{R}^n)$, applying \eqref{core:complement} block by block, and then combining the sums according to the unique scale $j = k_L + s$ associated with each \(L\), we obtain
\begin{align*}
\sum_{j \in \mathcal{J}_s} \int_{\mathbb{R}^n} |E_{j,s}(x)| |h(x)| \, dx &= \sum_{j \in \mathcal{J}_s} \int_{\mathbb{R}^n} \left| \sum_{k_L=j-s} [(H_j - \Gamma_j^s) * f_L](x) \right| |h(x)| \, dx \\
&\leq \sum_{j \in \mathcal{J}_s} \sum_{k_L=j-s} \int_{\mathbb{R}^n} |(H_j - \Gamma_j^s) * f_L| |h| \, dx \\
&\lesssim \|\Omega_s\|_1 2^{-ns/[2(n+1)]} \sum_{\substack{L \in \mathcal{Q} \\ k_L+s \in \mathcal{J}_s}} \|b_L\|_1 \inf_{z \in \widehat{L}} M_1 h(z).
\end{align*}
Extending the sum on the right-hand side to $\mathcal{Q}$ yields \eqref{core:pure-error}. 
\end{proof}

\subsubsection{Sublevel-set estimates and correlations at two centers}~~

The following estimates are used for the case $j > \varrho s$, as well as for boxes satisfying $\mathfrak{M}_h > 2^{\sigma_0 s}$ when $1 \leq j \leq \varrho s$, where $\mathfrak{M}_h$ is the sum of the absolute values of the coefficients of the normalized mixed terms. For $Q(u) = \sum_\gamma Q_\gamma u^\gamma$, denote
\begin{align*}
\|Q\|_{\text{coef}} := \sum_\gamma |Q_\gamma|, \qquad \|Q\|_{\text{nc}} := \sum_{|\gamma| \geq 1} |Q_\gamma|.
\end{align*}
\begin{lemma}[{\cite[Lemma 4.1]{ChenJi}}]
Let $U \subseteq \mathbb{R}^d$ be a fixed bounded box with nonempty interior, and let $Q$ be a nonzero real polynomial of degree at most $D$, where $D \geq 1$. Denote $B = \|Q\|_{\text{coef}}$. Then
\begin{align}
|\{u \in U : |Q(u)| \leq \eta B\}| \lesssim_{U,d,D} \eta^{1/D}, \qquad 0 < \eta < 1. \label{core:sublevel}
\end{align}
Fix $C_0 > 0$ and \(0 < \eta < 1\). Let $\mathcal{L}$ be a family of cubes with sides parallel to the coordinate axes and side lengths at most $h_0 \leq 1$, such that each \(L \in \mathcal{L}\) intersects $\{u \in U : |Q(u)| \leq \eta B_0\}$, where $0 < B_0 \leq C_0 B$. Then
\begin{align}
\left| \bigcup_{L \in \mathcal{L}} L \right| \lesssim_{U,d,D,C_0} (\eta + h_0)^{1/D}. \label{core:enlarged-sublevel}
\end{align}
For any real polynomial $Q$ of degree at most $D$ and any $|u_0| \leq C_0$, we have
\begin{align}
\|Q(\cdot + u_0)\|_{\text{nc}} = \|Q(\cdot + u_0) - Q(u_0)\|_{\text{nc}} \approx_{d,D,C_0} \|Q\|_{\text{nc}}. \label{core:translation}
\end{align}
\end{lemma}

Chen and Ji use the following sublevel-set estimate when the unit sphere in $e^\perp$ has positive dimension.

\begin{lemma}[{\cite[Lemma 4.2]{ChenJi}}]
\label{core:sphere-lemma}
Let $k\geq1$, and let $F$ be the restriction to $\mathbb S^k$ of a real polynomial of degree at most $D$. If $F\not\equiv0$, then
\begin{align*}
&\sigma\{\theta\in\mathbb S^k:
|F(\theta)|\leq\eta\|F\|_\infty\}
\lesssim_{k,D}\eta^{1/(2D)},
\qquad 0<\eta<1,
\end{align*}
where $\|F\|_\infty\coloneqq \max_{\mathbb S^k}|F|$.
\end{lemma}

For $e\in\mathbb S^{n-1}$ the unit sphere in $e^\perp$ is isometric to $\mathbb S^{n-2}$. In $n=2$ the two points carry counting measure.

Squaring the $L^2$ norm gives a correlation with centers $y$ and $z$ and phase $P(x,y)-P(x,z)$. 
Let $R\ge r>0$ and $y\ne z$. Set $d\coloneqq|y-z|$ and $e\coloneqq(y-z)/d$. Take a real polynomial $Q$ of degree at most $D$ and $a\in C_c^2(\mathbb R^n)$.
For $\theta\in\mathbb S^{n-1}\cap e^\perp$, set
\begin{gather*}
a_\theta(u_0,v_0)\coloneqq a(z+r(u_0e+v_0\theta)),
\qquad (u_0,v_0)\in\mathbb R\times(0,\infty).
\end{gather*}
Assume
\begin{align}
\begin{gathered}
\operatorname{supp}a\subseteq
\{x:c_*r\le|x-z|\le C_*r,\ c_*R\le|x-y|\le C_*R\},
\qquad 0<c_*<C_*,
\\
\sup_\theta\max_{i+j\le2} \|\partial_{u_0}^i\partial_{v_0}^j a_\theta\|_\infty\le C_a.
\end{gathered}
\label{core:two-center-amplitude}
\end{align}
\begin{gather*}
a_\theta(u_0,v_0)\ne0
\Longrightarrow |u_0|\le C_*,\quad 0<v_0\le C_*.
\end{gather*}
For fixed $s$, write
\begin{align}
&I\coloneqq R^{-n}r^{-n}\int_{\mathbb R^n}
e^{iQ(x)}a(x)
\Omega_s\!\left(\frac{x-y}{|x-y|}\right)
\overline{\Omega_s\!\left(\frac{x-z}{|x-z|}\right)}\,dx.
\label{core:two-center-kernel}
\end{align}

For the correlation in \eqref{core:two-center-kernel}, we use the two-center estimate of Chen and Ji \cite[Lemma~4.6]{ChenJi}, with the dependence on $\|\Omega_s\|_\infty$ written explicitly.

\begin{lemma}[{\cite[Lemma 4.6]{ChenJi}}]
\label{core:two-center-lemma}
Let $R \geq r > 0$, $y \neq z$, $\Omega_s \in L^\infty(\mathbb{S}^{n-1})$, and let the amplitude $a \in C_c^2(\mathbb{R}^n)$ satisfy \eqref{core:two-center-amplitude}. Let $Q$ be a non-constant real polynomial of degree at most $D$, let $Q_m$ be its highest-degree homogeneous part, and denote $A_m = \|Q_m\|_{\text{coef}}$. Then the integral \(I\) defined in \eqref{core:two-center-kernel} satisfies
\begin{align}
|I| \lesssim \|\Omega_s\|_\infty^2 R^{-n} \min \left\{ 1, \left(1 + \frac{r}{d}\right)^{16} \left( \frac{d}{r^{m+1}A_m} \right)^{1/(258D)} \right\}. \label{core:two-center}
\end{align}
If \(R = r\) and \(d/R \leq C_H\), where \(C_H\) is a fixed constant, then
\begin{align}
|I| \lesssim \|\Omega_s\|_\infty^2 R^{-n} \min \left\{ 1, \left(1 + \frac{R}{d}\right)^{16} \|Q(z + R\cdot)\|_{\text{nc}}^{-1/(258D)} \right\}. \label{core:two-center-equal}
\end{align}
The implicit constants depend only on \(n, D, c_*, C_*, C_a\), and in \eqref{core:two-center-equal} may additionally depend on \(C_H\).
\end{lemma}
\setcounter{equation}{25}
When $Q$ is constant or \(y = z\), it follows from $\operatorname{supp} a \subseteq B(z, C_*r)$ and \(\|a\|_\infty \leq C_a\) that, estimating the integral directly, we obtain
\begin{align*}
|I| \lesssim R^{-n} r^{-n} |B(z, C_*r)| \|\Omega_s\|_\infty^2 \lesssim R^{-n} \|\Omega_s\|_\infty^2.
\end{align*}
In the mixed phase estimates below, we take $\varrho = [800D(n + 2)^3]^{-1}$, \(c_0 = 1/(258D)\), and \(N = 16\).

\subsubsection{Scales \texorpdfstring{$j>\varrho s$}{above rho s}}~~

Assume \(P\) contains mixed terms. For \(j \ge k\), take \(R = 2^j\) and \(r = 2^k\), corresponding to the centers \(z\) and \(y\), respectively. Let \(a_{jk}(x) = (rR)^n k_k(x - y)k_j(x - z)\). By a change of variables, we obtain
\begin{align*}
a_{jk}(y + rw) = k_0(w)k_0\left(\frac{y - z}{R} + \frac{r}{R}w\right).
\end{align*}
By the supports of the two annuli,
\begin{align*}
\operatorname{supp} a_{jk} \subseteq \{x : r/2 \le |x - y| \le 2r, \ R/2 \le |x - z| \le 2R\}.
\end{align*}
Since \(r/R \le 1\),
\begin{align*}
\max_{|\beta| \le 2} \|\partial_w^\beta[a_{jk}(y + r\cdot)]\|_\infty \lesssim_{\phi,n} 1.
\end{align*}
After taking the complex conjugate of the correlation integral, take the centers \((z, y)\) and the phase \(P(x, z) - P(x, y)\) in \eqref{core:two-center-kernel}. If \(y \neq z\) and the phase difference is non-constant, apply \eqref{core:two-center}. In the remaining cases, we directly use the size estimates of the kernel.

For \(j > \varrho s\), 
we estimate on the original stopping cubes of each block. Denote by \(a_{\alpha,\beta}\) the coefficient of \(x^\alpha y^\beta\) in \(P\). Among the nonzero mixed terms, we first compare \(|\alpha|\), and then compare \(|\beta|\); the maximum bidegree is denoted by \((m, l)\). First assume that
\begin{align}
1 \le \sum_{\substack{|\alpha|=m \\ |\beta|=l}} |a_{\alpha,\beta}| \le 2^D. \label{joint:normalization}
\end{align}
The general case follows from dyadic dilations. Take
\begin{align*}
\beta_H = \frac{c_0 \varrho}{4(N + c_0)}, \qquad \kappa_1 = \frac{\beta_H}{D}.
\end{align*}

\begin{lemma}[{\cite[Theorem~3.1]{ChenJi}}]\label{joint:high-lemma}
Assume \eqref{joint:normalization} and suppose only finitely many blocks are nonzero. For every $s\ge s_*$ and finite $\mathcal J_s\subseteq\{j\in\mathbb Z:j>\varrho s\}$,
\begin{align*}
&\biggl\lVert\sum_{j\in\mathcal J_s}T_{j,\Omega_s}B_{j-s}\biggr\rVert_2^2
\le C\alpha\|\Omega_s\|_\infty^2 2^{-\kappa_1s}
\sum_{j\in\mathcal J_s}\|B_{j-s}\|_1 \le C\alpha\|\Omega_s\|_\infty^2 2^{-\kappa_1s}
\sum_{L\in\mathcal Q}\|b_L\|_1.
\end{align*}
Here $C$ depends only on $n,D,\phi$.
\end{lemma}
\begin{proof}
Denote \(Q_\alpha(y) = \sum_\beta a_{\alpha,\beta}y^\beta\). By the normalization, one may take \(|\alpha_*| = m\) such that \(\sum_{|\beta|=l} |a_{\alpha_*,\beta}| \gtrsim_{n,D} 1\), and let \(F = Q_{\alpha_*}\). For \(j, k \in \mathcal{J}_s\), denote
\begin{align*}
K_{jk}(y,z) = \int_{\mathbb{R}^n} e^{i[P(x,y)-P(x,z)]} H_k(x-y) \overline{H_j(x-z)} \, dx.
\end{align*}
When \(k \le j\), take \(r = 2^k\) and \(R = 2^j\). By the supports of the two annuli and the size of the kernels,
\begin{align*}
|K_{jk}(y,z)| \lesssim \|\Omega_s\|_\infty^2 (rR)^{-n} |B(y, 2r)| \mathbf{1}_{B(z, CR)}(y) \lesssim \|\Omega_s\|_\infty^2 R^{-n} \mathbf{1}_{B(z, CR)}(y).
\end{align*}
Fix \(j, z\), and let
\begin{align*}
\mathcal{N} &= \{y : |y - z| \le R 2^{-\beta_H s}\}, \\
\mathcal{Z} &= \{y \in B(z, CR) : |F(y) - F(z)| \le R 2^{-\beta_H s}\}, \\
\mathcal{G} &= B(z, CR) \setminus (\mathcal{N} \cup \mathcal{Z}).
\end{align*}
The cubes involved in the summation satisfy \(\ell(L) = 2^{k-s} \le R 2^{-s}\) and have pairwise disjoint interiors. Since \(\|b_L\|_1 \le \alpha|L|\), it suffices to control the total volume of the dyadic cubes intersecting each region. For \(\mathcal{N}\) and \(B(z, CR)\), increase the radius by \(C_n R 2^{-s}\). For \(\mathcal{Z}\), make the change of variables \(y = z + Ru\); then
\begin{align*}
\|F(z + R\cdot) - F(z)\|_{\text{coef}} \ge R^l \sum_{|\beta|=l} |a_{\alpha_*,\beta}| \gtrsim R^l.
\end{align*}
We can apply \eqref{core:enlarged-sublevel} on a fixed cube containing \(B(0, C')\) with \(B_0 = R\), \(h_0 = 2^{-s}\), and \(\eta = 2^{-\beta_H s}\). Then
\begin{align*}
\sum_{\substack{k \in \mathcal{J}_s \\ k \le j}} \int_E |B_{k-s}(y)| \, dy 
\lesssim 
\sum_{\substack{L \in \mathcal{Q}, L \cap E \ne \varnothing \\ k_L + s \in \mathcal{J}_s, k_L + s \le j}} \alpha|L| 
\lesssim 
\alpha R^n \begin{cases} (2^{-\beta_H s} + 2^{-s})^n, & E = \mathcal{N}, \\ (2^{-\beta_H s} + 2^{-s})^{1/D}, & E = \mathcal{Z}, \\ 1, & E = B(z, CR). \end{cases}
\end{align*}
For \(y \in \mathcal{G}\), denote \(d = |y - z|\). The pure \(x\)-terms cancel in the phase difference, and
\begin{align*}
A_m = \sum_{|\alpha|=m} |Q_\alpha(y) - Q_\alpha(z)| \ge |F(y) - F(z)| > R 2^{-\beta_H s}, \qquad R 2^{-\beta_H s} < d \le
\end{align*}
Therefore, the degree of the phase difference is \(m\). Apply \eqref{core:two-center} to the conjugate correlation kernel in the order \((z, y)\). Since \(r \le R\), \(r > 2^{\varrho s}\), and \((N + c_0)\beta_H = c_0\varrho/4\),
\begin{align*}
|K_{jk}(y,z)| &\lesssim \|\Omega_s\|_\infty^2 R^{-n} \left(1 + \frac{r}{d}\right)^N \left( \frac{d}{r^{m+1}A_m} \right)^{c_0} \\
&\lesssim \|\Omega_s\|_\infty^2 R^{-n} 2^{(N+c_0)\beta_H s - c_0(m+1)\varrho s} \\
&\lesssim \|\Omega_s\|_\infty^2 R^{-n} 2^{-7c_0\varrho s/4}.
\end{align*}
Use the size bounds on \(\mathcal{N} \cup \mathcal{Z}\) and the decay bound on \(\mathcal{G}\). Combining \(0 < \beta_H < 1\) and \(\kappa_1 = \beta_H/D\), we obtain
\begin{align*}
\sum_{\substack{k \in \mathcal{J}_s \\ k \le j}} \int_{\mathbb{R}^n} |K_{jk}(y,z)| |B_{k-s}(y)| \, dy 
\lesssim 
\alpha \|\Omega_s\|_\infty^2 \left( 2^{-n\beta_H s} + 2^{-\kappa_1 s} + 2^{-7c_0\varrho s/4} \right) 
\lesssim 
\alpha \|\Omega_s\|_\infty^2 2^{-\kappa_1 s}.
\end{align*}
Expanding the square of the \(L^2\) norm, and using Hermitian symmetry to reduce to \(k \le j\). Then using the fact that each block \(L\) appears only when \(j = k_L + s\), we obtain
\begin{align*}
\left\| \sum_{j \in \mathcal{J}_s} T_{j,\Omega_s} B_{j-s} \right\|_2^2 &\le 2 \sum_{j \in \mathcal{J}_s} \int_{\mathbb{R}^n} |B_{j-s}(z)| \sum_{\substack{k \in \mathcal{J}_s \\ k \le j}} \int_{\mathbb{R}^n} |K_{jk}(y,z)| |B_{k-s}(y)| \, dy \, dz \\
&\lesssim \alpha \|\Omega_s\|_\infty^2 2^{-\kappa_1 s} \sum_{j \in \mathcal{J}_s} \|B_{j-s}\|_1 \\
&\le C\alpha \|\Omega_s\|_\infty^2 2^{-\kappa_1 s} \sum_{L \in \mathcal{Q}} \|b_L\|_1.
\end{align*}
\end{proof}

\subsubsection{Scales \texorpdfstring{$1\le j\le\varrho s$}{from 1 to rho s}}\label{core:small-section}~~

Assume \(P\) contains mixed terms. Fix \(s \ge s_*\) and \(1 \le j \le \varrho s\), and denote \(R = 2^j\). Following the local phase coordinates of Chen-Ji~\cite[Section~5.1]{ChenJi}, for \(h \in \mathbb{Z}^n\), let \(I_h = R(h + [0, 1)^n)\) and \(x_h = Rh\). Take a fixed \(C_{\text{loc}} > 2\) and define
\begin{align}
\mathcal{Q}_h = \{L \in \mathcal{Q} : \ell(L) = R2^{-s}, \ \operatorname{dist}(L, I_h) \le C_{\text{loc}}R\}, \qquad b_h = \sum_{L \in \mathcal{Q}_h} b_L.\label{core:localization} 
\end{align}
If \(L \in \mathcal{Q}_h\), then \(|h - c_L/R| \lesssim 1\), so each \(L\) belongs to only boundedly many \(\mathcal{Q}_h\). Hence
\begin{align*}
\sum_h \sum_{L \in \mathcal{Q}_h} \|b_L\|_1 = \sum_{k_L=j-s} \#\{h : L \in \mathcal{Q}_h\}\|b_L\|_1 \lesssim \|B_{j-s}\|_1.
\end{align*}
Take fixed cubes \(U_1 \Subset U_0\) such that \(x_h + RU_1\) contains \(I_h\) and all the cubes in \(\mathcal{Q}_h\). Since these cubes have equal side lengths and pairwise disjoint interiors, \(\mathcal{Q}_h\) is finite. Translating and dilating a fixed smooth cutoff function yields
\begin{align*}
0 \le \chi_h^x, \chi_h^y \le 1, \qquad \operatorname{supp} \chi_h^x \cup \operatorname{supp} \chi_h^y \subseteq x_h + RU_0, \\
\chi_h^x|_{I_h} = 1, \qquad \chi_h^y|_{x_h + RU_1} = 1, \qquad \|\partial^\mu \chi_h^x\|_\infty + \|\partial^\mu \chi_h^y\|_\infty \lesssim_\mu R^{-|\mu|}.
\end{align*}
For \(x \in I_h\), by the annular support of \(k_j\), only the blocks in \(\mathcal{Q}_h\) contribute. Thus
\begin{align}\label{core:localized-operator}
U_h := \chi_h^x T_{j,\Omega_s}(\chi_h^y b_h) = \chi_h^x T_{j,\Omega_s}b_h,
\quad
\mathbf{1}_{I_h} T_{j,\Omega_s}B_{j-s} = \mathbf{1}_{I_h} U_h,
\quad
T_{j,\Omega_s}B_{j-s} = \sum_h \mathbf{1}_{I_h}U_h.
\end{align}
Denote \(A_h(x) = P(x, x_h) - P(x_h, x_h)\) and \(C_h(y) = P(x_h, y) - P(x_h, x_h)\). Decomposing the phase centered at \(x_h\) gives
\begin{align}
P(x, y) = P(x_h, x_h) + A_h(x) + C_h(y) + \Pi_h(x, y), \notag \\
\Pi_h(x, y) = \sum_{\substack{|\alpha|, |\beta| \ge 1 \\ |\alpha| + |\beta| \le D}} a_{\alpha\beta}^h \left( \frac{x - x_h}{R} \right)^\alpha \left( \frac{y - x_h}{R} \right)^\beta. \label{core:phase}
\end{align}
Consequently, \(\Pi_h(x, x_h) = \Pi_h(x_h, y) = 0\). Denote \(\mathfrak{M}_h = \sum_{\alpha,\beta} |a_{\alpha\beta}^h|\), and take \(N_0 = 4n + 6\) and \(0 < \sigma_0 < [800N_0(n + 2)^3]^{-1}\).

\textbf{The case \(\mathfrak{M}_h \le 2^{\sigma_0 s}\).} 

Expand \(e^{i\Pi_h}\) in a Fourier series; after summing over the coefficients, the exponential decay in \(s\) given by \eqref{core:seeger} is still maintained. For cubes \(I_h\) with \(\mathfrak{M}_h > 2^{\sigma_0 s}\), the decay is obtained by the equal-scale two-center estimates.

Take \(L_0\) sufficiently large, and choose fixed smooth cutoff functions such that
\begin{align*}
U_0 \Subset (-L_0, L_0)^n, \qquad \chi_1, \chi_2 \in C_c^\infty((-L_0, L_0)^n), \qquad \chi_1|_{U_0} = \chi_2|_{U_0} = 1.
\end{align*}

Denote \(\widetilde{\Pi}_h(u, v) = \Pi_h(x_h + Ru, x_h + Rv)\). Let \(c_\gamma^h\) be the Fourier coefficients of the \(2L_0\)-periodic extension of \(\chi_1(u)\chi_2(v)e^{i\widetilde{\Pi}_h(u,v)}\), where \(\gamma = (\gamma_1, \gamma_2) \in \mathbb{Z}^{2n}\). When \((x - x_h)/R, (y - x_h)/R \in (-L_0, L_0)^n\),
\begin{align}
\chi_1 \left( \frac{x - x_h}{R} \right) \chi_2 \left( \frac{y - x_h}{R} \right) e^{i\Pi_h(x,y)} = \sum_{\gamma \in \mathbb{Z}^{2n}} c_\gamma^h e^{i\pi \gamma_1 \cdot (x-x_h)/(L_0R)} e^{i\pi \gamma_2 \cdot (y-x_h)/(L_0R)}. \label{core:fourier}
\end{align}

\begin{lemma}[{\cite[Lemma 5.1]{ChenJi}}]
\label{core:coefficient-lemma}
The Fourier coefficients satisfy
\begin{align*}
|c_\gamma^h|
&\lesssim(1+\mathfrak M_h)^{4n+4}
(1+|\gamma_1|+|\gamma_2|)^{-4n-4},\\
\sum_\gamma|c_\gamma^h|(1+|\gamma_2|+\mathfrak M_h)
&\lesssim(1+\mathfrak M_h)^{4n+5}.
\end{align*}
The constants depend only on $n,D,L_0,\chi_1,\chi_2$.
\end{lemma}

For cubes \(I_h\) satisfying \(\mathfrak{M}_h \le 2^{\sigma_0 s}\), by \Lemref{core:coefficient-lemma},
\begin{align}
\sum_\gamma |c_\gamma^h|(1 + |\gamma_2| + \mathfrak{M}_h) \lesssim (1 + \mathfrak{M}_h)^{4n+5} \lesssim 2^{N_0 \sigma_0 s}. \label{core:coefficients}
\end{align}
In the localized integral for \(U_h\), both cutoff factors in \eqref{core:fourier} are equal to 1. Fix \(j, s, h\), and subtract the mean of each Fourier mode over the original cube \(L\). Define
\begin{align}
f_{L,\gamma_2}(y) &:= e^{iC_h(y)} e^{i\pi \gamma_2 \cdot (y-x_h)/(L_0 R)} b_L(y), \notag \\
m_{L,\gamma_2} &:= \int_L f_{L,\gamma_2}(y) \, dy, \notag \\
\tilde{f}_{L,\gamma_2} &:= f_{L,\gamma_2} - \frac{m_{L,\gamma_2}}{|L|}\mathbf{1}_L, \label{core:mean-correction} \\
F_{\gamma_2} &:= \sum_{L \in \mathcal{Q}_h} f_{L,\gamma_2}, \quad \tilde{F}_{\gamma_2} := \sum_{L \in \mathcal{Q}_h} \tilde{f}_{L,\gamma_2}. \notag
\end{align}
The corrected blocks \(\tilde{f}_{L,\gamma_2}\) are supported in \(L\), and \(\int_L \tilde{f}_{L,\gamma_2} = 0\). Since the modulus of the modulating factor is 1,
\begin{align*}
\|\tilde{f}_{L,\gamma_2}\|_1 &\le \|f_{L,\gamma_2}\|_1 + |m_{L,\gamma_2}| \le 2\|b_L\|_1 \le 2\alpha|L|, \\
F_{\gamma_2} - \tilde{F}_{\gamma_2} &= \sum_{L \in \mathcal{Q}_h} \frac{m_{L,\gamma_2}}{|L|}\mathbf{1}_L.
\end{align*}
In the \(x\)-variable, denote
\begin{align*}
w_{h,\gamma_1}(x) := \chi_h^x(x)e^{i[P(x_h,x_h)+A_h(x)]}e^{i\pi \gamma_1 \cdot (x-x_h)/(L_0 R)}, \qquad |w_{h,\gamma_1}| \le 1.
\end{align*}
From the definition of \(H_j\) and the size estimates for \(H_j - \Gamma_j^s\) in \eqref{core:near},
\begin{align*}
H_j, H_j - \Gamma_j^s, \Gamma_j^s \in L^\infty, \qquad \|F_{\gamma_2}\|_1 + \|\tilde{F}_{\gamma_2}\|_1 \le 3 \sum_{L \in \mathcal{Q}_h} \|b_L\|_1 = 3\|b_h\|_1.
\end{align*}
By \eqref{core:coefficients} and Young's inequality, the following convolution series converges absolutely in \(L^\infty\). Substituting \eqref{core:fourier} term by term into the integral defining \(U_h\), and then splitting the convolution into two terms acting on the corrected blocks and one term acting on the subtracted mean, we obtain
\begin{align}
U_h &= \sum_\gamma c_\gamma^h w_{h,\gamma_1} (H_j * F_{\gamma_2}) = G_h + E_h + R_h^{\text{err}}, \notag \\
G_h &:= \sum_\gamma c_\gamma^h w_{h,\gamma_1} (\Gamma_j^s * \tilde{F}_{\gamma_2}), \notag \\
E_h &:= \sum_\gamma c_\gamma^h w_{h,\gamma_1} ((H_j - \Gamma_j^s) * \tilde{F}_{\gamma_2}), \notag \\
R_h^{\text{err}} &:= \sum_\gamma c_\gamma^h w_{h,\gamma_1} (H_j * (F_{\gamma_2} - \tilde{F}_{\gamma_2})). \label{core:three-terms}
\end{align}
Therefore, by the localization identity \(\mathbf{1}_{I_h} T_{j,\Omega_s} B_{j-s} = \mathbf{1}_{I_h} U_h\),
\begin{align*}
\sum_{\mathfrak{M}_h \le 2^{\sigma_0 s}} \mathbf{1}_{I_h} T_{j,\Omega_s} B_{j-s} = \sum_{\mathfrak{M}_h \le 2^{\sigma_0 s}} \mathbf{1}_{I_h} (G_h + E_h + R_h^{\text{err}}).
\end{align*}

For \(I_h\) satisfying \(\mathfrak{M}_h \le 2^{\sigma_0 s}\), the corrected blocks \(\tilde{f}_{L,\gamma_2}\) are supported in \(L\), and \(\|\tilde{f}_{L,\gamma_2}\|_1 \le 2\|b_L\|_1 \le 2\alpha|L|\). By the single-scale estimate \eqref{core:seeger},
\begin{align}
\|\Gamma_j^s * \tilde{F}_{\gamma_2}\|_2^2 \lesssim \alpha\|\Omega_s\|_\infty^2 2^{-s(1-\kappa)} \sum_{L \in \mathcal{Q}_h} \|b_L\|_1.\label{core:small-box-energy} 
\end{align}

In the main term \(G_h\) of \eqref{core:three-terms}, using \(|w_{h,\gamma_1}| \le 1\), Minkowski's inequality, and the coefficient bound \eqref{core:coefficients}, we obtain
\begin{align*}
\|G_h\|_2^2 &\le \left( \sum_\gamma |c_\gamma^h| \|\Gamma_j^s * \tilde{F}_{\gamma_2}\|_2 \right)^2 \\
&\lesssim \alpha\|\Omega_s\|_\infty^2 2^{-s(1-\kappa)} \left( \sum_\gamma |c_\gamma^h| \right)^2 \sum_{L \in \mathcal{Q}_h} \|b_L\|_1 \\
&\lesssim \alpha\|\Omega_s\|_\infty^2 2^{-(1-\kappa-2N_0\sigma_0)s} \sum_{L \in \mathcal{Q}_h} \|b_L\|_1.
\end{align*}
Let \(G_j = \sum_{\mathfrak{M}_h \le 2^{\sigma_0 s}} \mathbf{1}_{I_h} G_h\). Since the \(I_h\) are pairwise disjoint, each \(L\) belongs to only boundedly many \(\mathcal{Q}_h\), and \(1 - \kappa - 2N_0\sigma_0 > 1/[4(n+1)]\),
\begin{align*}
\|G_j\|_2^2 &= \sum_{\mathfrak{M}_h \le 2^{\sigma_0 s}} \|\mathbf{1}_{I_h} G_h\|_2^2 \\
&\lesssim \alpha\|\Omega_s\|_\infty^2 2^{-s/[4(n+1)]} \sum_{\mathfrak{M}_h \le 2^{\sigma_0 s}} \sum_{L \in \mathcal{Q}_h} \|b_L\|_1 \\
&\lesssim \alpha\|\Omega_s\|_\infty^2 2^{-s/[4(n+1)]} \|B_{j-s}\|_1.
\end{align*}

For the error term \(E_h\) in \eqref{core:three-terms}, since \(\int_L \tilde{f}_{L,\gamma_2} = 0\), one can subtract the kernel value at \(x - c_L\). Combining \(|y - c_L| \lesssim R2^{-s}\), \(\|\tilde{f}_{L,\gamma_2}\|_1 \le 2\|b_L\|_1\), and the gradient bound in \eqref{core:near}, we obtain
\begin{align*}
|[(H_j - \Gamma_j^s) * \tilde{f}_{L,\gamma_2}](x)| &= \left| \int_L [(H_j - \Gamma_j^s)(x - y) - (H_j - \Gamma_j^s)(x - c_L)] \tilde{f}_{L,\gamma_2}(y) \, dy \right| \\
&\lesssim R2^{-s} \|\nabla(H_j - \Gamma_j^s)\|_\infty \|\tilde{f}_{L,\gamma_2}\|_1 \\
&\lesssim \|\Omega_s\|_1 R^{-n} 2^{-s/2} \|b_L\|_1.
\end{align*}
For $L \in \mathcal{Q}_h$ and $z \in \widehat{L}$, by the distance and side length conditions of $\mathcal{Q}_h$, we have $I_h \subseteq z + [-CR, CR]^n$, hence $\int_{I_h} |h_2| \, dx \lesssim R^n M_1 h_2(z)$. Using $|w_{h,\gamma_1}| \le 1$ in the expansion of $E_h$, and then taking the infimum over $z \in \widehat{L}$ and using the coefficient bound \eqref{core:coefficients}, we obtain
\begin{align}
\int_{I_h} |E_h| |h_2| \, dx &\le \sum_\gamma |c_\gamma^h| \sum_{L \in \mathcal{Q}_h} \int_{I_h} |(H_j - \Gamma_j^s) * \tilde{f}_{L,\gamma_2}| |h_2| \, dx \notag \\
&\lesssim \|\Omega_s\|_1 2^{-s/2} \left( \sum_\gamma |c_\gamma^h| \right) \sum_{L \in \mathcal{Q}_h} \|b_L\|_1 \inf_{z \in \widehat{L}} M_1 h_2(z)\label{core:small-box-complement}  \\
&\lesssim \|\Omega_s\|_1 2^{-(1/2 - N_0\sigma_0)s} \sum_{L \in \mathcal{Q}_h} \|b_L\|_1 \inf_{z \in \widehat{L}} M_1 h_2(z). \notag
\end{align}
Each $L$ appears only when $j = k_L + s$, and belongs to only boundedly many $\mathcal{Q}_h$. Therefore,
\begin{align}
&\sum_{j \in \mathcal{J}_s \cap [1, \varrho s]} \int_{\mathbb{R}^n} \left| \sum_{\mathfrak{M}_h \le 2^{\sigma_0 s}} \mathbf{1}_{I_h} E_h \right| |h_2| \, dx \notag \\
&\le \sum_{j \in \mathcal{J}_s \cap [1, \varrho s]} \sum_{\mathfrak{M}_h \le 2^{\sigma_0 s}} \int_{I_h} |E_h| |h_2| \, dx \notag  \\
&\lesssim \|\Omega_s\|_1 2^{-(1/2 - N_0\sigma_0)s} \sum_L \|b_L\|_1 \inf_{z \in \widehat{L}} M_1 h_2(z). \label{core:small-complement-error}
\end{align}

Estimate \(R_h^{\text{err}}\) in \eqref{core:three-terms}. By the phase cancellation condition \eqref{eqdf:adapted_moment} and the phase decomposition \eqref{core:phase},
\begin{align*}
\int_L e^{i[C_h(y)+\Pi_h(c_L,y)]}b_L(y)\,dy = e^{-i[P(x_h,x_h)+A_h(c_L)]} \int_L e^{iP(c_L,y)}b_L(y)\,dy = 0.
\end{align*}
Subtracting the corresponding phase term in \(m_{L,\gamma_2}\), we obtain
\begin{align*}
m_{L,\gamma_2} = e^{i\pi\gamma_2\cdot(c_L-x_h)/(L_0R)} \int_L e^{iC_h(y)} \left[ e^{i\pi\gamma_2\cdot(y-c_L)/(L_0R)} - e^{i[\Pi_h(c_L,y)-\Pi_h(c_L,c_L)]} \right] b_L(y)\,dy.
\end{align*}
Since \(L \subset x_h + RU_1\), the coefficient bound in normalized coordinates yields \(\|\nabla_y \Pi_h(c_L, \cdot)\|_{L^\infty(L)} \lesssim R^{-1}\mathfrak{M}_h\). Using \(|y - c_L| \lesssim R2^{-s}\), we obtain
\begin{align}
|m_{L,\gamma_2}| &\leq \int_L \left| \frac{\pi\gamma_2 \cdot (y - c_L)}{L_0R} - (\Pi_h(c_L, y) - \Pi_h(c_L, c_L)) \right| |b_L(y)| \, dy \notag \\
&\lesssim R^{-1}(|\gamma_2| + \mathfrak{M}_h) \int_L |y - c_L| |b_L(y)| \, dy \notag  \\
&\lesssim 2^{-s}(|\gamma_2| + \mathfrak{M}_h) \|b_L\|_1. \label{core:mean}
\end{align}
By the annular kernel estimate \eqref{joint:annular-size}, for \(y \in L\), \(z \in \widehat{L}\), and \(1 < q \leq \infty\),
\begin{align*}
\int_{\mathbb{R}^n} |H_j(x - y)| |h_2(x)| \, dx \lesssim \|\Omega_s\|_q M_{q'} h_2(z).
\end{align*}
Substituting the mean correction from \eqref{core:mean-correction} into \(R_h^{\text{err}}\), by Tonelli's theorem, \eqref{core:mean}, and the coefficient bound \eqref{core:coefficients},
\begin{align*}
\int_{I_h} |R_h^{\text{err}}| |h_2| \, dx &\leq \sum_\gamma |c_\gamma^h| \sum_{L \in \mathcal{Q}_h} \frac{|m_{L,\gamma_2}|}{|L|} \int_L \int_{I_h} |H_j(x - y)| |h_2(x)| \, dx \, dy \\
&\lesssim \|\Omega_s\|_q \sum_\gamma |c_\gamma^h| \sum_{L \in \mathcal{Q}_h} |m_{L,\gamma_2}| \inf_{z \in \widehat{L}} M_{q'} h_2(z) \\
&\lesssim \|\Omega_s\|_q 2^{-(1-N_0\sigma_0)s} \sum_{L \in \mathcal{Q}_h} \|b_L\|_1 \inf_{z \in \widehat{L}} M_{q'} h_2(z).
\end{align*}
Each \(L\) appears only when \(j = k_L + s\), and belongs to only boundedly many \(\mathcal{Q}_h\). Therefore,
\begin{align}
\sum_{j \in \mathcal{J}_s \cap [1, \varrho s]} \int_{\mathbb{R}^n} \left| \sum_{\mathfrak{M}_h \leq 2^{\sigma_0 s}} \mathbf{1}_{I_h} R_h^{\text{err}} \right| |h_2| \, dx \lesssim \|\Omega_s\|_q 2^{-(1-N_0\sigma_0)s} \sum_L \|b_L\|_1 \inf_{z \in \widehat{L}} M_{q'} h_2(z). \label{core:mean-error}
\end{align}

\textbf{The case $\mathfrak{M}_h > 2^{\sigma_0 s}$. }

We directly estimate the \(L^2\) norm of the localized term \(U_h\), taking $\delta_0 = c_0\sigma_0/[4D(N + c_0)]$.

\begin{lemma}[{\cite[Lemma~5.2]{ChenJi}}]\label{core:large-lemma}
Let \(s \ge s_*\), \(1 \le j \le \varrho s\), and \(\mathfrak{M}_h > 2^{\sigma_0 s}\). For any bounded kernel \(\Omega_s\) and blocks supported in their respective cubes \(L\) satisfying \(\|b_L\|_1 \le \alpha|L|\), we have
\begin{align*}
\|U_h\|_2^2 \lesssim \alpha\|\Omega_s\|_\infty^2 2^{-\delta_0 s} \sum_{L \in \mathcal{Q}_h} \|b_L\|_1.
\end{align*}
\end{lemma}
\begin{proof}
Denote \(Q_{y,z}(x) = \Pi_h(x,y) - \Pi_h(x,z)\). By the phase decomposition in \eqref{core:phase}, expanding the square of the \(L^2\) norm, the pure \(x\)-phases cancel out, yielding
\begin{align*}
\|U_h\|_2^2 &= \iint_{\mathbb{R}^n \times \mathbb{R}^n} e^{i[C_h(y) - C_h(z)]} \mathcal{K}_h(y,z) b_h(y) \overline{b_h(z)} \, dy \, dz, \\
\mathcal{K}_h(y,z) &= \chi_h^y(y)\overline{\chi_h^y(z)} \int_{\mathbb{R}^n} e^{iQ_{y,z}(x)} |\chi_h^x(x)|^2 H_j(x-y) \overline{H_j(x-z)} \, dx.
\end{align*}
Let \(a(x) = R^{2n}|\chi_h^x(x)|^2 k_j(x-y)k_j(x-z)\). By the annular support of \(k_j\) and the derivative bounds for \(\chi_h^x\),
\begin{align*}
\operatorname{supp} a \subseteq \{x : R/2 \le |x-y| \le 2R, \ R/2 \le |x-z| \le 2R\}, \qquad \max_{|\mu| \le 2} R^{|\mu|} \|\partial^\mu a\|_\infty \lesssim 1.
\end{align*}
This yields the equal-scale amplitude condition required in \eqref{core:two-center-amplitude}. Meanwhile, the volume of the integration region is at most \(CR^n\), hence
\begin{align*}
|\mathcal{K}_h(y,z)| \lesssim \|\Omega_s\|_\infty^2 R^{-n} \mathbf{1}_{\{|y-z| \le 4R\}}.
\end{align*}
Take \(|\alpha_*| \ge 1\) such that \(q(u) = \sum_{|\beta| \ge 1} a_{\alpha_*, \beta}^h u^\beta\) satisfies \(\|q\|_{\text{nc}} \approx_{n,D} \mathfrak{M}_h\). For \(z \in \operatorname{supp} b_h\), denote \(q_z(u) = q(u + (z-x_h)/R) - q((z-x_h)/R)\). Since \(|z-x_h| \lesssim R\), \eqref{core:translation} gives \(\|q_z\|_{\text{nc}} \approx \mathfrak{M}_h\). Take \(\beta_L = c_0\sigma_0/[4(N+c_0)]\), then \(\delta_0 = \beta_L/D\). Let
\begin{align*}
\mathcal{N}_z &= \{y : |y-z| \le R2^{-\beta_L s}\}, \\
\mathcal{Z}_z &= \{y \in B(z,4R) : |q_z((y-z)/R)| \le \mathfrak{M}_h 2^{-\beta_L s}\}, \\
\mathcal{G}_z &= B(z,4R) \setminus (\mathcal{N}_z \cup \mathcal{Z}_z).
\end{align*}
The cubes intersecting \(\mathcal{N}_z\) are all contained in a ball whose radius is increased by \(C_n R2^{-s}\). For \(\mathcal{Z}_z\), we use the whole-cube estimate \eqref{core:enlarged-sublevel} in the coordinates \(u = (y-z)/R\), taking \(B_0 = \mathfrak{M}_h\), \(h_0 = 2^{-s}\), and \(\eta = 2^{-\beta_L s}\). By the mass bounds of the blocks and the pairwise disjointness of the interiors of the cubes,
\begin{align*}
\int_{\mathcal{N}_z} |b_h(y)| \, dy &\lesssim \alpha \sum_{\substack{L \in \mathcal{Q}_h \\ L \cap \mathcal{N}_z \ne \varnothing}} |L| \lesssim \alpha R^n (2^{-\beta_L s} + 2^{-s})^n, \\
\int_{\mathcal{Z}_z} |b_h(y)| \, dy &\lesssim \alpha \sum_{\substack{L \in \mathcal{Q}_h \\ L \cap \mathcal{Z}_z \ne \varnothing}} |L| \lesssim \alpha R^n (2^{-\beta_L s} + 2^{-s})^{1/D}.
\end{align*}
For \(y \in \mathcal{G}_z\), we have \(d = |y-z| > R2^{-\beta_L s}\), and \(q_z((y-z)/R)\) is precisely the coefficient of the \(\alpha_*\)-term of \(Q_{y,z}(x_h + R\cdot)\). By the translation estimate \eqref{core:translation},
\begin{align*}
\|Q_{y,z}(z+R\cdot)\|_{\text{nc}} &\simeq \|Q_{y,z}(x_h + R\cdot)\|_{\text{nc}} \\
&\ge |q_z((y-z)/R)| > \mathfrak{M}_h 2^{-\beta_L s}.
\end{align*}
Thus, \eqref{core:two-center-equal} is applicable. Combining \(\mathfrak{M}_h > 2^{\sigma_0 s}\) and \((N+c_0)\beta_L = c_0\sigma_0/4\),
\begin{align*}
|\mathcal{K}_h(y,z)| &\lesssim \|\Omega_s\|_\infty^2 R^{-n} \left(1 + \frac{R}{d}\right)^N \|Q_{y,z}(z+R\cdot)\|_{\text{nc}}^{-c_0} \\
&\lesssim \|\Omega_s\|_\infty^2 R^{-n} 2^{N\beta_L s} (\mathfrak{M}_h 2^{-\beta_L s})^{-c_0} \\
&\lesssim \|\Omega_s\|_\infty^2 R^{-n} 2^{-3c_0\sigma_0 s/4}.
\end{align*}
Using the size bounds on \(\mathcal{N}_z \cup \mathcal{Z}_z\) and the decay bound on \(\mathcal{G}_z\). By \(\|b_h\|_1 \le \alpha \sum_{L \in \mathcal{Q}_h} |L| \lesssim \alpha R^n\),
\begin{align*}
\int_{\mathbb{R}^n} |\mathcal{K}_h(y,z)| |b_h(y)| \, dy &\lesssim \alpha\|\Omega_s\|_\infty^2 \left[ (2^{-\beta_L s} + 2^{-s})^n + (2^{-\beta_L s} + 2^{-s})^{1/D} + 2^{-3c_0\sigma_0 s/4} \right] \\
&\lesssim \alpha\|\Omega_s\|_\infty^2 2^{-\delta_0 s}.
\end{align*}
Substituting this bound into the integral expression for the squared norm, we obtain
\begin{align*}
\|U_h\|_2^2 \lesssim \alpha\|\Omega_s\|_\infty^2 2^{-\delta_0 s} \|b_h\|_1 = \alpha\|\Omega_s\|_\infty^2 2^{-\delta_0 s} \sum_{L \in \mathcal{Q}_h} \|b_L\|_1.
\end{align*}
\end{proof}

\textbf{Summation of error terms.}

Assume that the phase cancellation condition \eqref{eqdf:adapted_moment} holds, take \(1 < q \le \infty\), and adopt the convention that \(q' = 1\) when \(q = \infty\). 
In the corresponding scale range, let
\begin{align*}
\mathcal{E}_{j,s} := \begin{cases} E_{j,s}, & P(x,y) = P_x(x) + P_y(y), \quad j \in \mathcal{J}_s, \\ \sum_{\mathfrak{M}_h \le 2^{\sigma_0 s}} \mathbf{1}_{I_h}(E_h + R_h^{\text{err}}), & P \text{ contains mixed terms}, \quad j \in \mathcal{J}_s \cap [1, \varrho s]. \end{cases}
\end{align*}
By the choice of \(\sigma_0\),
\begin{align*}
\min \left\{ \frac{n}{2(n+1)}, \frac{1}{2} - N_0\sigma_0, 1 - N_0\sigma_0 \right\} \geq \frac{1}{4}.
\end{align*}
Therefore, the decay factors in \eqref{core:pure-error}, \eqref{core:small-complement-error}, and \eqref{core:mean-error} can all be controlled by \(2^{-s/4}\). Furthermore, by Hölder's inequality, \(\|\Omega_s\|_1 \lesssim_n \|\Omega_s\|_q\) and \(M_1 h_2 \leq M_{q'}h_2\). Summing over their respective scale ranges yields
\begin{align}
\sum_{s \geq s_*} \sum_j \int_{\mathbb{R}^n} |\mathcal{E}_{j,s}| |h_2| \, dx &\lesssim \left( \sum_{s \geq s_*} 2^{-s/4} \|\Omega_s\|_q \right) \sum_L \|b_L\|_1 \inf_{z \in \widehat{L}} M_{q'} h_2(z) \notag \\
&\lesssim \left( \sup_{s \geq s_*} \|\Omega_s\|_q \right) \sum_L \|b_L\|_1 \inf_{z \in \widehat{L}} M_{q'} h_2(z). \label{core:errors}
\end{align}
The implicit constant is independent of \(q\) and the finite set of scales \(\mathcal{J}_s\). The contributions of zero blocks and zero kernels are taken to be zero, while the remaining terms are allowed to be \(+\infty\).

\subsubsection{Scales \texorpdfstring{$j\le0$}{at most zero} and dyadic normalization}~~

Assume \(P\) satisfies \eqref{joint:normalization}, and each block satisfies the phase cancellation condition \eqref{eqdf:adapted_moment}. Fix \(s \geq s_*\) and \(j \leq \min(0, k_Q + C_0)\), and take \(r = 2^{\min(0, k_Q + C_0)}\). Enumerate the lattice points \(r(4\sqrt{n})^{-1}\mathbb{Z}^n\) as \(\{h_\nu\}_\nu\), and let
\begin{align}
I_\nu = B(h_\nu, r/4) \setminus \bigcup_{\mu < \nu} B(h_\mu, r/4). \label{joint:pieces}
\end{align}
By the lattice spacing, the balls \(B(h_\nu, r/4)\) cover \(\mathbb{R}^n\), so the \(I_\nu\) form a pairwise disjoint partition.

For \(h = h_\nu\), define the local family of blocks
\begin{align}
\mathcal{Q}_h = \{L \in \mathcal{Q} : \ell(L) \leq r2^{-s_*}, L \cap B(h, 9r/4) \neq \varnothing\}.\label{joint:nonpositive-block-family} 
\end{align}
If \(x \in I_\nu\), \(y \in L\), \(k_L = j - s\), and \(k_j(x - y) \neq 0\), then by the annular support,
\begin{align*}
|y - h| \leq |y - x| + |x - h| < 2^{j+1} + r/4 \leq 9r/4, \qquad \ell(L) = 2^{j-s} \leq r2^{-s_*}.
\end{align*}
Therefore, on \(I_\nu\), only the blocks in \(\mathcal{Q}_h\) contribute.

On the other hand, if \(L \in \mathcal{Q}_h\), then \(\ell(L) \leq r\) and \(L\) intersects \(B(h, 9r/4)\), hence \(L \subset B(h, (3 + \sqrt{n})r)\). Once \(L\) is fixed, these \(h_\nu\) all lie in a ball centered at \(c_L\) with radius \((3 + \sqrt{n})r\). By lattice point counting, \(\#\{\nu : L \in \mathcal{Q}_{h_\nu}\} \lesssim_n 1\), and thus
\begin{align}
\sum_\nu \sum_{L \in \mathcal{Q}_{h_\nu}} \|b_L\|_1 = \sum_{L \in \mathcal{Q}} \#\{\nu : L \in \mathcal{Q}_{h_\nu}\}\|b_L\|_1 \lesssim_n \sum_{L \in \mathcal{Q}} \|b_L\|_1. \label{joint:multiplicity}
\end{align}

Define
\begin{align}
P_{m,l}(u,v) := \sum_{\substack{|\alpha|=m \\ |\beta|=l}} a_{\alpha,\beta}u^\alpha v^\beta, \qquad R_h(x,y) := P(x,y) - P_{m,l}(x-h, y-h).\label{joint:phase-reduction} 
\end{align}
By the binomial expansion, the part of \(P_{m,l}(x-h, y-h)\) with bidegree \((m,l)\) is exactly \(P_{m,l}(x,y)\), while the remaining mixed terms have lower bidegrees. Therefore, \(\deg R_h \le D\), and for each mixed term of \(R_h\), its bidegree is lower than \((m,l)\) in the order of first comparing the \(x\)-degree, and then the \(y\)-degree.

Denote \(\Psi_h(y) = P_{m,l}(y-h, y-h)\) and \(\Delta_h(x,y) = P_{m,l}(x-h, y-h) - \Psi_h(y)\). Then
\begin{align*}
P(x,y) = R_h(x,y) + \Psi_h(y) + \Delta_h(x,y).
\end{align*}
For \(x,y \in B(h, (3+\sqrt{n})r)\), apply the mean value theorem to the first variable along the line segment from \(y\) to \(x\). By the upper bound for the coefficients of the highest mixed terms and \(r \le 1\),
\begin{align*}
|\Delta_h(x,y)| 
\le |x-y| \sup_{0 \le \theta \le 1} \left| \nabla_u P_{m,l}(y+\theta(x-y)-h, y-h) \right| 
\lesssim_{n,D} 
r^{m+l-1} |x-y| \le |x-y|.
\end{align*}

For \(L \in \mathcal{Q}_h\), modify the block on the original cube \(L\) so that it satisfies the phase cancellation with respect to \(R_h\). Let
\begin{align}
m_{h,L} &:= \int_L e^{i[R_h(c_L, z) + \Psi_h(z)]} b_L(z) \, dz, \notag \\
g_{h,L}(y) &:= \frac{m_{h,L}}{|L|} e^{-iR_h(c_L, y)} \mathbf{1}_L(y),\label{joint:corrected-blocks}  \\
\tilde{b}_{h,L} &:= e^{i\Psi_h} b_L - g_{h,L}. \notag
\end{align}
By \(R_h(c_L, z) + \Psi_h(z) = P(c_L, z) - \Delta_h(c_L, z)\) and the phase cancellation condition \eqref{eqdf:adapted_moment},
\begin{align*}
m_{h,L} = \int_L e^{iP(c_L, z)} (e^{-i\Delta_h(c_L, z)} - 1) b_L(z) \, dz.
\end{align*}
Combining \(|\Delta_h(c_L, z)| \lesssim |z - c_L| \lesssim \ell(L)\) with the definition of \(m_{h,L}\), we obtain
\begin{align*}
|m_{h,L}| \lesssim \ell(L)\|b_L\|_1, \qquad |m_{h,L}| \le \|b_L\|_1.
\end{align*}
By construction, the moment of \(g_{h,L}\) against \(e^{iR_h(c_L, \cdot)}\) is exactly \(m_{h,L}\), hence
\begin{align}
\int_L e^{iR_h(c_L, y)} \tilde{b}_{h,L}(y) \, dy &= 0, \notag \\
\|g_{h,L}\|_1 = |m_{h,L}| \lesssim \ell(L)\|b_L\|_1, \qquad \|\tilde{b}_{h,L}\|_1 &\le 2\|b_L\|_1 \le 2\alpha|L|. \label{joint:corrected-mass}
\end{align}
Once \(h\) is fixed, \(R_h\) and the modified blocks are shared for all \(j, s\). For \(L \in \mathcal{Q}_h\) with \(k_L = j - s\), first separate the phase error using \(P = R_h + \Psi_h + \Delta_h\), and then substitute \(e^{i\Psi_h}b_L = \tilde{b}_{h,L} + g_{h,L}\) to obtain
\begin{align}
T_{j,\Omega_s}^P b_L(x) &= \int_L e^{iR_h(x, y)} H_j(x - y) \tilde{b}_{h,L}(y) \, dy + E_{j,s,h,L}^{(1)}(x) + E_{j,s,h,L}^{(2)}(x), \label{joint:reduction-identity} \\
E_{j,s,h,L}^{(1)}(x) &:= \int_L e^{iP(x, y)} (1 - e^{-i\Delta_h(x, y)}) H_j(x - y) b_L(y) \, dy, \notag  \\
E_{j,s,h,L}^{(2)}(x) &:= \int_L e^{iR_h(x, y)} H_j(x - y) g_{h,L}(y) \, dy. \notag
\end{align}
For \(x \in I_\nu\), \(h = h_\nu\), by the annular support of \(H_j\), the phase difference factor in the first error term is controlled by \(C 2^j\). The second term yields a factor \(\ell(L) = 2^{j-s}\) from \eqref{joint:corrected-mass}. Applying the annular kernel estimate \eqref{joint:annular-size}, for \(1 < q \le \infty\) we have
\begin{align*}
\int_{I_\nu} |E_{j,s,h,L}^{(1)}| |h_2| \, dx &\lesssim 2^j \|\Omega_s\|_q \|b_L\|_1 \inf_{z \in \widehat{L}} M_{q'} h_2(z), \\
\int_{I_\nu} |E_{j,s,h,L}^{(2)}| |h_2| \, dx &\lesssim 2^{j-s} \|\Omega_s\|_q \|b_L\|_1 \inf_{z \in \widehat{L}} M_{q'} h_2(z).
\end{align*}
Denote \(A_q = \sup_{s \ge s_*} \|\Omega_s\|_q\). Fixing \(L\), from \(j = k_L + s \le 0\),
\begin{align}
\sum_{\substack{s \ge s_* \\ k_L+s \le 0}} 2^{k_L+s} \|\Omega_s\|_q \le A_q \sum_{j=k_L+s_*}^0 2^j \le 2A_q. \label{joint:first-error-sum}
\end{align}
For the second error term, using \(2^{k_L} = 2^{j-s} \le 2^{-s}\), we obtain
\begin{align}
\sum_{\substack{s \ge s_* \\ k_L+s \le 0}} 2^{k_L} \|\Omega_s\|_q \le A_q \sum_{s \ge s_*} 2^{-s} \lesssim A_q. \label{joint:second-error-sum}
\end{align}
Empty sums are taken to be zero. First, for each fixed \(h_\nu\), sum over \(s\) for \(L\), and then use the bounded multiplicity of the blocks \eqref{joint:multiplicity} to obtain
\begin{align*}
\sum_\nu \sum_{L \in \mathcal{Q}_{h_\nu}} \sum_{\substack{s \ge s_* \\ j=k_L+s \le 0}} \int_{I_\nu} (|E_{j,s,h_\nu,L}^{(1)}| + |E_{j,s,h_\nu,L}^{(2)}|) |h_2| \, dx \lesssim A_q \sum_{L \in \mathcal{Q}} \|b_L\|_1 \inf_{z \in \widehat{L}} M_{q'} h_2(z).
\end{align*}
The contributions of zero blocks and zero kernels are taken to be zero. The same estimate also applies to any finite subset of scales.

\textbf{Dyadic normalization of the coefficients.} 

Let \((m, l)\) be the maximum mixed bidegree of \(P\), and take
\begin{align*}
a = \sum_{\substack{|\alpha|=m \\ |\beta|=l}} |a_{\alpha,\beta}| > 0, \qquad k_* = \left\lfloor \frac{\log_2 a}{m+l} \right\rfloor, \qquad B = 2^{k_*}.
\end{align*}
Define
\begin{align}
P_B(X,Y) := P(X/B, Y/B). \label{joint:dilation}
\end{align}
The coefficients of the maximum mixed bidegree are all multiplied by \(B^{-(m+l)}\) after dilation, hence
\begin{align*}
1 \le B^{-(m+l)}a < 2^{m+l} \le 2^D.
\end{align*}
Therefore, \(P_B\) satisfies \eqref{joint:normalization}.

Denote \(b_L^B(Y) = b_L(Y/B)\), which is supported on \(BL\). The dilation scales both \(\|b_L\|_1\) and \(|L|\) by \(B^n\), so the mass bounds of the blocks are preserved. By the change of variables \(Y = By\), the phase cancellation condition transfers accordingly:
\begin{align}
\int_{BL} e^{iP_B(Bc_L,Y)} b_L^B(Y) \, dY = B^n \int_L e^{iP(c_L,y)} b_L(y) \, dy = 0. \label{joint:dilated-mass}
\end{align}
From \(k_{j+k_*}(Bu) = B^{-n}k_j(u)\) and \(\Omega_s(Bu) = \Omega_s(u)\),
\begin{align}
T_{j+k_*, \Omega_s}^{P_B} b_L^B(Bx)
=
\int_L e^{iP(x,y)} \Omega_s(x-y) B^n k_{j+k_*}(B(x-y)) b_L(y) \, dy
=
T_{j, \Omega_s}^P b_L(x). \label{joint:operator-dilation}
\end{align}
Since \(k_{BL} = k_L + k_*\) and \(k_{BQ} = k_Q + k_*\),
\begin{align*}
(j+k_*) - k_{BL} = s, \qquad (j+k_*) - k_{BQ} = j - k_Q.
\end{align*}
Therefore, the scale gap \(s\) and the top-scale truncation condition are preserved under the corresponding indices, and \eqref{joint:operator-dilation} also applies to sums of blocks.

Denote \(h_2^B = h_2(\cdot/B)\). For \(1 \le r < \infty\), the averages over cubes under the change of variables give \(M_r h_2^B(Bx) = M_r h_2(x)\). Furthermore, from \(\widehat{BL} = B\widehat{L}\),
\begin{align}
\inf_{Z \in \widehat{BL}} M_r h_2^B(Z) = \inf_{z \in \widehat{L}} M_r h_2(z). \label{joint:maximal-dilation}
\end{align}
If \(G_{j,s}^B\) and \(E_{j,s}^B\) are the main terms and error terms of the normalized problem, then take
\begin{align*}
G_{j,s}(x) = G_{j+k_*,s}^B(Bx), \qquad E_{j,s}(x) = E_{j+k_*,s}^B(Bx).
\end{align*}
By the change of variables and \eqref{joint:dilated-mass}, \eqref{joint:maximal-dilation}, both sides of the squared norm estimate and the error integral estimate are multiplied by \(B^n\).

For the interval maximal estimate, the index shift \(j \mapsto j + k_*\) establishes a one-to-one correspondence between finite integer intervals, and the dilation multiplies both the \(L^2\) norm on the left-hand side and \(|Q|^{1/2}\) on the right-hand side by \(B^{n/2}\). So far, all three estimates can be pulled back to the original scale. Since \(\mathcal{J}_s + k_*\) may cross \(0\), the inductive hypothesis must hold for arbitrary finite index sets.

\subsubsection{From \texorpdfstring{$L^2$}{L2} bounds for sums to maximal estimates}\label{core:window-energy}~~

For separable phases, as well as for the part of the mixed phases with $j > \varrho s$, the maximal estimate over finite integer intervals is obtained below from the $L^2$ sum estimates with block coefficients.

The following interval maximal estimate employs the ordering method of Chen-Ji for covering cubes, as well as Wu's generational construction and the Rademacher-Menshov inequality. See~\cite[proof of Lemma~7.3]{ChenJi} and~\cite[Section~3.3 and Lemma~2.9]{Wu2026}.
\begin{lemma}\label{core:compactmax}
Let $\mathcal{Q}$ be a family of pairwise disjoint dyadic cubes contained in $3Q$. 
Take a integer $s\ge 0$, denote $j(L) = k_L + s$, and assume $j(L) \leq k_Q + C_0$. 
For each $L \in \mathcal{Q}$, assume $0 \leq m_L \leq \alpha|L|$ and $\operatorname{supp} h_L \subseteq B(c_L, C_R 2^{j(L)})$. 
If for any finite subfamily $\mathcal{F} \subseteq \mathcal{Q}$ and any complex coefficients satisfying $|\epsilon_L| \leq 1$, we have
\begin{align}
\left\| \sum_{L \in \mathcal{F}} \epsilon_L h_L \right\|_2^2 \leq C_E \alpha W^2 2^{-\gamma s} \sum_{L \in \mathcal{F}} m_L, \label{core:compactmax-energy}
\end{align}
then
\begin{align}
\left\| \sup_J \left| \sum_{\substack{L \in \mathcal{Q} \\ j(L) \in J}} h_L \right| \right\|_2 \lesssim \alpha W (1+s) 2^{-\gamma s/2} |Q|^{1/2}, \label{core:compactmax-bound}
\end{align}
where \(J\) ranges over finite intervals of integers, and the implicit constants depend only on $n, C_0, C_R, C_E$.
\end{lemma}
\begin{proof}
First assume that $\mathcal{Q}$ is finite. Since $s \ge 0$, we have $\operatorname{diam}(L \cup B(c_L, C_R 2^{j(L)})) \lesssim_{n, C_R} 2^{j(L)}$. Choose a sufficiently large fixed integer $c_1 = c_1(n, C_R)$. By the covering property of adjacent grids, one can choose $I(L)$ such that
\begin{align*}
L \cup \operatorname{supp} h_L \subseteq I(L), \qquad \ell(I(L)) = 2^{j(L)+c_1}.
\end{align*}

Since $L \subseteq 3Q$ and $j(L) \le k_Q + C_0$, all $I(L)$ are contained in a fixed constant multiple of $Q$. Fix a grid, and denote by $\mathcal{I}$ the family of distinct $I(L)$ in this grid. For each $I \in \mathcal{I}$, choose a block $L_I$ satisfying $I(L_I) = I$. Let $K_s = 2^{n(s+c_1)}$. Since $|I| = K_s |L_I|$ and the interiors of the $L_I$ are pairwise disjoint, for any dyadic cube $R$ in this grid,
\begin{align*}
\sum_{\substack{I \in \mathcal{I} \\ I \subseteq R}} |I| = K_s \sum_{\substack{I \in \mathcal{I} \\ I \subseteq R}} |L_I| \le K_s |R|.
\end{align*}

Let $u_0 = [4K_s]$, $F_0 = \bigcup_{I \in \mathcal{I}} I$, and define
\begin{align*}
F_{t+1} = \left\{ x : \sum_{\substack{I \in \mathcal{I} \\ I \subseteq F_t}} \mathbf{1}_I(x) > u_0 \right\}, \qquad \mathcal{I}_t = \{I \in \mathcal{I} : I \subseteq F_t, I \nsubseteq F_{t+1}\}.
\end{align*}

Denote by $\mathcal{R}_t$ the family of maximal dyadic cubes contained in $F_t$. By the integral estimate of the counting function and the volume bound above,
\begin{align*}
|F_{t+1}| \le u_0^{-1} \sum_{\substack{I \in \mathcal{I} \\ I \subseteq F_t}} |I| 
= 
u_0^{-1} \sum_{R \in \mathcal{R}_t} \sum_{\substack{I \in \mathcal{I} \\ I \subseteq R}} |I| \le \frac{K_s}{u_0} \sum_{R \in \mathcal{R}_t} |R| 
\le 
\frac{1}{4} |F_t|.
\end{align*}
Therefore, each $I \in \mathcal{I}$ belongs to some generation. Since $L \subseteq I(L) \subseteq F_t$ and the interiors of the blocks are pairwise disjoint,
\begin{align*}
\sum_{I(L) \in \mathcal{I}_t} m_L \le \alpha \sum_{I(L) \in \mathcal{I}_t} |L| \le \alpha |F_t| \le \alpha 4^{-t} |F_0| \lesssim \alpha 4^{-t} |Q|.
\end{align*}

For $I \in \mathcal{I}_t$, take $x_I \in I \setminus F_{t+1}$. Define the rank $r_t(I)$, then
\begin{align*}
1 \le r_t(I) := \#\{I' \in \mathcal{I}_t : I \subseteq I'\} \le \sum_{\substack{I' \in \mathcal{I} \\ I' \subseteq F_t}} \mathbf{1}_{I'}(x_I) \le u_0.
\end{align*}
For a fixed $x$, the cubes in the same generation containing $x$ form a nested sequence ordered by decreasing side length, with ranks $1, 2, \dots$. Let
\begin{align*}
v_{t,u} = \sum_{\substack{I \in \mathcal{I}_t \\ r_t(I)=u}} \sum_{I(L)=I} h_L, \qquad 1 \le u \le u_0.
\end{align*}
By $\ell(I(L)) = 2^{j(L)+c_1}$, the condition $j(L) \ge a$ selects the first several terms on the chain, hence
\begin{align*}
\sum_{\substack{I(L) \in \mathcal{I}_t \\ j(L) \ge a}} h_L(x) = \sum_{u=1}^{M(a,x)} v_{t,u}(x), \qquad 0 \le M(a,x) \le u_0.
\end{align*}
Assign the same sign $\epsilon_u \in \{-1, 1\}$ to blocks with the same rank. By \eqref{core:compactmax-energy} and the mass bound of this generation,
\begin{align*}
\left\| \sum_{u=1}^{u_0} \epsilon_u v_{t,u} \right\|_2^2 \le C_E \alpha W^2 2^{-\gamma s} \sum_{I(L) \in \mathcal{I}_t} m_L \lesssim \alpha^2 W^2 2^{-\gamma s} 4^{-t} |Q|.
\end{align*}
For a fixed generation $\mathcal{I}_t$, from the signed $L^2$ bound and the Rademacher-Menshov inequality~\cite[Lemma~2.9]{Wu2026}, we have
\begin{align*}
\left\| \sup_a \left| \sum_{\substack{I(L) \in \mathcal{I}_t \\ j(L) \ge a}} h_L \right| \right\|_2 &\le \left\| \max_{0 \le M \le u_0} \left| \sum_{u=1}^M v_{t,u} \right| \right\|_2 \\
&\lesssim \log(2+u_0) \alpha W 2^{-\gamma s/2} 2^{-t} |Q|^{1/2} \\
&\lesssim (1+s) \alpha W 2^{-\gamma s/2} 2^{-t} |Q|^{1/2},
\end{align*}
where $u_0 = [4 \cdot 2^{n(s+c_1)}]$, hence $\log(2+u_0) \lesssim_{n,C_R} 1+s$.

For $J = [a,b] \cap \mathbb{Z}$, since $\mathbf{1}_J(j) = \mathbf{1}_{\{j \ge a\}} - \mathbf{1}_{\{j \ge b+1\}}$, the interval sum can be written as the difference of two tail sums. Summing the above tail sum estimate over all generations and finitely many adjacent grids yields
\begin{align*}
\left\| \sup_J \left| \sum_{j(L) \in J} h_L \right| \right\|_2 &\le 2 \left\| \sup_a \left| \sum_{j(L) \ge a} h_L \right| \right\|_2 \\
&\lesssim \alpha W (1+s) 2^{-\gamma s/2} |Q|^{1/2} \sum_{t \ge 0} 2^{-t} \\
&\lesssim \alpha W (1+s) 2^{-\gamma s/2} |Q|^{1/2}.
\end{align*}
For countable block families, take an increasing sequence of finite subfamilies $\mathcal{Q}_\nu$ exhausting $\mathcal{Q}$. For a fixed $J = [a, b) \cap \mathbb{Z}$, since $|L| \ge 2^{n(a-s)}$ when $j(L) \in J$, we have
\begin{align*}
\#\{L \in \mathcal{Q} : j(L) \in J\} \le |3Q| 2^{n(s-a)} < \infty.
\end{align*}
Therefore, the sum on each fixed interval eventually stabilizes. By Fatou's lemma,
\begin{align*}
\left\| \sup_J \left| \sum_{\substack{L \in \mathcal{Q} \\ j(L) \in J}} h_L \right| \right\|_2^2 &\le \liminf_{\nu \to \infty} \left\| \sup_J \left| \sum_{\substack{L \in \mathcal{Q}_\nu \\ j(L) \in J}} h_L \right| \right\|_2^2 \\
&\lesssim \alpha^2 W^2 (1+s)^2 2^{-\gamma s} |Q|.
\end{align*}
This yields \eqref{core:compactmax-bound}.
\end{proof}

\subsubsection{Proof of \Lemref{joint:decomposition-lemma}}
\label{joint:decomposition-proof}~~
Fix the family of cubes$\mathcal{Q}$. 
First assume that only finitely many \(b_L\) are nonzero. 
For each \(s \ge s_*\), take the blocks in \(\mathcal{Q}_s\), and denote \(m_L = \|b_L\|_1\) and \(W_s = \|\Omega_s\|_\infty\).

\textbf{Separable phase \(P(x,y) = P_x(x) + P_y(y)\)}

By \eqref{eqdf:adapted_moment}, after factoring out the constant term \(e^{iP_x(c_L)}\), we obtain \(\int_L e^{iP_y(y)}b_L(y)dy = 0\). 
Thus, \Lemref{core:pure-lemma} can be applied to the blocks in \(\mathcal{Q}_s\).
Substituting \(B_{j-s}^s\) for \(B_{j-s}\) in \eqref{core:pure-decomposition} yields \(G_{j,s}\) and \(E_{j,s}\). Applying \eqref{core:errors} to the error term yields \eqref{joint:error}.
Write the main term block by block as
\begin{align*}
u_L := e^{iP_x}[\Gamma_{k_L+s}^s * (e^{iP_y}b_L)], \qquad G_{j,s} = \sum_{\substack{L \in \mathcal{Q}_s \\ k_L+s=j}} u_L.
\end{align*}
Let \(R_L = 2^{k_L+s}\), take a sufficiently large fixed constant \(C_R\), and let \(h_L = \mathbf{1}_{B(c_L, C_R R_L)} u_L\). 
Since \(b_L\) is supported in \(L\) and \(H_{k_L+s}\) has annular support, outside \(B(c_L, C_R R_L)\) we have
\begin{align*}
H_{k_L+s} * (e^{iP_y}b_L)(x) = 0, \qquad u_L(x) = -e^{iP_x(x)}[(H_{k_L+s} - \Gamma_{k_L+s}^s) * (e^{iP_y}b_L)](x).
\end{align*}
Applying the pointwise estimate \eqref{core:complement-pointwise} to the zero-mean block \(e^{iP_y}b_L\), and using \(\|\Omega_s\|_1 \lesssim_n W_s\), we obtain
\begin{align*}
|u_L(x) - h_L(x)| \lesssim W_s 2^{-ns/[2(n+1)]} \frac{m_L}{R_L^n} \left( 1 + \frac{|x - c_L|}{R_L} \right)^{-n-1}.
\end{align*}
Fix a finite subfamily $\mathcal{F} \subseteq \mathcal{Q}_s$ and $v \in L^2(\mathbb{R}^n)$. For $L \in \mathcal{F}$ and $z \in L$, since $R_L \ge \ell(L)$, we have $|z - c_L| \lesssim_n R_L$. Decomposing into dyadic annuli centered at \(c_L\), and then covering each annulus by balls of the same scale centered at $z$, we obtain
\begin{align*}
\frac{1}{R_L^n} \int_{\mathbb{R}^n} \left( 1 + \frac{|x - c_L|}{R_L} \right)^{-n-1} |v(x)| \, dx &\lesssim \sum_{k \ge 0} \frac{2^{-k}}{|B(c_L, 2^{k+1}R_L)|} \int_{B(c_L, 2^{k+1}R_L)} |v(x)| \, dx \\
&\lesssim \sum_{k \ge 0} \frac{2^{-k}}{|B(z, C_n 2^k R_L)|} \int_{B(z, C_n 2^k R_L)} |v(x)| \, dx \\
&\lesssim M_1 v(z).
\end{align*}
Taking the average over \(z \in L\), and then using the pairwise disjointness of the interiors of the blocks and the \(L^2\) boundedness of \(M_1\), we obtain
\begin{align*}
\int_{\mathbb{R}^n} \left( \sum_{L \in \mathcal{F}} |u_L - h_L| \right) |v| \, dx &\lesssim W_s 2^{-ns/[2(n+1)]} \sum_{L \in \mathcal{F}} \frac{m_L}{|L|} \int_L M_1 v(z) \, dz \\
&\lesssim W_s 2^{-ns/[2(n+1)]} \left( \sum_{L \in \mathcal{F}} \frac{m_L^2}{|L|} \right)^{1/2} \|v\|_2 \\
&\le W_s 2^{-ns/[2(n+1)]} \left( \alpha \sum_{L \in \mathcal{F}} m_L \right)^{1/2} \|v\|_2.
\end{align*}
By duality,
\begin{align*}
\left\| \sum_{L \in \mathcal{F}} |u_L - h_L| \right\|_2^2 \lesssim \alpha W_s^2 2^{-ns/(n+1)} \sum_{L \in \mathcal{F}} m_L.
\end{align*}
For \(|\epsilon_L| \le 1\), substituting \(\epsilon_L b_L\) into \eqref{core:pure-energy} yields the estimate with coefficients in \eqref{joint:energy}. Combining this with the above bound for the tail terms, for the same finite subfamily \(\mathcal{F}\) we have
\begin{align*}
\left\| \sum_{L \in \mathcal{F}} \epsilon_L h_L \right\|_2^2 &\le 2 \left\| \sum_{L \in \mathcal{F}} \epsilon_L u_L \right\|_2^2 + 2 \left\| \sum_{L \in \mathcal{F}} |u_L - h_L| \right\|_2^2 \\
&\lesssim \alpha W_s^2 \left( 2^{-s/[2(n+1)]} + 2^{-ns/(n+1)} \right) \sum_{L \in \mathcal{F}} m_L \\
&\lesssim \alpha W_s^2 2^{-s/[2(n+1)]} \sum_{L \in \mathcal{F}} m_L.
\end{align*}
Therefore, \Lemref{core:compactmax} can be applied to \(h_L\). For each finite integer interval \(J\), the added-back tail terms are controlled by \(\sum_{L \in \mathcal{Q}_s} |u_L - h_L|\). Using \(\sum_{L \in \mathcal{Q}_s} m_L \le \alpha|3Q|\), we obtain
\begin{align*}
\left\| \sup_J \left| \sum_{j \in J} G_{j,s} \right| \right\|_2 &\le \left\| \sup_J \left| \sum_{\substack{L \in \mathcal{Q}_s \\ k_L+s \in J}} h_L \right| \right\|_2 + \left\| \sum_{L \in \mathcal{Q}_s} |u_L - h_L| \right\|_2 \\
&\lesssim \alpha W_s |Q|^{1/2} \left( (1+s) 2^{-s/[4(n+1)]} + 2^{-ns/[2(n+1)]} \right) \\
&\lesssim \alpha W_s (1+s) 2^{-\tau s} |Q|^{1/2}, \qquad 0 < \tau \le \frac{1}{4(n+1)}.
\end{align*}
This yields \eqref{joint:max-energy} for separable phases.

\textbf{Phases containing mixed terms.} 
First normalize the phase coefficients according to \eqref{joint:dilation}. For $j > \varrho s$, we use the two-center estimates between different scales; for $1 \le j \le \varrho s$, depending on the size of the mixed coefficients on each box, we perform a Fourier expansion and two-center estimates, respectively; and for $j \le 0$, we argue by induction on the maximum mixed bidegree.

\textbf{Case $j > \varrho s$.} Take $G_{j,s} = T_{j,\Omega_s}B_{j-s}^s$ and $E_{j,s} = 0$. By the annular support of $T_{j,\Omega_s}$, when $k_L + s = j$, we have
\begin{align*}
\operatorname{supp}(T_{j,\Omega_s}b_L) \subseteq B(c_L, C_R 2^j).
\end{align*}

For any finite subfamily $\mathcal{F} \subseteq \{L \in \mathcal{Q}_s : k_L + s > \varrho s\}$ and any $|\epsilon_L| \le 1$, take $\epsilon_L b_L$ as the blocks. Their support and cancellation conditions still hold, and $\|\epsilon_L b_L\|_1 \le m_L$. By \Lemref{joint:high-lemma},
\begin{align*}
\left\| \sum_{L \in \mathcal{F}} \epsilon_L T_{k_L+s, \Omega_s} b_L \right\|_2^2 
= 
\left\| \sum_{j > \varrho s} T_{j, \Omega_s} \left( \sum_{\substack{L \in \mathcal{F} \\ k_L+s=j}} \epsilon_L b_L \right) \right\|_2^2 
\lesssim 
\alpha W_s^2 2^{-\kappa_1 s} \sum_{L \in \mathcal{F}} m_L.
\end{align*}

Taking $\epsilon_L = 1$ and restricting $\mathcal{F}$ to the scales selected by $\mathcal{J}_s$, we obtain the required energy bound in \eqref{joint:energy} for this range.

From the above support conditions and the $L^2$ bound with coefficients, applying \Lemref{core:compactmax} to these blocks yields
\begin{align*}
\left\| \sup_J \left| \sum_{\substack{j \in J \\ j > \varrho s}} G_{j,s} \right| \right\|_2 
= 
\left\| \sup_J \left| \sum_{\substack{L \in \mathcal{Q}_s \\ k_L+s \in J \\ k_L+s > \varrho s}} T_{k_L+s, \Omega_s} b_L \right| \right\|_2
\lesssim 
\alpha W_s (1+s) 2^{-\kappa_1 s / 2} |Q|^{1/2}.
\end{align*}

\textbf{Case $1 \leq j \leq \varrho s$. }
We adopt the decomposition of Chen-Ji~\cite[Theorem~3.2]{ChenJi}. 
For the cubes \(I_h\), if \(\mathfrak{M}_h \leq 2^{\sigma_0 s}\), take \(G_h, E_h, R_h^{\text{err}}\) as in \eqref{core:three-terms}; otherwise, take \((G_h, E_h, R_h^{\text{err}}) = (U_h, 0, 0)\), where \(U_h\) is defined in \eqref{core:localized-operator}.
Let
\begin{align*}
G_{j,s} := \sum_h \mathbf{1}_{I_h} G_h, \qquad E_{j,s} := \sum_h \mathbf{1}_{I_h} (E_h + R_h^{\text{err}}).
\end{align*}
Then $T_{j,\Omega_s} B_{j-s}^s = G_{j,s} + E_{j,s}$.
Take $\delta = \min\{1/[4(n+1)], \delta_0\}$. By the estimates for the two types of main terms, the pairwise disjointness of the \(I_h\), and the bounded overlap of the blocks,
\begin{align*}
\|G_{j,s}\|_2^2 
= 
\sum_h \|\mathbf{1}_{I_h} G_h\|_2^2
\lesssim 
\alpha W_s^2 2^{-\delta s} \sum_h \sum_{L \in \mathcal{Q}_h \cap \mathcal{Q}_s} m_L
\lesssim 
\alpha W_s^2 2^{-\delta s} \sum_{\substack{L \in \mathcal{Q}_s \\ k_L+s=j}} m_L.
\end{align*}
Applying the Cauchy-Schwarz inequality to the sum over scales, and then combining the sums according to \(j = k_L + s\), we obtain
\begin{align*}
\left\| \sup_J \left| \sum_{\substack{j \in J \\ 1 \leq j \leq \varrho s}} G_{j,s} \right| \right\|_2^2 &\leq (1+\varrho s) \sum_{1 \leq j \leq \varrho s} \|G_{j,s}\|_2^2 \\
&\lesssim (1+s)\alpha W_s^2 2^{-\delta s} \sum_{\substack{L \in \mathcal{Q}_s \\ 1 \leq k_L+s \leq \varrho s}} m_L \\
&\leq (1+s)\alpha W_s^2 2^{-\delta s} \sum_{L \in \mathcal{Q}_s} m_L.
\end{align*}
Since the classification of $I_h$ depends only on the phase and the scale, and since $\epsilon_L b_L$ still satisfies the cancellation condition with $\|\epsilon_L b_L\|_1 \leq m_L$ whenever $|\epsilon_L| \leq 1$, the above estimate for the main term remains valid for sums with block coefficients.

\textbf{Case $j \le 0$. }
In the decomposition of \eqref{joint:pieces}, take \(r = 2^{\min(0, k_Q + C_0)}\). 
Group the blocks in \(\mathcal{Q}_h\) according to their dyadic ancestors \(A\) of side length \(2^b r\), where \(b = b(n) \ge 0\) is fixed. 
Denote \(\mathcal{Q}_{h,A} = \{L \in \mathcal{Q}_h : L \subseteq A\}\), then \(k_A = \log_2 r + b\). 
By the side lengths and positions of the blocks, each $h$ corresponds to only boundedly many \(A\), and when \(\mathcal{Q}_h \neq \varnothing\), \(\text{dist}(h, 3Q) \lesssim_n r\). 
From lattice point counting and \eqref{joint:multiplicity},
\begin{align*}
\sum_{h,A} |A| &\lesssim_n r^n \#\{h : \mathcal{Q}_h \neq \varnothing\} \lesssim_{n,C_0} |Q|, \\
\sum_{h,A} \sum_{L \in \mathcal{Q}_{h,A}} m_L &= \sum_{L \in \mathcal{Q}} m_L \#\{h : L \in \mathcal{Q}_h\} \lesssim_n \sum_{L \in \mathcal{Q}} m_L.
\end{align*}
The maximum mixed bidegree of $R_h$ strictly decreases, and the correction blocks satisfy \eqref{joint:corrected-mass}. For the blocks \(L \in \mathcal{Q}_{h,A} \cap \mathcal{Q}_s\) satisfying \(j = k_L + s \le \log_2 r \le k_A\), apply the inductive hypothesis with \(A\) as the top cube and \(2\alpha\) as the mass parameter. The scale shift of the subproblem is taken to be \(0\), and \(j\) and \(k_A\) are shifted simultaneously during normalization. Pulling back the main terms and errors of the subproblem, we obtain from \eqref{joint:reduction-identity}
\begin{align*}
G_{j,s} &:= \sum_h \mathbf{1}_{I_h} \sum_A G_{j,s}^{h,A}, \\
E_{j,s} &:= \sum_h \mathbf{1}_{I_h} \left[ \sum_A E_{j,s}^{h,A} + \sum_{\substack{L \in \mathcal{Q}_h \cap \mathcal{Q}_s \\ k_L=j-s}} \left( E_{j,s,h,L}^{(1)} + E_{j,s,h,L}^{(2)} \right) \right], \\
G_{j,s} &+ E_{j,s} = T_{j,\Omega_s} B_{j-s}^s.
\end{align*}
Using the pairwise disjointness of the \(I_h\), applying the Cauchy-Schwarz inequality to the sum over the ancestors \(A\) for each $h$, and then using the inductive hypothesis and the mass bounds, we obtain
\begin{align*}
\left\| \sum_{\substack{j \in J \\ j \le 0}} G_{j,s} \right\|_2^2 &\lesssim \sum_{h,A} \left\| \sum_{\substack{j \in J \\ j \le 0}} G_{j,s}^{h,A} \right\|_2^2 \\
&\lesssim C_< \alpha W_s^2 2^{-cs} \sum_{h,A} \sum_{L \in \mathcal{Q}_{h,A} \cap \mathcal{Q}_s} m_L \\
&\lesssim C_< \alpha W_s^2 2^{-cs} \sum_{L \in \mathcal{Q}_s} m_L.
\end{align*}
The correction blocks are linear with respect to \(b_L\); hence this energy bound also applies to the main terms with block coefficients. Similarly, by the maximal estimates for the subproblems and the volume bounds,
\begin{align*}
\left\| \sup_I \left| \sum_{\substack{j \in I \\ j \le 0}} G_{j,s} \right| \right\|_2^2 &\lesssim \sum_{h,A} \left\| \sup_I \left| \sum_{\substack{j \in I \\ j \le 0}} G_{j,s}^{h,A} \right| \right\|_2^2 \\
&\lesssim C_< \alpha^2 W_s^2 (1+s)^2 2^{-2\tau s} \sum_{h,A} |A| \\
&\lesssim C_< \alpha^2 W_s^2 (1+s)^2 2^{-2\tau s} |Q|.
\end{align*}
Denote $A_q = \sup_{s \ge s_*} \|\Omega_s\|_q$. Testing the errors against \(v\mathbf{1}_{I_h}\), and then using \(M_{q'}(v\mathbf{1}_{I_h}) \le M_{q'} v\) and the mass bounds, we obtain
\begin{align*}
\sum_{s \ge s_*} \sum_{j \le 0} \sum_{h,A} \int_{I_h} |E_{j,s}^{h,A}| v \, dx &\lesssim C_< A_q \sum_{h,A} \sum_{L \in \mathcal{Q}_{h,A}} m_L \inf_{z \in \widehat{L}} M_{q'}(v\mathbf{1}_{I_h})(z) \\
&\lesssim C_< A_q \sum_{L \in \mathcal{Q}} m_L \inf_{z \in \widehat{L}} M_{q'} v(z).
\end{align*}
For the two explicit error terms, fix $h$, \(L\), and let $j = k_L + s$. Summing over $s$ by \eqref{joint:first-error-sum} and \eqref{joint:second-error-sum}, and then using \eqref{joint:multiplicity}, we obtain
\begin{align*}
\sum_{\substack{s \ge s_* \\ k_L+s \le 0}} \sum_{\substack{L \in \mathcal{Q} \\ h: L \in \mathcal{Q}_h}} \sum_{i=1}^2 \int_{I_h} |E_{j,s,h,L}^{(i)}| v \, dx \lesssim A_q \sum_{L \in \mathcal{Q}} m_L \inf_{z \in \widehat{L}} M_{q'} v(z).
\end{align*}
Combining these yields
\begin{align*}
\sum_{s \ge s_*} \sum_{j \le 0} \int_{\mathbb{R}^n} |E_{j,s}| v \, dx \lesssim (1 + C_<) A_q \sum_{L \in \mathcal{Q}} m_L \inf_{z \in \widehat{L}} M_{q'} v(z).
\end{align*}

\textbf{Completion of the induction.} Take \(0 < c < \frac{1}{2}\min\{1/[2(n+1)], \kappa_1, \delta\}\) and \(0 < \tau \leq c/2\). Combining the estimates for all the above cases, we obtain
\begin{align*}
C_{m,l} \leq C_0' + C_1'C_<, \qquad C_< := \max(\{C_{\text{sep}}\} \cup \{C_{a,b} : (a,b) <_{\text{lex}} (m,l)\}).
\end{align*}

Since \(m,l \geq 1\) and \(m+l \leq D\), the induction takes at most \(D(D-1)/2\) steps. Undoing the normalization by \eqref{joint:operator-dilation} yields the estimate for arbitrary phase coefficients.

For a countable family of blocks, we first fix the partition, truncation, and top cubes of the subproblems for the entire family of blocks, and then exhaust \(\mathcal{Q}\) by an increasing sequence of finite subfamilies, setting the remaining blocks to zero at each step. The blocks are pairwise disjoint in the interior of \(3Q\), and each block enters only boundedly many subproblems; hence
\begin{align*}
\#\{L \in \mathcal{Q} : k_L = j - s\} \leq |3Q|2^{-n(j-s)}, \qquad \#\{(h,A) : L \in \mathcal{Q}_{h,A}\} \lesssim_n 1.
\end{align*}

Therefore, for each fixed \((j,s)\), the decomposition eventually stabilizes and preserves linearity with respect to the blocks. The limit in \eqref{joint:energy} is taken directly for each finite index set. In \eqref{joint:max-energy}, the sum over each finite interval eventually stabilizes; hence the interval maximal function is controlled by the limit inferior of the maximal functions over finite stages. Applying Fatou's lemma to \eqref{joint:max-energy} and \eqref{joint:error} yields the desired conclusion. 

\subsection{Proof of \Lemref{global:bg-lemma}}\label{aux:background}~~

Next, we prove the global bounds required for the \(L^2\) condition and the local moment estimates of the sparse criterion.

\begin{proof}
\textbf{(i) The case \(u \in L^\infty(\mathbb{S}^{n-1})\).}\enspace

First assume \(P = 0\), \(u \in L^\infty(\mathbb{S}^{n-1})\) with zero spherical mean. Denote \(W = \|u\|_\infty > 0\). For \(f\) with bounded compact support and \(A > 0\), define
\begin{align*}
\mathcal{R}_A f(x) := \sup_{0 < \varepsilon < A} \left| \int_{\varepsilon < |z| < A^2/\varepsilon} \frac{u(z)}{|z|^n} f(x - z) \, dz \right|.
\end{align*}
Apply the reciprocal truncation estimate of~\cite[(1.6), (1.9)]{DHL} to \(u/W\). Let \(f_A(t) = f(At)\). By the change of variables \(z = Av\) and the homogeneity of degree zero of \(u\), we have \(\mathcal{R}_A f(x) = \mathcal{R}_1 f_A(x/A)\). Therefore, for \(2 \leq r < \infty\),
\begin{align*}
\|\mathcal{R}_A f\|_{L^{r,\infty}} &= A^{n/r} \|\mathcal{R}_1 f_A\|_{L^{r,\infty}} \lesssim r W A^{n/r} \|f_A\|_r = r W \|f\|_r, \\
\|\mathcal{R}_A f\|_2 &= A^{n/2} \|\mathcal{R}_1 f_A\|_2 \lesssim W A^{n/2} \|f_A\|_2 = W \|f\|_2.
\end{align*}
Fix \(x\) and \(\varepsilon > 0\). When \(A > \varepsilon\) and \(A^2/\varepsilon > \sup_{y \in \operatorname{supp} f} |x - y|\),
\begin{align*}
\left| \int_{|z| > \varepsilon} \frac{u(z)}{|z|^n} f(x - z) \, dz \right| = \left| \int_{\varepsilon < |z| < A^2/\varepsilon} \frac{u(z)}{|z|^n} f(x - z) \, dz \right| \leq \mathcal{R}_A f(x).
\end{align*}
Taking the limit inferior as \(A \to \infty\), and then the supremum over \(\varepsilon > 0\), we obtain \(T_{0,u}^* f(x) \leq \liminf_{A \to \infty} \mathcal{R}_A f(x)\). By the truncation comparison in \Lemref{prelim:truncation-comparison} and Fatou's lemma,
\begin{align*}
\|\mathcal{T}_{0,u}^{\max} f\|_2^2 &\lesssim_\phi \liminf_{A \to \infty} \|\mathcal{R}_A f\|_2^2 \lesssim W^2 \|f\|_2^2, \\
|\{\mathcal{T}_{0,u}^{\max} f > C_\phi \lambda\}| &\leq \liminf_{A \to \infty} |\{\mathcal{R}_A f > \lambda\}| \lesssim_n \left( \frac{C_n r W}{\lambda} \right)^r \|f\|_r^r \quad (\lambda > 0).
\end{align*}
If \(P(x,y) = P_x(x) + P_y(y)\), then
\begin{align*}
T_{j,u}^P f = e^{iP_x} T_{j,u}^0 (e^{iP_y} f), \qquad \mathcal{T}_{P,u}^{\max} f = \mathcal{T}_{0,u}^{\max} (e^{iP_y} f).
\end{align*}
Since \(|e^{iP_y}| = 1\), the two estimates for the zero phase also apply to separable phases.

For phases containing mixed terms, perform the aforementioned dyadic normalization, take \(B = 2^{k_*}\), and denote \(f_B(y) = f(y/B)\). By \eqref{joint:operator-dilation},
\begin{align*}
\sum_{j=a}^b T_{j,u}^P f(x) &= \sum_{j=a+k_*}^{b+k_*} T_{j,u}^{P_B} f_B(Bx), \\
T_{P,u}^{\max} f(x) &= T_{P_B,u}^{\max} f_B(Bx).
\end{align*}
Since the norms of the input and output are scaled by the same factor, it suffices to prove the \(L^2\) bound and the weak \(L^r\) bound after normalization.

For \(j \ge 1\), take \(R = 2^j\). By the normalization of the mixed coefficients, choose \(|\alpha_*| = m\) such that \(F(y) = [x^{\alpha_*}]P(x,y)\) satisfies \(\sum_{|\gamma|=l} |[y^\gamma]F(y)| \gtrsim_{n,D} 1\). Expanding the squared norm, and then using the support and size estimates of the two annular factors, we obtain
\begin{align*}
\|T_{j,u}f\|_2^2 = \iint_{\mathbb{R}^n \times \mathbb{R}^n} K_j(y,z) f(y) \overline{f(z)} dydz,
\end{align*}
\begin{align*}
K_j(y,z) := \int_{\mathbb{R}^n} e^{i(P(x,y)-P(x,z))} u(x-y) \overline{u(x-z)} k_j(x-y) k_j(x-z) dx,
\end{align*}
\begin{align*}
|K_j(y,z)| \lesssim W^2 R^{-n} \mathbf{1}_{\{|y-z| \le 4R\}}.
\end{align*}
Take \(c_0 = 1/(258D)\), \(N = 16\), and \(\beta = c_0/[4(N + c_0)]\). For each \(z\), let
\begin{align*}
\mathcal{N}_z &= \{y : |y - z| \le R^{1-\beta}\}, \\
\mathcal{Z}_z &= \{y \in B(z, 4R) : |F(y) - F(z)| \le R^{l-\beta}\}, \\
\mathcal{G}_z &= B(z, 4R) \setminus (\mathcal{N}_z \cup \mathcal{Z}_z).
\end{align*}
Making the change of variables \(y = z + R\xi\) for \(\mathcal{Z}_z\), and applying the sublevel set estimate~\eqref{core:sublevel} on the fixed cube \([-4, 4]^n\) containing \(B(0, 4)\), we obtain
\begin{align*}
\|F(z + R\cdot) - F(z)\|_{\text{coef}} &\ge R^l \sum_{|\gamma|=l} |[y^\gamma]F(y)| \gtrsim R^l, \\
|\mathcal{Z}_z| &\lesssim R^n \left( \frac{R^{l-\beta}}{\|F(z + R\cdot) - F(z)\|_{\text{coef}}} \right)^{1/D} \lesssim R^{n-\beta/D}.
\end{align*}
At the same time, from the radius we directly obtain \(|\mathcal{N}_z| \lesssim R^{n-n\beta}\).
For \(y \in \mathcal{G}_z\), denote \(Q_{y,z}(\xi) = P(z + R\xi, y) - P(z + R\xi, z)\). The pure \(x\) terms in the phase difference cancel out, and the remaining terms have degree at most \(m\) in \(x\); hence
\begin{align*}
\|Q_{y,z}\|_{\text{nc}} &\ge |[\xi^{\alpha_*}]Q_{y,z}| = R^m |F(y) - F(z)| \ge R^{m+l-\beta}, \\
1 + \frac{R}{|y-z|} &\le 1 + R^\beta \le 2R^\beta.
\end{align*}
Taking \(\xi = (x-z)/R\), the normalized amplitude satisfies
\begin{align*}
R^{2n} k_j(x-y) k_j(x-z) &= k_0(\xi + (z-y)/R) k_0(\xi), \\
\max_{|\alpha| \le 2} \|\partial^\alpha [k_0(\cdot + (z-y)/R) k_0]\|_\infty &\lesssim_\phi 1.
\end{align*}
The amplitude is supported on the intersection of the two annuli of scale \(R\) centered at \(y\) and \(z\), and \(|y-z|/R \le 4\). By the equal-scale two-center estimate~\eqref{core:two-center-equal}, and using \(m + l \ge 2\) and \((N + c_0)\beta = c_0/4\),
\begin{align*}
|K_j(y,z)| \lesssim W^2 R^{-n+N\beta - c_0(m+l-\beta)} \le W^2 R^{-n-7c_0/4} \quad (y \in \mathcal{G}_z).
\end{align*}
Combining the size estimates on \(\mathcal{N}_z \cup \mathcal{Z}_z\) and the Hermitian symmetry of \(K_j\),
\begin{align*}
\sup_y \int_{\mathbb{R}^n} |K_j(y,z)| dz &= \sup_z \int_{\mathbb{R}^n} |K_j(y,z)| dy \\
&\lesssim W^2 (R^{-n\beta} + R^{-\beta/D} + R^{-7c_0/4}) \lesssim W^2 R^{-\beta/D}.
\end{align*}
By the Schur test and taking the square root, let \(\epsilon_0 = \beta/(2D)\), yielding
\begin{align}
\|T_{j,u}\|_{2 \to 2} \lesssim W R^{-\beta/(2D)} = W 2^{-\epsilon_0 j}, \quad j \ge 1. \label{global:bg-positive-decay}
\end{align}
By Young's inequality, \(\|T_{j,u}\|_{\infty \to \infty} \lesssim W\). Interpolating with the above inequality yields \(\|T_{j,u}\|_{r \to r} \lesssim W 2^{-\epsilon_0 j/r}\) for \(2 \le r < \infty\). Thus,
\begin{align*}
\left\| \sup_I \left| \sum_{\substack{j \in I \\ j \ge 1}} T_{j,u} f \right| \right\|_r \le 
\sum_{j \ge 1} \|T_{j,u} f\|_r 
\lesssim 
W \|f\|_r \sum_{j \ge 1} 2^{-\epsilon_0 j/r} \lesssim r W \|f\|_r.
\end{align*}

For \(j \le 0\), take the scale parameter to be \(1\) in the partition of \eqref{joint:pieces}, and denote \(f_h = f\mathbf{1}_{B(h, 9/4)}\). When \(x \in I_h\) and \(k_j(x-y) \ne 0\), we have \(|y - h| < 9/4\), so on \(I_h\) it suffices to consider \(f_h\). Following the previous phase decomposition, for \(x \in I_h\) and \(y \in B(h, 9/4)\) we have
\begin{align*}
P(x, y) = R_h(x, y) + \Psi_h(y) + \Delta_h(x, y), \quad |e^{i\Delta_h(x,y)} - 1| \le |\Delta_h(x,y)| \lesssim |x - y|,
\end{align*}
where the maximum mixed bidegree of \(R_h\) is lower than that of \(P\). 

Let \(J(z) = C|u(z)||z|^{1-n}\mathbf{1}_{\{|z|<2\}}\), then \(\|J\|_1 \lesssim \|u\|_1\). Since \(\phi\) is nonnegative and the sum of the radial truncations is at most \(1\), for any finite integer interval \(I\) and \(x \in I_h\),
\begin{align*}
\left| \sum_{\substack{j \in I \\ j \le 0}} \left( T_{j,u}^P f - T_{j,u}^{R_h}(e^{i\Psi_h}f_h) \right)(x) \right| 
&\lesssim 
\int_{|x-y|<2} |x-y|^{1-n}|u(x-y)f_h(y)| \sum_{\substack{j \in I \\ j \le 0}} \phi(2^{-j}|x-y|)dy 
\\&\le 
(J * |f_h|)(x).
\end{align*}
Therefore,
\begin{align}
\sup_I \left| \sum_{\substack{j \in I \\ j \le 0}} T_{j,u}^P f(x) \right| \le \mathcal{T}_{R_h,u}^{\max}(e^{i\Psi_h}f_h)(x) + (J * |f_h|)(x), \quad x \in I_h. \label{global:bg-nonpositive-split}
\end{align}
By the bounded overlap of the balls \(B(h, 9/4)\), the pairwise disjointness of the \(I_h\), and Young's inequality,
\begin{align*}
\sum_h \|f_h\|_r^r \lesssim_n \|f\|_r^r, \qquad \left\| \sum_h \mathbf{1}_{I_h}(J * |f_h|) \right\|_r^r \le \|J\|_1^r \sum_h \|f_h\|_r^r.
\end{align*}
Let \(V = \sum_h \mathbf{1}_{I_h}\mathcal{T}_{R_h,u}^{\max}(e^{i\Psi_h}f_h)\), and denote by \(C_<\) the constant in the estimate for lower mixed bidegrees. By the inductive hypothesis, \(|e^{i\Psi_h}| = 1\), and the disjointness of the \(I_h\),
\begin{align*}
|\{V > \lambda\}| &\le \sum_h \left( \frac{C_< r W}{\lambda} \right)^r \|f_h\|_r^r \lesssim_n \left( \frac{C_< r W}{\lambda} \right)^r \|f\|_r^r, \\
\|V\|_2^2 &\le C_<^2 W^2 \sum_h \|f_h\|_2^2 \lesssim_n C_<^2 W^2 \|f\|_2^2.
\end{align*}
Combining the estimates for the two terms in \eqref{global:bg-nonpositive-split} with the positive-scale estimate, we obtain
\begin{align*}
\|\mathcal{T}_{P,u}^{\max}\|_{2 \to 2} + r^{-1}\|\mathcal{T}_{P,u}^{\max}\|_{L^r \to L^{r,\infty}} \lesssim (1 + C_<)W, \qquad 2 \le r < \infty.
\end{align*}
Since the maximum mixed bidegree takes only finitely many values, the induction yields a uniform estimate constant.

Finally, take \(f_\nu\) with bounded compact support to approximate \(f\) in \(L^r\). For a fixed finite integer interval \(I\), let \(\mathcal{T}_{P,u}^{\max,I}\) denote the maximal operator taking the supremum only over subintervals of \(I\). By Young's inequality,
\begin{align*}
\|\mathcal{T}_{P,u}^{\max,I} f - \mathcal{T}_{P,u}^{\max,I} f_\nu\|_r 
\le 
\sum_{j \in I} \|T_{j,u}^P(f - f_\nu)\|_r 
\lesssim_\phi 
|I| \|u\|_1 \|f - f_\nu\|_r.
\end{align*}
The right-hand side tends to zero as \(\nu \to \infty\). For each fixed \(I\), we pass to an almost everywhere convergent subsequence, and apply Fatou's lemma to the square norms and the strict superlevel sets, respectively. Then, letting \(I\) increase to exhaust \(\mathbb{Z}\) yields \eqref{global:bg-bounded}.

\textbf{(ii) The case \(u \in L\log L(\mathbb{S}^{n-1})\).}\enspace

First assume $P = 0$, and let $X = \{u \in L\log L(\mathbb{S}^{n-1}) : \int_{\mathbb{S}^{n-1}} u \, d\sigma = 0\}$. By the Calderón-Zygmund~\cite{CZ1956} estimates for odd and even kernels, letting the outer truncation radius tend to infinity, and then using the truncation comparison in \Lemref{prelim:truncation-comparison}, we obtain
\begin{align*}
\|\mathcal{T}_{0,u}^{\max} f\|_2 \leq C(u) \|f\|_2, \qquad u \in X.
\end{align*}
To obtain a uniform estimate with respect to $u$, take an arbitrary finite family $\mathcal{J}$ of integer intervals, make a measurable selection $I(x) \in \mathcal{J}$, and take $\|f\|_2, \|g\|_2 \leq 1$. Define
\begin{align*}
\ell(u) = \int_{\mathbb{R}^n} \sum_{j \in I(x)} T_{j,u}^0 f(x) \overline{g(x)} \, dx.
\end{align*}
By Young's inequality and the above maximal estimate,
\begin{align*}
|\ell(u)| &\leq \sum_{j \in \cup \mathcal{J}} \|T_{j,u}^0 f\|_2 \|g\|_2 \lesssim_\phi \#(\cup \mathcal{J}) \|u\|_1 \lesssim_{n,\phi,\mathcal{J}} \|u\|_{L\log L}, \\
\sup_{\mathcal{J}, I(\cdot), f, g} |\ell(u)| &\leq \|\mathcal{T}_{0,u}^{\max}\|_{2 \to 2} \leq C(u) < \infty.
\end{align*}
The spherical mean is continuous on $L\log L$, so $X$ is a closed Banach subspace. By the uniform boundedness principle, $\sup_{\mathcal{J}, I(\cdot), f, g} \|\ell\|_{X^*} \lesssim_{n,\phi} 1$. Within the finite family $\mathcal{J}$, measurably select the interval maximizing the modulus, and then use $L^2$ duality to obtain
\begin{align*}
\left\| \max_{I \in \mathcal{J}} \left| \sum_{j \in I} T_{j,u}^0 f \right| \right\|_2 = \sup_{I(\cdot), \|g\|_2 \leq 1} \left| \int_{\mathbb{R}^n} \sum_{j \in I(x)} T_{j,u}^0 f(x) \overline{g(x)} \, dx \right| \lesssim_{n,\phi} \|u\|_{L\log L} \|f\|_2.
\end{align*}
Letting $\mathcal{J}$ increase to exhaust all finite integer intervals, and applying the monotone convergence theorem to the square of the maximal function, we obtain
\begin{align*}
\|\mathcal{T}_{0,u}^{\max} f\|_2 \lesssim_{n,\phi} \|u\|_{L\log L} \|f\|_2.
\end{align*}
For phases containing mixed terms, first perform the previous dyadic normalization, and assume \(\int_{\mathbb{S}^{n-1}} |u|\log(e + |u|) \, d\sigma \le 1\). 
For \(j \ge 1\), denote \(u_j = u\mathbf{1}_{\{|u| \le 2^{\epsilon_0 j/2}\}}\). 
The single-scale decay at positive scales~\eqref{global:bg-positive-decay} only uses the boundedness of the kernel, and hence applies to \(u_j\). Applying Young's inequality to the remainder term, and then exchanging the sum and the integral by Tonelli's theorem, we obtain
\begin{align*}
\sum_{j \ge 1} \|T_{j,u}^P\|_{2 \to 2} &\le \sum_{j \ge 1} \left( \|T_{j,u_j}^P\|_{2 \to 2} + \|T_{j,u-u_j}^P\|_{2 \to 2} \right) \\
&\lesssim \sum_{j \ge 1} 2^{-\epsilon_0 j/2} + \sum_{j \ge 1} \|u - u_j\|_1 \\
&= \sum_{j \ge 1} 2^{-\epsilon_0 j/2} + \int_{\mathbb{S}^{n-1}} |u(\theta)|\#\{j \ge 1 : 2^{\epsilon_0 j/2} < |u(\theta)|\} \, d\sigma(\theta) \\
&\lesssim 1 + \int_{\mathbb{S}^{n-1}} |u|\log(e + |u|) \, d\sigma \lesssim 1.
\end{align*}

Therefore, the interval maximal term at positive scales is controlled by \(C\|f\|_2\) in \(L^2\).

For \(j \le 0\), apply the previous non-positive scale decomposition~\eqref{global:bg-nonpositive-split} to the original kernel \(u\), and keep the notation \(V, f_h, J\). Denote by \(C_<\) the constant in the \(L\log L\) estimate under lower mixed bidegrees. By the inductive hypothesis, Young's inequality, and the bounded overlap of the balls,
\begin{align*}
\|V\|_2^2 &\lesssim C_<^2 \|u\|_{L\log L}^2 \sum_h \|f_h\|_2^2 \lesssim C_<^2 \|f\|_2^2, \\
\left\| \sum_h \mathbf{1}_{I_h}(J * |f_h|) \right\|_2^2 &\le \|J\|_1^2 \sum_h \|f_h\|_2^2 \lesssim \|u\|_1^2 \|f\|_2^2 \lesssim \|f\|_2^2.
\end{align*}
The estimates for the zero phase yield, via modulation, the estimates for separable phases; combining the positive and non-positive scales completes the induction. For general \(u\), take \(\lambda > 0\) satisfying \(\int_{\mathbb{S}^{n-1}} \frac{|u|}{\lambda}\log(e + |u|/\lambda) \, d\sigma \le 1\), and applying the normalized estimate to \(u/\lambda\) yields
\begin{align*}
\|\mathcal{T}_{P,u}^{\max}f\|_2 = \lambda\|\mathcal{T}_{P,u/\lambda}^{\max}f\|_2 \lesssim \lambda\|f\|_2.
\end{align*}
Taking the infimum over all such \(\lambda\) yields \eqref{global:bg-lux}.

\textbf{(iii) The strong \(L^r\) estimate.}\enspace

First assume that \(u\) is bounded and has zero spherical mean. For \(r \ge 2\), let \(A_r, A_{4r}\) be the corresponding weak-type constants in \eqref{global:bg-bounded}, and take \(B = Cr\|u\|_\infty \ge \max\{A_r, A_{4r}\}\). When \(B > 0\), for each \(t > 0\), decompose \(f\) according to \(|f| > t/B\) and \(|f| \le t/B\), and apply the weak \((r,r)\) and weak \((4r,4r)\) estimates, respectively. By subadditivity, the distribution function formula, and Tonelli's theorem,
\begin{align*}
&\|\mathcal{T}_{P,u}^{\max}f\|_{2r}^{2r} \\&\le 2r \int_0^\infty t^{2r-1} \left[ \left(\frac{2A_r}{t}\right)^r \int_{\{|f| > t/B\}} |f(x)|^r \, dx + \left(\frac{2A_{4r}}{t}\right)^{4r} \int_{\{|f| \le t/B\}} |f(x)|^{4r} \, dx \right] \, dt \\
&= [2(2A_r)^r B^r + (2A_{4r})^{4r} B^{-2r}] \|f\|_{2r}^{2r} \\
&\le (2 \cdot 2^r + 2^{4r}) B^{2r} \|f\|_{2r}^{2r}.
\end{align*}
Taking the \(2r\)-th root yields \(\|\mathcal{T}_{P,u}^{\max}\|_{2r \to 2r} \lesssim r\|u\|_\infty\).

Let \(E \subseteq \mathbb{S}^{n-1}\) be measurable, denote \(S = \sigma(\mathbb{S}^{n-1})\), \(m = \sigma(E)/S\), and let \(u_E = a(\mathbf{1}_E - m)\), where \(a \ge 0\). Then the spherical mean of \(u_E\) is zero. If \(a = 0\) or \(m \in \{0, 1\}\), then \(u_E = 0\) almost everywhere. In what follows, assume \(a > 0\) and \(0 < m < 1\).

Take \(\lambda = C_n m \log(e/m)\) in the definition of the \(L\log L\) norm. When \(C_n\) is sufficiently large,
\begin{align*}
\int_{\mathbb{S}^{n-1}} \frac{\mathbf{1}_E}{\lambda} \log\left(e + \frac{\mathbf{1}_E}{\lambda}\right) d\sigma &= \frac{S}{C_n \log(e/m)} \log\left(e + \frac{1}{C_n m \log(e/m)}\right) \\
&\le \frac{S \log((e+1)/m)}{C_n \log(e/m)} \le 1.
\end{align*}
Therefore,
\begin{align*}
\|u_E\|_\infty \le a, \qquad \|u_E\|_{L\log L} \le a(\|\mathbf{1}_E\|_{L\log L} + m\|\mathbf{1}\|_{L\log L}) \lesssim_n a m \log(e/m).
\end{align*}
Measurably select \(I(x)\) from the family of finite integer intervals, and denote the corresponding linearized operator by \(S_{u_E} f(x) = \sum_{j \in I(x)} T_{j, u_E}^P f(x)\). Take \(\vartheta = 1/(r - 1)\), then \(1/r = \vartheta/2 + (1-\vartheta)/(2r)\). By the previous \(L\log L\) estimate and the strong \(L^{2r}\) estimate for bounded kernels, interpolation yields
\begin{align*}
\|S_{u_E}\|_{r \to r} &\le \|S_{u_E}\|_{2 \to 2}^\vartheta \|S_{u_E}\|_{2r \to 2r}^{1-\vartheta} \\
&\lesssim (a m \log(e/m))^\vartheta (r a)^{1-\vartheta} \lesssim r^2 a m^{1/r}.
\end{align*}
In the last step, let \(m = e^{-v}\), and use \(\vartheta - 1/r = 1/[r(r-1)]\); then
\begin{align*}
m^{\vartheta - 1/r} \log(e/m)^\vartheta = \exp\left( \frac{\log(1+v) - v/r}{r-1} \right) \le r^{1/(r-1)} e^{-1/r} \le 2,
\end{align*}
where the maximum is attained at \(v = r - 1\).
This estimate holds uniformly for finite interval families and measurable selections. Choosing the interval that maximizes the modulus, and then letting the finite interval family increase to exhaust all finite integer intervals, we obtain
\begin{align*}
\|\mathcal{T}_{P, u_E}^{\max}\|_{r \to r} \lesssim r^2 a m^{1/r}.
\end{align*}
For a measurable set $E \subseteq \mathbb{S}^{n-1}$, take $u_E = \mathbf{1}_E - \sigma(E)/S$, where $S = \sigma(\mathbb{S}^{n-1})$.
For $H > 0$, let
\begin{align*}
u_H = \int_0^H \left[ u_{\{\operatorname{Re} u > t\}} - u_{\{\operatorname{Re} u < -t\}} + i(u_{\{\operatorname{Im} u > t\}} - u_{\{\operatorname{Im} u < -t\}}) \right] dt.
\end{align*}
By the layer cake representation, $u_H$ is the function obtained by truncating the real and imaginary parts of $u$ to $[-H, H]$, respectively, and then subtracting the spherical means. 
By dominated convergence and the fact that the spherical mean of $u$ is zero, $\|u_H - u\|_1$ tends to zero as $H \to \infty$.

Fix a finite family of integer intervals $\mathcal{J}$. The four level sets above are all contained in $\{|u| > t\}$; hence, by Minkowski's inequality and the estimate for indicator kernels,
\begin{align*}
\|\mathcal{T}_{P, u_H}^{\max, \mathcal{J}} f\|_r \lesssim r^2 \|f\|_r \int_0^H \sigma\{|u| > t\}^{1/r} dt.
\end{align*}
On the other hand, by the definition of the interval maximal function and Young's inequality,
\begin{align*}
\|\mathcal{T}_{P, u_H}^{\max, \mathcal{J}} f - \mathcal{T}_{P, u}^{\max, \mathcal{J}} f\|_r 
\le 
\sum_{j \in \cup \mathcal{J}} \|T_{j, u_H - u}^P f\|_r
\lesssim_\phi 
\#(\cup \mathcal{J}) \|u_H - u\|_1 \|f\|_r.
\end{align*}
First let $H \to \infty$, and then let $\mathcal{J}$ increase to exhaust all finite integer intervals. By the monotone convergence theorem,
\begin{align*}
\|\mathcal{T}_{P, u}^{\max} f\|_r \lesssim r^2 \|f\|_r \int_0^\infty \sigma\{|u| > t\}^{1/r} dt, \quad 2 \le r < \infty.
\end{align*}
This proves \eqref{global:bg-lorentz}.
\end{proof}

\medskip
\noindent{\bf Funding } Not applicable.
\medskip

\noindent{\bf Data Availability} This manuscript has no associated data.

\medskip
\noindent{\bf\Large Declarations}
\medskip

\noindent\textbf{Conflicts of Interest}\space The authors declare no conflicts of interest.

\medskip
\noindent{\bf AI disclosure} During the preparation of this manuscript, the authors used ChatGPT and Codex to discuss possible proof strategies, assist in drafting and checking parts of the mathematical arguments, organize references, and improve the clarity and readability of the exposition. All mathematical statements and proofs in the final manuscript were written, reviewed, and verified by the authors, who take full responsibility for the content of this manuscript.

\end{document}